\documentclass[11pt,reqno]{amsart}

\usepackage[T1]{fontenc}
\usepackage[utf8]{inputenc}

\usepackage{mathtools}
\usepackage{mathrsfs}
\usepackage{bm}
\usepackage{amssymb}

\usepackage[
    a4paper,
    left=0.8in,
    right=0.8in,
    top=0.75in,
    bottom=0.75in
]{geometry}

\usepackage{microtype}
\usepackage{setspace}
\usepackage{enumitem}
\usepackage{xcolor}
\usepackage{booktabs}

\definecolor{tealgreen}{RGB}{0,128,128}

\usepackage{graphicx}
\usepackage{float} 
\usepackage{tikz}  

\usepackage{lineno} 

\usepackage[
    unicode=true,
    colorlinks=true,
    linkcolor=red,
    citecolor=blue,
    urlcolor=tealgreen,
    hypertexnames=false
]{hyperref}

\usepackage[capitalize]{cleveref}

\definecolor{lava}{rgb}{0.81, 0.06, 0.13}     
\definecolor{cobalt}{rgb}{0.0, 0.28, 0.67}     
\definecolor{tealgreen}{rgb}{0.0, 0.51, 0.5}   
\definecolor{lime}{HTML}{A6CE39}     

\hypersetup{unicode=true}
\usepackage[capitalize]{cleveref}

\numberwithin{equation}{section}

\numberwithin{bbb}{section}

\newtheorem{thm}{Theorem}[section]
\newtheorem{lem}{Lemma}[section]
\newtheorem{prop}{Proposition}[section]
\newtheorem{coro}{Corollary}[section]
\newtheorem{defi}{Definition}[section]
\newtheorem{rem}{Remark}[section]

\newcommand{\R}{\mathbb R}

\newcommand{\bs}{\mathbf S}

\DeclareMathOperator{\Div}{div}

\title[Criticality for a degenerate Hardy--H\'enon equation]{Fujita exponent and self-similar asymptotics for a degenerate Hardy--H\'enon heat equation}
\author[A. Chouichi, M. Majdoub and S. Tayachi]{Amel Chouichi, Mohamed Majdoub and Slim Tayachi}

\address[A. Chouichi]{Universit\'e de Tunis El Manar, Facult\'e des Sciences de Tunis, D\'epartement de math\'ematiques, Laboratoire \'equations aux d\'eriv\'ees partielles (LR03ES04), 2092 Tunis, Tunisie.}
\email{\tt chouichiamel@gmail.com}
\address[M. Majdoub]{Department of Mathematics, College of Science, Imam Abdulrahman Bin Faisal University, P. O. Box 1982, Dammam, Saudi Arabia.}
\address[M. Majdoub]{Basic and Applied Scientific Research Center, Imam Abdulrahman Bin Faisal University, P.O. Box 1982, 31441, Dammam, Saudi Arabia.}
\email{\tt mmajdoub@iau.edu.sa}
\email{\tt med.majdoub@gmail.com}
\email{\tt mohamed.majdoub@fst.rnu.tn}
\address[S. Tayachi]{Universit\'e de Tunis El Manar, Facult\'e des Sciences de Tunis, D\'epartement de math\'ematiques, Laboratoire \'equations aux d\'eriv\'ees partielles (LR03ES04), 2092 Tunis, Tunisie.}
\email{\tt slim.tayachi@fst.rnu.tn}

\subjclass[2020]{Primary 35K65, 35B33, 35B44;
 Secondary 35K58, 35K15, 35C06, 35B40, 35K08, 35A01, 46E30}

\keywords{Degenerate parabolic equation; Hardy--H\'enon nonlinearity;
 Fujita critical exponent; finite-time blow-up; small-data global existence;
 self-similar solutions; large-time asymptotics; Gaussian heat kernel bounds;
 Muckenhoupt weights; weighted Lebesgue spaces}

\begin{document}
\allowdisplaybreaks
\begin{abstract}
We investigate a Hardy--H\'enon type semilinear parabolic equation with degenerate diffusion. We identify the Fujita-type critical exponent and establish a complete characterization of the global dynamics: every nontrivial nonnegative solution fails to exist globally in the critical and subcritical regimes, whereas sufficiently small initial data generate global solutions in the supercritical regime.

In the supercritical case, we develop a mild-solution theory covering a broad range of diffusion degeneracies, based on sharp Gaussian kernel bounds and weighted smoothing estimates for the associated heat semigroup. We construct global self-similar solutions, determine their optimal decay rates, and prove the convergence of global solutions toward the corresponding self-similar profiles. We further establish a sharp asymptotic dichotomy between nonlinear and linear behavior, depending on the spatial decay of the initial data. To the best of our knowledge, the full problem coupling a Hardy--H\'enon reaction with degenerate diffusion has not previously been treated in a unified framework. Our results therefore provide a comprehensive Fujita-type theory for this class of semilinear parabolic equations.
\end{abstract}

\date{\today}

	\maketitle

\section{Introduction and Main Results}
\label{sec:intro}

In this paper we study the Cauchy problem
\begin{equation}
\begin{cases}
\partial_t u-\Div\left(|x|^b\,\nabla u\right)=|x|^{\alpha}\,|u|^{p-1}u, & \text{in } (0, \infty)\times\mathbb{R}^N, \\[2pt]
u(0,x) = u_0(x), & \text{in } \mathbb{R}^N,
\end{cases}
\label{eq:base}
\end{equation}
where $u=u(t,x)\in\R$, $b\ge0$, $\alpha\in\mathbb{R}$, and $p>1$. Throughout, we write
\begin{equation}
    \label{eq:Delta-b}
    \Delta_b u:=\Div\!\left(|x|^{b}\nabla u\right)
\end{equation}
for the degenerate diffusion operator on the left-hand side of \eqref{eq:base}. The equation
couples a diffusion that degenerates at the origin with a Hardy--H\'enon type weighted source. According to the sign of $\alpha$, the spatial forcing $|x|^\alpha$ either decays at infinity or becomes singular near $x=0$. The interplay between the degeneracy of the diffusion coefficient $|x|^b$ and the spatial inhomogeneity of the reaction term leads to a nontrivial modification of the classical dichotomy between blow-up and global existence.

\medskip

A guiding question is whether \eqref{eq:base} exhibits a \emph{Fujita-type} threshold separating
finite-time blow-up from global-in-time existence for small data. To put the discussion into perspective, we first recall the classical semilinear heat equation
\begin{equation}\label{eq:classical}
\partial_t u - \Delta u = u^{p},
\qquad (t,x)\in (0,\infty)\times\R^N,
\end{equation}
for which Fujita \cite{fujita} identified the critical exponent $p_F=1+\frac{2}{N}$: nonnegative nontrivial solutions blow up in
finite time when $1<p<p_F$, whereas sufficiently small initial data yield global solutions when
$p>p_F$; the borderline case $p=p_F$ was later shown to belong to the blow-up regime
\cite{Hayak, Sug1975}, see also \cite{KST77, AW78}. The theory that emerged from these results, including lifespan estimates, threshold phenomena, and the structure of blow-up, has been surveyed in \cite{DL,Lev90,GV,Hu,QS}. Fujita-type thresholds have since been determined for many related problems, for instance in cones and exterior domains \cite{Mei86,Mei88,Mei90,LM89,BL89,Bandle89}, for inhomogeneous equations and systems \cite{BLZ,GL1998}, for quasilinear equations \cite{Gal80,Gal83,SGKM}, and for equations with nonlocal terms \cite{Furter,Lap2002,Lap2005,Soup98,Soup99}; see also \cite{Fuj69,Giga}.

 In the case of uniform diffusion with a weighted reaction term, that is, $b=0,\, \alpha>-\min\{N,2\}$, 
\eqref{eq:base} is the Hardy--H\'enon parabolic equation
\begin{equation}
\label{eq:HarHen}
\partial_t u-\Delta u=|x|^{\alpha}u^{p},
\end{equation}
 and the Fujita exponent is shifted to
$p_F=1+\frac{2+\alpha}{N}$, see~\cite{Qi}.  A comprehensive theory
of well-posedness, global existence and large-time behavior was developed in~\cite{W, SW, Tayachi, CITT, TayachiW}. Closely related models with a
spatial--temporal \emph{forcing} term (rather than a reaction term) were studied in
\cite{Opuscula,JKS,Majd,MM}.

\medskip

Considerable attention has since been devoted to models with nonuniform diffusion, in which the
Laplacian is replaced by a degenerate or singular elliptic operator. A prototype is the degenerate
semilinear heat equation
\begin{equation}\label{eq:deg-heat}
    \partial_t u - \Div\!\big(w(x)\nabla u\big) = u^{p},
    \qquad (t,x)\in (0,\infty)\times\mathbb{R}^N,
\end{equation}
with a nonnegative weight $w(x)$ that may vanish or blow up. For $w\equiv 1$, \eqref{eq:deg-heat}
reduces to \eqref{eq:classical} and Fujita's exponent $p_F=1+\tfrac{2}{N}$ is recovered; in the
degenerate setting, however, the strength and geometry of the diffusion can alter the threshold
dramatically. In this direction, Fujishima, Kawakami and Sire~\cite{FKS2019} carried out a
systematic analysis of global existence versus blow-up for \eqref{eq:deg-heat} with the degenerate
weight $w(x)=|x|^b$, showing that diffusion degeneracy has a decisive effect on
the critical exponent and produces weighted Fujita thresholds depending explicitly on $b$. Existence and nonexistence results for heat equations with
degenerate coefficients were also obtained in~\cite{CAS}, and for
quasilinear equations with inhomogeneous density in~\cite{MT1,MT2}. The linear
analysis underpinning this regime relies on Gaussian bounds for degenerate parabolic kernels in the
sense of~\cite{GUI1} (see also \cite{GUI2,chia,Fabes,Sturm,Nash,Aronson,Auscher,Dong}).

The present work extends this line of research by also placing a spatial weight in the
reaction term, as in \eqref{eq:base}.

\medskip

Our main objective is to develop a complete Fujita-type theory for \eqref{eq:base}; that is, to
identify the \emph{critical exponent} $p_F(\alpha,b,N)$ separating finite-time blow-up from
small-data global existence. In the unweighted case $(b,\alpha)=(0,0)$, one has
$p_F(0,0,N)=1+\frac{2}{N}$, while for $0\leq b<1$ and $\alpha=0$ the results of \cite{FKS2019} give
$p_F(0,b,N)=1+\frac{2-b}{N}$. In the general setting of \eqref{eq:base}, the
additional parameter $\alpha$ creates new regimes: the weighted forcing modifies the effective
scaling of the equation and shifts the Fujita threshold through its interaction with the degenerate
diffusion. Beyond its intrinsic interest, \eqref{eq:base} also arises in applications: degenerate
diffusion operators occur in heterogeneous media, porous-medium type models, and population
dynamics, while weighted nonlinear sources describe localized reactions or inhomogeneous production
concentrated near singular sets.

\medskip

As is customary, the Fujita critical exponent can be heuristically predicted by a scaling argument.\footnote{This is not always the case. For instance,~\cite{CDW} provides an example in which the Fujita critical exponent is finite but differs from the value predicted by scaling considerations.} Indeed, under the assumptions
$0\le b<2$ and $2+\alpha-b>0,$ equation~\eqref{eq:base} is invariant under the rescaling
\begin{equation}\label{scaling}
u(t,x)\mapsto u_\lambda(t,x)
=\lambda^{\frac{2+\alpha-b}{p-1}}u\!\left(\lambda^{2-b}t,\lambda x\right),
\qquad \lambda>0,
\end{equation}
and the associated scaling-invariant Lebesgue space is $L^{r_c}(\R^N)$ with
\begin{equation}
    \label{r-c}
    r_c=\frac{N(p-1)}{2+\alpha-b}.
\end{equation}
The borderline case $r_c=1$ then singles out the Fujita-type exponent
\begin{equation}\label{Fuj-exp}
p_F(\alpha,b,N)=1+\frac{2+\alpha-b}{N},
\end{equation}
which plays the role of the dividing line between global existence and finite-time blow-up for
solutions of \eqref{eq:base}.

\medskip

Equation~\eqref{eq:base} brings together two classical strands whose interaction is the
object of the present work: the Fujita phenomenon for semilinear heat equations, and the effect
of weights placed either in the reaction or in the diffusion.  To the best of our knowledge, the full
problem~\eqref{eq:base}, coupling a Hardy--H\'enon reaction with a degenerate diffusion, has not been
treated before; the nearest precedent is the recent work~\cite{KSW2024}
on semilinear heat equations with nonhomogeneous weights. Our results unify the regimes above
through the single critical exponent
\begin{equation*}
p_F(\alpha,b,N)=1+\frac{2+\alpha-b}{N},
\end{equation*}
which recovers Fujita's value $1+\frac{2}{N}$ when $\alpha=b=0$, the Hardy--H\'enon value
$1+\frac{2+\alpha}{N}$ when $b=0$, and the degenerate value $1+\frac{2-b}{N}$ of \cite{FKS2019} when
$\alpha=0$, with the second critical exponent $\sigma^{*}=\frac{2+\alpha-b}{p-1}$ governing the
large-time dynamics in each case.

\medskip
We work with the following notion of global weak solution.

\begin{defi}
    \label{defn:weak-solution}
Let $N\ge 1$, $p>1$, $b\ge 0$ and $\alpha>-N$. We say that $u$ is a global weak solution of
\eqref{eq:base} if $u_0\in L^1_{loc}(\R^N)$, $|x|^{\alpha}|u|^{p-1}u\in
L^1_{loc}((0,\infty)\times\R^N)$, $\Div\left(|x|^b\,\nabla u\right)\in
L^1_{loc}((0,\infty)\times\R^N)$, and
\begin{equation}
    \label{weak-form}
\int\limits_{\R^N}\int\limits_0^{\infty}u\,(-\partial_{t}\psi-\Delta_b\psi)\,dx\, dt
=\int\limits_{\R^N}u_0(x)\,\psi(0,x)\,dx
+\int\limits_{\R^N}\int\limits_0^{\infty}|x|^{\alpha}\,|u|^{p-1}u\,\psi\, dx\,dt
\end{equation}
for all $\psi\in C^{\infty}_{0}([0,\infty)\times \R^N)$.
\end{defi}

\begin{rem}
\rm
The restriction $\alpha>-N$ is already natural at the local level: it guarantees that the weighted
source $|x|^{\alpha}|u|^{p-1}u$ is locally integrable in space, and hence can be paired with
compactly supported test functions in \eqref{weak-form}. In particular, it rules out the
nonintegrable singularities of $|x|^\alpha$ at the origin that would prevent the right-hand side of
\eqref{weak-form} from being well defined.
\end{rem}

Within a suitable functional framework (see, e.g., \cite{Henry,Rothe,MP92}), \eqref{eq:base} is equivalent to the Duhamel formulation
\begin{equation}\label{Duhamel}
u(t)=\bs_b(t)u_0 +\int_0^t \bs_b(t-\tau)\,|x|^\alpha\,|u(\tau)|^{p-1}u(\tau)  \, d\tau,
\end{equation}
where
\begin{equation}\label{Sphi}
   \bs_b(t)\varphi(x):= \int_{\R^N}G_b(x,y,t)\,\varphi(y)\,dy
\end{equation}
denotes the linear semigroup generated by the degenerate operator $\Delta_b$ introduced in~\eqref{eq:Delta-b}. Here
$G_b$ is the fundamental solution, whose construction and main properties are recalled in
Subsection~\ref{subsec:fundamental} below. A solution of the integral equation \eqref{Duhamel} is
called a \emph{mild solution} of \eqref{eq:base}.

\medskip

The blow-up theory below is developed for the full range $0\le b<2$ (Theorem~\ref{Fujita1}). The
reason is that the underlying nonexistence argument is carried out at the level of weak solutions,
through a test-function method that requires only the structural condition $b<2$; concretely, this
restriction stems from the way $\Delta_b$ acts on suitably chosen cutoff functions
(Lemma~\ref{lapl-g}).

By contrast, the global existence theory is developed in the mild formulation~\eqref{Duhamel}, which requires quantitative mapping properties of the semigroup $\bs_b(t)$. The main analytic ingredient is a family of sharp heat-kernel estimates that provides the required smoothing effects in weighted Lebesgue spaces. These estimates ultimately rely on the Gaussian-type bounds established by Gutiérrez--Wheeden~\cite{GUI1}. The structural assumptions underlying their result, applied to the weight $|x|^b$, require $|x|^b\in A_2$, which entails $b<N$, together with doubling and Poincaré conditions, which in the present setting impose $b<2$. Consequently, the mild theory is established in the range $0\le b<\min\{2,N\}.$
This covers the full admissible range $0\le b<2$ in every dimension $N\ge2$, while in dimension $N=1$ it reduces to $0\le b<1$. In dimensions $N\ge2$, this extends the mild theory developed in~\cite{FKS2019}, which was restricted to the range $0\le b<1$.

\medskip

Let us briefly describe the main contributions of the paper. We first set up the mild formulation of \eqref{eq:base}
on the basis of the analytic properties of the degenerate heat kernel and the corresponding
semigroup estimates. We then identify the Fujita-type critical exponent $p_F(\alpha,b,N)$ governing
the global dynamics. In the range $1<p\le p_F(\alpha,b,N)$ we prove nonexistence of
nontrivial nonnegative global solutions (Theorem~\ref{Fujita1}), whereas in the supercritical regime
$p>p_F(\alpha,b,N)$ we obtain small-data global existence of mild solutions
(Theorem~\ref{Global-ex}) and construct global mild self-similar solutions associated with
scaling-critical homogeneous profiles (Theorem~\ref{self0}). Finally, we analyze the large-time
dynamics and prove convergence toward these profiles, exhibiting a sharp dichotomy between a
genuinely nonlinear regime at the critical decay and an asymptotically linear regime for faster
decaying data (Theorem~\ref{behavior}). Altogether, these results extend the framework of
\cite{FKS2019} to the Hardy--H\'enon type forcing in \eqref{eq:base} and contribute to a parabolic
theory for degenerate, weighted semilinear equations.

\medskip

We begin with the blow-up side of the Fujita dichotomy. The next theorem confirms that the exponent
$p_F(\alpha,b,N)$ defined in \eqref{Fuj-exp} is a genuine critical threshold: in the subcritical
range, no nontrivial nonnegative solution can exist for all time.

\begin{thm}[{\tt Blow-up}]
\label{Fujita1}
Let $N\geq1$, $0\leq b<2$, $p>1$, and assume that
\begin{equation*}
\alpha> -\min\{N,2-b\}
\end{equation*}
and
\begin{equation}\label{eq:compat}
\alpha<N(p-1).
\end{equation}
Suppose that
\begin{equation*}
p\leq p_F(\alpha,b,N),
\end{equation*}
where $p_F(\alpha,b,N)$ is defined by \eqref{Fuj-exp}. If the initial datum
$u_0\in L^1(\mathbb{R}^N)$ satisfies
\begin{equation}\label{ass-u0}
\int_{\mathbb{R}^N}u_0(x)\,dx>0,
\end{equation}
then problem~\eqref{eq:base} has no nontrivial nonnegative global-in-time
solutions.
\end{thm}
\begin{rem}
\label{rem:Fujita1}
\rm
~\begin{enumerate}
\item[(i)] The condition $0\le b<2$ arises from the application of Lemma~\ref{lapl-g} within the weak
formulation \eqref{weak-form}.

\item[(ii)] The assumption $\alpha>-\min\{N,2-b\}$ plays a twofold role: $\alpha>-N$ ensures that the
weighted reaction term is meaningful at the level of distributions, while $\alpha>b-2$ identifies the
natural regime in which the forcing is not ``too singular'' relative to the degeneracy of the
diffusion near the origin.

\item[(iii)] The condition \eqref{eq:compat} ensures that the dual weight
$|x|^{-\alpha/(p-1)}$, which arises from the $\varepsilon$-Young
splitting in the proof of Theorem~\ref{Fujita1}, is locally integrable
near the origin. When $\alpha\leq 0$, this requirement is automatically satisfied and
therefore imposes no additional restriction. Moreover, the condition is
fulfilled at the critical exponent $p=p_F$.
\item[(iv)] The sign condition \eqref{ass-u0} is a standard positivity trigger in Fujita-type
results: it prevents the mass functional paired with the positive kernel from vanishing identically,
so that the nonlinear feedback driving blow-up is effectively activated.

\item[(v)] When $\alpha = b \in [0, 2)$, the Fujita exponent collapses to the classical one,
\begin{equation*}
p_F(b,b,N)=p_F(0,0,N)=1 + \frac{2}{N}.
\end{equation*}

\item[(vi)] For $\alpha=0$ we recover the Fujita exponent of \cite[Theorem~1.1, p.~5]{FKS2019}. We
stress that, in the present setting, the range $b<2$ is admissible thanks to the weak-solution
formulation, whereas in \cite{FKS2019} the stronger restriction $b<1$ is imposed within the mild
framework.
\end{enumerate}
\end{rem}

\medskip

Theorem~\ref{Fujita1} shows that $p_F(\alpha,b,N)$ is a sharp upper bound for global dynamics in the
class of weak solutions. To complete the dichotomy, we must prove that this threshold is optimal by
establishing global existence in the supercritical range $p>p_F(\alpha,b,N)$. This is carried out in
the mild framework \eqref{Duhamel} and relies on smoothing estimates for the degenerate semigroup
$\bs_b(t)$, which introduce the additional restriction $0\le b<\min\{2,N\}$ on the degeneracy
parameter.

\begin{thm}[{\tt Global existence}]\label{Global-ex}
Let $N\ge1$, $0\le b<\min\{2, N\}$, and $\alpha>-\min\{N,\,2-b\}$. Assume $p>p_F(\alpha,b,N)$ and
that the initial datum $u_0\in C(\R^N)$ satisfies
\begin{equation}\label{Ass-GE0}
    |u_0(x)| \le \frac{\kappa}{1 + |x|^{\sigma}},
    \qquad x \in \R^N,
\end{equation}
for some sufficiently small $\kappa>0$, where
\begin{equation}\label{sigma}
    \sigma \ge \sigma^{*} := \frac{2 + \alpha - b}{p - 1}.
\end{equation}
Then the Cauchy problem~\eqref{eq:base} admits a global-in-time mild solution. Moreover, if $u_0\geq 0$, then the solution is nonnegative. 
\end{thm}

\begin{rem}
\rm
~\begin{enumerate}
\item[(i)] The decay condition \eqref{Ass-GE0} is dictated by the scaling of \eqref{eq:base}: the
threshold $\sigma^*$ in \eqref{sigma} is exactly the borderline homogeneity induced by
\eqref{scaling}, which may be rewritten as
\begin{equation*}
u_\lambda(t,x)
=\lambda^{\sigma^*}u\!\left(\lambda^{2-b}t,\lambda x\right).
\end{equation*}

\item[(ii)] We have
\begin{equation*}
\frac{\sigma^*}{N}
=\frac{p_F-1}{p-1}
=\frac{1}{r_c},
\end{equation*}
where $r_c$ is defined in~\eqref{r-c}. Consequently,
\begin{equation*}
p>p_F(\alpha,b,N)
\quad\Longleftrightarrow\quad
r_c>1.
\end{equation*}
\item[(iii)] The smallness of $\kappa$ ensures that the Duhamel operator in \eqref{Duhamel} is contractive in a suitable time-weighted space. This condition is not merely technical; rather, it reflects the natural analogue of the small-data global existence phenomenon in the classical Fujita theory.

\item[(iv)] Theorem~\ref{Global-ex} is a direct consequence of the more general
Theorem~\ref{self} below; see also Corollary~\ref{Global}.
\end{enumerate}
\end{rem}

\medskip

Theorem~\ref{Global-ex} produces global mild solutions for a large class of small data. A natural
next step is to single out canonical global solutions that reflect the scaling structure of
\eqref{eq:base}. The critical decay $\sigma^*$ in \eqref{sigma} points to self-similar solutions
issued from homogeneous profiles, which act as nonlinear attractors for the long-time dynamics. We
emphasize that these self-similar solutions remain genuinely degenerate even in the
borderline case $\alpha=b$. Indeed, by Remark~\ref{rem:Fujita1}\,(v) the Fujita exponent then
coincides with the classical one, $p_F(b,b,N)=1+\frac{2}{N}$, independently of $b$; yet the scaling
law \eqref{scaling} and the critical exponent $\sigma^*$ still feel the degeneracy through the
temporal behavior. More precisely, the resulting profile satisfies
\begin{equation*}
  \|u_{\mathcal S}(t)\|_\infty \simeq t^{-\frac{\sigma^\ast}{2-b}}
  =t^{-\frac{2}{(2-b)(p-1)}},\qquad t>0,
\end{equation*}
which depends explicitly on $b$ and becomes faster as $b\to 2^-$. Thus, although the threshold between
blow-up and small-data global existence is classical when $\alpha=b$, the degeneracy of the
diffusion still governs the asymptotics through the parabolic scaling factor $2-b$. The following
result makes this precise.

\begin{thm}[{\tt Self-similar solutions}]\label{self0}
Let $N \ge 1$, $0 \le b < \min\{2,N\}$, and $\alpha > -\min\{N,2-b\}$. Assume $p > p_F(\alpha,b,N)$,
where $p_F(\alpha,b,N)$ is given by \eqref{Fuj-exp}, and consider the initial datum
\begin{equation}\label{Self}
    \varphi(x) = \omega(x)\,|x|^{-\sigma^*},
\end{equation}
where $\omega \in L^{\infty}(\mathbb{R}^N)$ is homogeneous of degree $0$ and $\|\omega\|_{\infty}$ is
sufficiently small. Then there exists a global mild self-similar solution $u_{\mathcal S}$ of
\eqref{eq:base} with initial datum $u_0=\varphi$, satisfying the self-similarity relation
\begin{equation}\label{self00}
    u_{\mathcal S}(t,x)
    = t^{-\frac{\sigma^*}{2-b}}\,
      u_{\mathcal S}\!\left(1,x\,t^{-\frac{1}{2-b}}\right),
    \qquad t>0,\quad x\in\mathbb{R}^N.
\end{equation}
Moreover, $u_{\mathcal S}$ attains the initial datum $\varphi$ in the sense that
\begin{equation*}
    u_{\mathcal S}(t)\longrightarrow\varphi
    \qquad\text{in }\mathcal{S}'(\mathbb{R}^N)
    \quad\text{as }t\to0^+.
\end{equation*}
\end{thm}

\begin{rem}
\rm
~\begin{enumerate}
\item[(i)] The profile \eqref{Self} is critical in the sense of \eqref{scaling}: it matches the
homogeneity associated with $\sigma^*$ and therefore lies exactly at the boundary between the regime
where linear decay dominates and the one where the nonlinearity leaves a persistent footprint at
large times.

\item[(ii)] When $\alpha=b$, the datum $\varphi$ has the same decay rate as in the standard nonlinear
heat equation ($\alpha=b=0$).

\item[(iii)] Nevertheless, by \eqref{self00}, even though $p_F=1+\frac{2}{N}$ when $\alpha=b$, the
time decay rate retains an explicit dependence on $b$.

\item[(iv)] The smallness of $\|\omega\|_{\infty}$ is the natural analogue of the smallness
assumption in Theorem~\ref{Global-ex}; it ensures that the fixed-point construction closes at the
critical spatial decay \eqref{Self}.
\end{enumerate}
\end{rem}

\medskip

The self-similar solutions of Theorem~\ref{self0} are distinguished global profiles at the
scaling-critical decay. Our last main result shows that they also organize the asymptotics of
general global mild solutions: depending on whether the tail of the initial datum is critical or
strictly subcritical, the solution either converges to the nonlinear self-similar profile or behaves
asymptotically like the linear semigroup $\bs_b(t)$.

\begin{thm}[{\tt Asymptotic behavior}]\label{behavior}
Let $N \ge 1$, $0 \le b < \min\{2,N\}$, and $\alpha > -\min\{N,2-b\}$. Assume $p > p_F(\alpha,b,N)$,
where $p_F(\alpha,b,N)$ is given by \eqref{Fuj-exp}, and let $u_0\in C(\R^N)$ satisfy
\begin{equation*}
    |u_0(x)| \le \frac{\kappa}{1 + |x|^{\sigma}},
    \qquad x \in \R^N,
\end{equation*}
for some sufficiently small $\kappa>0$, where
\begin{equation*}
    \sigma \ge \sigma^{*} := \frac{2 + \alpha - b}{p - 1}.
\end{equation*}
Assume in addition that
\begin{equation}\label{IC-ass}
u_0(x)=\omega(x)\,|x|^{-\sigma}, \qquad |x|\ge A,
\end{equation}
for some $A>0$, where $\omega \in L^{\infty}(\mathbb{R}^N)$ is homogeneous of degree $0$ and
$\|\omega\|_{\infty}$ is sufficiently small. Let $u$ be the unique global solution of \eqref{Duhamel}
given by Theorem~\ref{Global-ex}, and let $u_{\mathcal{S}}$ be the global self-similar solution of
\eqref{Duhamel} provided by Theorem~\ref{self0} with $\varphi(x) = \omega(x)\,|x|^{-\sigma^*}$. Then
the following hold.
\begin{enumerate}
\item \textsf{\rm\sc Nonlinear behavior.}
If $\sigma=\sigma^*$, then there exist $\delta>0$ and a constant $C>0$ such that
\begin{equation}\label{NB}
\|u(t)-u_{\mathcal{S}}(t)\|_{\infty}
\le C\, t^{-\frac{\sigma^*}{2-b}-\delta},
\qquad \forall\, t>0.
\end{equation}

\item \textsf{\rm\sc Linear behavior.}
If $\sigma^*<\sigma<N$, then there exist $\delta>0$ and a constant $C>0$ such that
\begin{equation}\label{LB}
\big\|u(t)-\bs_b(t)\big(\omega(\cdot)|\cdot|^{-\sigma}\big)\big\|_{\infty}
\le C\, t^{-\frac{\sigma}{2-b}-\delta},
\qquad \forall\, t>0.
\end{equation}
\end{enumerate}
\end{thm}

\begin{rem}
\rm
~\begin{enumerate}
\item[(i)] To the best of our knowledge, the asymptotics in Theorem~\ref{behavior} are new, even when
$\alpha=0$.

\item[(ii)] The dichotomy between \eqref{NB} and \eqref{LB} is governed by the comparison of $\sigma$ with $\sigma^*$: in the borderline case $\sigma=\sigma^*$, the solution exhibits a genuinely nonlinear long-time profile, given by the self-similar solution $u_{\mathcal{S}}$, whereas for the faster decay $\sigma>\sigma^*$, the solution becomes asymptotically linear in the sense of \eqref{LB}.

\item[(iii)] The rates in \eqref{NB}--\eqref{LB} display the intrinsic parabolic scaling of the
degenerate operator through the factor $2-b$: even when the Fujita threshold is classical for special
parameter choices, the large-time decay keeps a nontrivial dependence on $b$.
\end{enumerate}
\end{rem}

\begin{figure}[htbp]
\centering
\begin{tikzpicture}[x=1.7cm,y=1.0cm,line cap=round,line join=round,font=\small]

\fill[blue!9]  (0,-2) -- (2,0) -- (2,2.6) -- (0,2.6) -- cycle;
\fill[red!7]   (0,-2) -- (2,0) -- (2,-2.9) -- (0,-2.9) -- cycle;

\draw[gray!55,dashed,thick] (2,-2.9) -- (2,2.6);

\draw[->,black!70] (-0.7,0) -- (2.95,0) node[anchor=north west,black] {$b$};
\draw[->,black!70] (0,-3.15) -- (0,2.95) node[anchor=south east,black] {$\alpha$};

\draw[violet,line width=1.7pt] (0,-2) -- (0,2.6);                  
\draw[orange!85!black,line width=1.7pt] (0,0) -- (2,0);            
\draw[green!45!black,line width=1.4pt] (0,0) -- (2,2);             
\draw[red!75!black,dashed,line width=1.2pt] (0,-2) -- (2,0);       

\fill[black] (0,0) circle (1.7pt);
\fill[red!75!black] (0,-2) circle (1.6pt);
\fill[red!75!black] (2,0) circle (1.6pt);
\draw (2,0.08) -- (2,-0.08);
\node[font=\footnotesize,anchor=north,yshift=-3pt] at (2,0) {$2$};
\draw (0.05,-2) -- (-0.05,-2);
\node[font=\footnotesize,anchor=east,xshift=-3pt] at (0,-2) {$-2$};
\node[font=\footnotesize,anchor=north east,xshift=-1pt] at (0,0) {$0$};

\node[green!35!black,fill=white,inner sep=1.5pt,sloped,font=\footnotesize]
      at (1.52,1.52) {$\alpha=b$};
\node[red!65!black,fill=white,inner sep=1.5pt,sloped,font=\footnotesize]
      at (1.30,-0.70) {$\alpha=b-2$};
\node[orange!75!black,fill=white,inner sep=1.5pt,font=\footnotesize]
      at (1.10,0.32) {$\alpha=0$};
\node[violet,rotate=90,inner sep=1.5pt,font=\footnotesize]
      at (-0.18,1.45) {$b=0$};
\node[gray!55!black,rotate=90,inner sep=1.5pt,font=\footnotesize]
      at (2.17,1.15) {$b=2$};

\node[draw=blue!30,fill=white,rounded corners=2pt,inner sep=2.5pt,font=\footnotesize]
      at (0.97,2.22) {$p_F=1+\frac{2+\alpha-b}{N}$};
\node[align=center,font=\footnotesize,text=red!55!black] at (1.18,-2.28)
      {excluded:\ $\alpha<b-2$};
\node[align=center,font=\scriptsize,text=gray!60!black] at (2.52,-1.5)
      {$b\ge 2$\\ excluded};

\node[anchor=north,font=\footnotesize] at (1.1,-3.35) {%
 \begin{tabular}{@{}c@{\ }l@{\qquad}c@{\ }l@{}}
 \textcolor{blue!30}{\rule{7pt}{7pt}} & admissible: $0\le b<2$, $\alpha>b-2$ &
 \textcolor{red!22}{\rule{7pt}{7pt}} & excluded: $\alpha<b-2$\\[2pt]
 \textcolor{green!45!black}{\rule[2.5pt]{9pt}{1.3pt}} & $\alpha=b$:\ \ $p_F=1+\frac2N$ &
 \textcolor{violet}{\rule[2.5pt]{9pt}{1.5pt}} & $b=0$:\ \ $p_F=1+\frac{2+\alpha}{N}$\\[2pt]
 \textcolor{orange!85!black}{\rule[2.5pt]{9pt}{1.5pt}} & $\alpha=0$:\ \ $p_F=1+\frac{2-b}{N}$ &
 $\bullet$ & $(b,\alpha)=(0,0)$:\ \ $p_F=1+\frac2N$
 \end{tabular}};
\end{tikzpicture}
\caption{Parameter regimes and Fujita-type criticality for \eqref{eq:base} in dimension $N\ge2$.
The strip $0\le b<2$ is the degeneracy range of the diffusion, and within it the half-plane
$\alpha>b-2$ is admissible; the critical exponent is $p_F=1+\frac{2+\alpha-b}{N}$ throughout.
Three reference regimes are singled out: the diagonal $\alpha=b$, on which the classical Fujita
value $1+\frac2N$ is recovered; the horizontal line $\alpha=0$, which corresponds to the degenerate threshold
of \cite{FKS2019}; and the vertical line $b=0$, which corresponds to the Hardy--H\'enon heat equation. For $N=1$, the
mild theory is confined to $0\le b<1$ and the structural condition reads $\alpha>-1$.}
\label{Fig-Fuj} 
\end{figure}
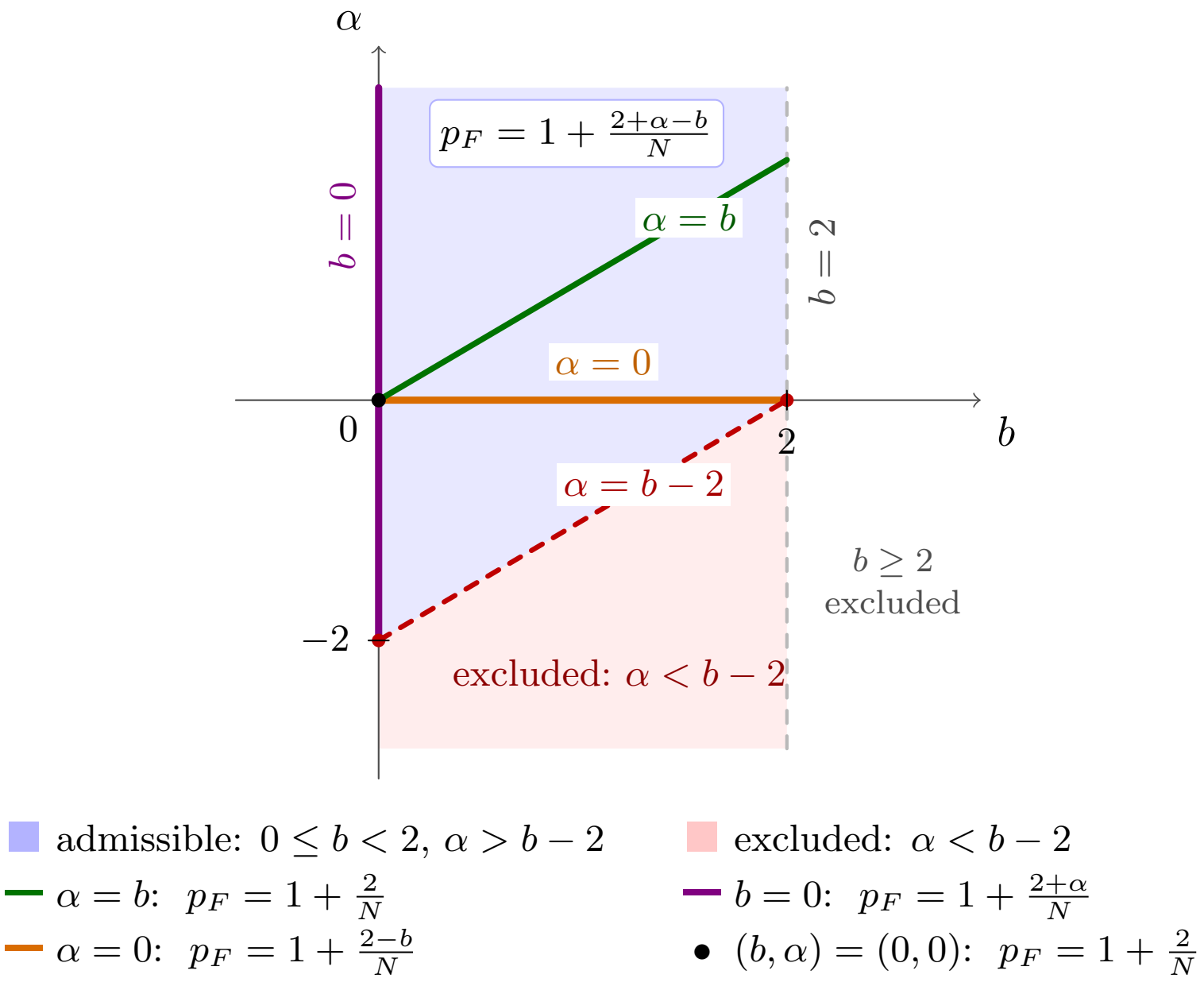

\medskip
Figure~\ref{Fig-Fuj} summarizes the admissible parameter range $(b,\alpha)$ considered in this work, along with the main reference regimes in dimension $N\geq2$. The half-plane $\alpha>b-2$ is the natural structural range in which the
weighted forcing is not too singular compared with the degeneracy of the diffusion near the origin.
The diagonal $\alpha=b$ recovers the classical Fujita exponent $p_F=1+\frac{2}{N}$; the horizontal
line $\alpha=0$, $b\neq0$ corresponds to the degenerate threshold of \cite{FKS2019}; and the vertical
line $b=0$, $\alpha\neq0$ corresponds to the Hardy--H\'enon heat equation. In the generic situation
$\alpha\neq0$, $b\neq0$, the critical exponent is shifted according to \eqref{Fuj-exp}, reflecting
the combined effect of diffusion degeneracy and Hardy--H\'enon forcing.

\medskip

\noindent\textbf{Organization of the paper.}
Section~\ref{sec:prelim} summarizes the main properties of the fundamental solution associated with $\Delta_b$, defined in~\eqref{eq:Delta-b}, and establishes the smoothing estimates for the semigroup $\bs_b(t)$ that underpin the mild solution theory.

Section~\ref{sec:blow} establishes the blow-up result in Theorem~\ref{Fujita1} by means of a test-function argument applied to the weak formulation~\eqref{weak-form}. Section~\ref{sec:global} is devoted to the construction of global mild solutions in the supercritical regime and to the proofs of Theorems~\ref{Global-ex} and~\ref{self0}. Finally, Section~\ref{sec:behavior} investigates the large-time dynamics and establishes the asymptotic dichotomy stated in Theorem~\ref{behavior}.

\medskip

\noindent\textbf{Notation and conventions.}
Throughout, $C$ denotes a generic positive constant, whose value may change from line to line. For nonnegative quantities $A$ and $B$, we write $A\lesssim B$ if there exists a constant $C>0$, independent of the relevant parameters, such that $A\le CB$. We write $A\simeq B$ if both $A\lesssim B$ and $B\lesssim A$. For $1\le r\le\infty$, we abbreviate the Lebesgue norm $\|\cdot\|_{L^r(\mathbb{R}^N)}$ by $\|\cdot\|_r$.


\section{Preliminaries}
\label{sec:prelim}

In this section, we collect the main analytic ingredients that will be used throughout the paper. We begin by introducing the function spaces naturally adapted to the weight $|x|^b$. We then recall the fundamental solution associated with the degenerate operator $\Delta_b$ introduced in~\eqref{eq:Delta-b}, together with its Gaussian bounds and self-similar structure. These properties lead to the smoothing estimates for the corresponding semigroup $\bs_b(t)$ defined in~\eqref{Sphi}, which constitute a key tool in the analysis of the nonlinear problem. Finally, we establish the continuity properties of $\bs_b(t)$ as $t\to0$, including the trace result needed later in the paper.

The section is organized so that the results appear in logical order, each statement relying only on material established earlier. In particular, the weighted $L^q_s$--$L^r_\nu$ smoothing estimate in Proposition~\ref{henon-kernel-est} is proved before the trace lemma in Proposition~\ref{Tempered}. 

\subsection{Functional spaces and analytic tools}

\subsubsection{Muckenhoupt and doubling classes}

\begin{defi}[Muckenhoupt class $A_r$]
A nonnegative locally integrable function $w$ belongs to the {Muckenhoupt class $A_r$},
$1 < r < \infty$, if there exists $C>0$ such that, for every ball $B \subset \mathbb{R}^N$,
\begin{equation}\label{classe}
    \left( \frac{1}{|B|} \int_B w(x) \, dx \right)
    \left( \frac{1}{|B|} \int_B w(x)^{-\frac{1}{r-1}} \, dx \right)^{r-1} \leq C < \infty .
\end{equation}
We write $A_\infty = \displaystyle\bigcup_{r>1} A_r$, and recall the monotonicity
\begin{equation}\label{Ar1}
    A_{r_1}\subset A_{r_2}\quad\hbox{whenever}\quad  r_2\geq r_1 .
\end{equation}
\end{defi}

A direct computation shows that the model weight $w(x) = |x|^{b}$ lies in $A_r$ if and only if
$-N < b < N(r-1)$. In particular, $w\in A_{1+\frac{2}{N}}$ when $-N < b < 2$, and $w\in A_2$
when $-N < b < N$.

\begin{defi}[Doubling class $D_\mu$]
A nonnegative locally integrable function $w$ belongs to $D_\mu$ ($\mu>0$) if there exists
$C>0$ such that
\begin{equation*}
\int_{B_{sR}(y)} w(x)\,dx \leq C\, s^{N\mu}\int_{B_R(y)} w(x)\,dx,
\qquad \forall\; y\in\R^N,\; s\geq 1,\; R>0 .
\end{equation*}
\end{defi}

For the proof of the following lemma and for background on Muckenhoupt weights, we refer to \cite{GUI2, GUI1, chia, Fabes, Muckenhoupt}.
\begin{lem}\label{criteria}
The weight $w(x) = |x|^b$ enjoys the following properties.
\begin{enumerate}[label=(\roman*)]
 \item {$A_2$ membership:} for $N \geq 2$ and $0 \leq b < 2$ one has
 $A_{1+\frac{2}{N}}\subset A_2$, hence $w\in A_2$.
 \item {Weighted Poincar\'e inequality:} since $w \in A_2$, there is $c > 0$ such that, for
 every ball $B \subset \mathbb{R}^N$ and every Lipschitz function $f$ on $\overline{B}$,
    \begin{equation} \label{eq:poincare}
        \left( \int_B |f - f_B|^q w \, dx \right)^{1/q}
        \leq c\,|B|^{\frac{1}{N}} \left( w(B) \right)^{\frac{1}{q}-\frac{1}{2}}
        \left( \int_B |\nabla f|^2 w \, dx \right)^{1/2},
    \end{equation}
    where $q > 2$ and $f_B = \frac{1}{|B|} \int_B f \, dx$.
 \item {Doubling property:} $w$ belongs to $D_\mu$ with $\mu = 1 + b/N$.
 \item {Strong $A_\infty$ condition:} for $N \geq 1$ and $0 \leq b < 2$, the function
 $w^{-N/2}$ is a strong $A_\infty$ weight.
\end{enumerate}
\end{lem}

\subsubsection{Weighted Lebesgue spaces}
For $1 \leq r \leq \infty$ and $\mu \geq 0$, the {weighted Lebesgue space}
$L^{r}_{\mu}(\mathbb{R}^N)$ is defined by
\begin{equation}\label{WLebesgue}
  L^{r}_{\mu}(\mathbb{R}^N) = \left\{ f: \mathbb{R}^N \to \mathbb{R}
  \text{ measurable} : |\cdot|^{\mu}f \in L^{r}(\mathbb{R}^N) \right\},
\end{equation}
endowed with the norm
\begin{equation}\label{Norm-weighted}
 \|f\|_{L^{r}_{\mu}}=\big\||\cdot|^{\mu}f\big\|_{r} .
\end{equation}
Two facts will be used repeatedly.
\begin{enumerate}[label=(\roman*)]
    \item {Density} (\cite[Theorem~1.1]{17}): if $1<r<\infty$ and $\mu\geq 0$ satisfy
    \begin{equation}\label{r-mu-denisty}
        \frac{1}{r}+\frac{\mu}{N}<1 ,
    \end{equation}
    then $C_{c}^{\infty}(\R^N)$ is dense in $L^r_{\mu}(\R^N)$.
    \item {Interpolation:} let $s_1, s_2 \geq 0$, $q_1, q_2 \in [1, \infty]$ and
    $\theta \in [0,1]$, and set
    \begin{equation*}
        \frac{1}{q} = \frac{\theta}{q_1} + \frac{1-\theta}{q_2}, \qquad
        s = \theta s_1 + (1-\theta) s_2 .
    \end{equation*}
    If $f \in L^{q_1}_{s_1}(\mathbb{R}^N) \cap L^{q_2}_{s_2}(\mathbb{R}^N)$, then
    $f \in L^q_s(\mathbb{R}^N)$ and
    \begin{equation}\label{interweight}
        \|f\|_{L^{q}_{s}} \leq \|f\|_{L^{q_1}_{s_1}}^{\theta}\,\|f\|_{L^{q_2}_{s_2}}^{1-\theta} .
    \end{equation}
\end{enumerate}

\subsubsection{Lorentz spaces}
For a measurable function $f:\mathbb{R}^N\to\mathbb{R}$, we define its distribution function and decreasing rearrangement by
\begin{equation}\label{df}
    d_f(\lambda) = \left|\{x \in \R^N : |f(x)| > \lambda\}\right|, \quad \lambda > 0,
\end{equation}
\begin{equation}\label{fd}
    f^*(t) = \inf \{\lambda > 0 : d_f(\lambda) \le t\} .
\end{equation}
For $1 \le r \le \infty$ and $1 \le q \le \infty$, the {Lorentz space} $L^{r,q}(\R^N)$
consists of those $f$ for which
\begin{equation}\label{Lorentznorm}
    \|f\|_{L^{r,q}} := \left\|t^{\frac{1}{r} - \frac{1}{q}} f^*(t)\right\|_{L^q((0,\infty))}
\end{equation}
is finite. We shall use the following standard properties (see \cite{Bergh,fourier,PGL}).
\begin{enumerate}[label=(\roman*)]
\item {Translation invariance:} for $y\in\R^N$ and $\tau_y f(x)=f(x-y)$ one has
$d_{\tau_y f}=d_f$, hence
\begin{equation}\label{translation-invariant}
    \|\tau_yf\|_{L^{r,q}}=\|f\|_{L^{r,q}}.
\end{equation}
    \item For $r=q$, $L^{r,r} = L^r$; for $q = \infty$, $L^{r,\infty}$ is the weak-$L^r$ space.
    \item For $1 \leq r \leq \infty$ and $1 \leq q_1 < q_2 \leq \infty$,
    \begin{equation}\label{injection}
        L^{r,q_1} \hookrightarrow L^{r,q_2}; \quad \text{in particular } L^{r,1} \subset L^r \subset L^{r,\infty} .
    \end{equation}
    \item {H\"older inequality:} if $1 < r_1, r_2 < \infty$ with $1/r_1 + 1/r_2 = 1$, then for
    $f \in L^{r_1,1}$ and $g \in L^{r_2,\infty}$,
    \begin{equation}\label{HolderLorentz}
        \|fg\|_{L^1} \leq C\, \|f\|_{L^{r_1,1}}\, \|g\|_{L^{r_2,\infty}} .
    \end{equation}
    \item {Interpolation} (\cite{Bergh} and~\cite[Proposition 2.2, Eq.~(14)]{JFA2013}
): for $1 < r \le \infty$ and $1 \le q \le \infty$,
    \begin{equation}\label{interLorentz}
        L^{r,q}=[L^1,L^{\infty}]_{\theta,q}, \qquad \theta=1-\frac{1}{r}
    \end{equation}
    \item $|x|^{-N/r}\in L^{r,\infty}(\mathbb{R}^N)$.
    \item For the dilation $D_{\lambda}\varphi(x) = \varphi(\lambda x)$,
    \begin{equation}\label{Lorentzdilation}
        \|D_{\lambda}\varphi\|_{L^{r,q}} = \lambda^{-N/r} \|\varphi\|_{L^{r,q}} .
    \end{equation}
    \item {Hardy--Littlewood inequality:} for a nonnegative measurable $f$ and a measurable
    $E \subset \mathbb{R}^N$ of finite measure,
    \begin{equation}\label{HLI}
        \int_E f(x) \, dx \leq  \int_{E^*} f^*(x) \, dx ,
    \end{equation}
   where $E^*$ is the symmetric rearrangement of $E$. In particular,
   $\big(B_r(y)\big)^* = B_r(0)$, and for $f(x) = |x|^{-\gamma}$ with $\gamma > 0$ one has $f^* = f$.
\end{enumerate}

\subsection{The degenerate heat kernel}
\label{subsec:fundamental}
Let $N\geq 1$ and $0\leq b<\min\{N,2\}$, and consider the linear degenerate equation
\begin{equation}\label{eq0:base}
\partial_t u - \Div\!\left(|x|^{b}\,\nabla u\right) = 0, \qquad (x,t)\in\R^N\times(0,\infty) .
\end{equation}
We denote by $G_b(x,y,t)$ the fundamental solution of \eqref{eq0:base} with pole at $(y,0)$. Its
basic properties (see \cite{CAS, FKS2019, GUI1, Nash}) are as follows.
\begin{enumerate}[label=(\roman*)]
  \item {Mass conservation:} for all $x, y \in \R^N$ and $t > 0$,
  \begin{equation}\label{P1}
    \int_{\R^N} G_b(x,y,t) \, dx = 1 \quad \text{and} \quad \int_{\R^N} G_b(x,y,t) \, dy = 1 .
  \end{equation}
\item {Chapman--Kolmogorov identity:} for all $x, y \in \R^N$ and $t > s > 0$,
\begin{equation}\label{P2}
    G_b(x,y,t) = \int_{\R^N} G_b(x,\xi,t-s) \, G_b(\xi,y,s) \, d\xi .
\end{equation}
\item {Positivity, continuity, symmetry:} $G_b$ is nonnegative and continuous for
$(x,t) \neq (y,0)$; moreover it is symmetric,
\begin{equation*}
G_b(x,y,t)=G_b(y,x,t),
\end{equation*}
since $\Delta_b=\Div(|x|^b\nabla\cdot)$ is formally self-adjoint with respect to Lebesgue measure
(see \cite{chia,GUI1}).
\item {Gaussian bounds for $t>0$:} for $N \geq 1$ and $0 \leq b < \min\{N,2\}$, the weight
$\omega(x) = |x|^b$ satisfies the hypotheses of~\cite[Theorems B and C]{GUI1}. Indeed, by
Lemma~\ref{criteria}, $\omega$ is an $A_{2}$ weight with doubling exponent $1+b/N$; the doubling
constraint $\frac{d_1+d_2}{2} < 1 + \frac{2}{N}$ holds with $d_1 = d_2 = 1 + b/N$, which is exactly
$b < 2$; and the weighted Poincar\'e inequality \eqref{eq:poincare} is available. Theorems~B and~C
of \cite{GUI1} therefore yield two-sided Gaussian estimates for $G_b$. With
$\omega_1=\omega_2=\omega=|x|^b$, the lower bound of \cite[Theorem~B, p.\,1290]{GUI1} reads
 \begin{equation}\label{eq:GW_lower}
G_b(x,y,t) \geq C\,\max\!\left\{
  \frac{1}{|\Omega_\rho(y,t)|},\;\frac{1}{|\Omega_\rho(x,t)|}
\right\}
\exp\!\left(-c\,\frac{\rho(x,y)^{2}}{t}\right),
\end{equation}
where
\begin{equation}\label{rho}
\rho(x,y)^{2} := \frac{|x-y|^{N+2}}{\omega\!\left(B_{|x-y|}(y)\right)},
\qquad
\omega\!\left(B_R(y)\right) := \int_{B_R(y)}|z|^{b}\,dz ,
\end{equation}
\begin{equation}\label{Omega}
\Omega_\rho(\xi,t) := \bigl\{\eta\in\R^N : \rho(\xi,\eta)^{2}\leq t\bigr\}, \qquad t>0 .
\end{equation}
The upper bound of \cite[Theorem~C, p.\,1291]{GUI1} reads
\begin{equation} \label{eq:GW_upper_raw}
G_b(x,y,t) \leq \frac{C}{\sqrt{|\Omega_\rho(y,t)|\,|\Omega_\rho(x,t)|}}\;
e^{C\left[\Phi(\Omega_\rho(x,t))+\Phi(\Omega_\rho(y,t))\right]}
\exp\!\left(-c\,\frac{\rho(x,y)^{2}}{t}\right),
\end{equation}
where, for a bounded measurable set $E\subset\R^N$,
\begin{equation*}
\Phi(E) := 1+ \left(\frac{1}{|E|}\int_E |z|^{-bN/2}\,dz\right)^{\!-2/N}
    \left(\frac{1}{|E|}\int_E |z|^{b}\,dz\right)^{\!-1} ,
\end{equation*}
which is bounded because $|x|^b\in A_{1+\frac{2}{N}}$. Consequently, \eqref{eq:GW_upper_raw}
simplifies to
\begin{equation}\label{eq:GW_upper}
G_b(x,y,t) \leq \frac{C}{\sqrt{|\Omega_\rho(y,t)|\,|\Omega_\rho(x,t)|}}
\;\exp\!\left(-c\,\frac{\rho(x,y)^{2}}{t}\right) .
\end{equation}
\end{enumerate}

The kernel inherits the parabolic self-similarity of \eqref{eq0:base}.

\begin{prop}\label{self-formkernel}
The kernel $G_b( x, y,t)$ has the self-similar form
   \begin{equation}\label{selfformkernel}
 G_b( x, y,t)=t^{-\frac{N}{2-b}}\,G_b\!\left(\frac{x}{t^{\frac{1}{2-b}}},\frac{y}{t^{\frac{1}{2-b}}},1\right).
\end{equation}
\end{prop}
\begin{proof}[Proof of Proposition \ref{self-formkernel}]
Let $u$ solve \eqref{eq0:base} with datum $u_0$, and set $u_{\lambda}(x,t)= u(\lambda x, \lambda^{2-b} t)$.
Using \eqref{Sphi} and the change of variables $z = \lambda y$,
\begin{equation*}
u_{\lambda}(x,t) = \int_{\mathbb{R}^N} G_b(x, y, t)\, u_0(\lambda y) \, dy
=\int_{\R^N}\lambda^{-N}G_b(x,\lambda^{-1} z,t)\,u_{0}(z)\,dz .
\end{equation*}
On the other hand, evaluating $u$ at $\xi = \lambda x$, $\tau = \lambda^{2-b} t$,
\begin{equation*}
  u(\xi, \tau)= \int_{\R^N}\lambda^{-N}G_b(\lambda^{-1}\xi,\lambda^{-1} z,\lambda^{b-2} \tau)\,u_{0}(z)\,dz
  = \int_{\mathbb{R}^N} G_b(\xi, z, \tau) \,u_0(z) \, dz .
\end{equation*}
By uniqueness of the kernel, comparing the two representations gives the scaling law
\begin{equation*}
  G_b(x, y, t) = \lambda^N G_b(\lambda x, \lambda y, \lambda^{2-b} t),
\end{equation*}
and the choice $\lambda^{-1} = t^{1/(2-b)}$ yields \eqref{selfformkernel}.
\end{proof}

It is convenient to record the Gaussian bounds in the explicit pointwise form used in the sequel.

\begin{prop}[Upper and lower bounds]\label{up-low}
Let $N\geq 1$ and $0\leq b<\min\{N,2\}$. There exist positive constants $c_1,c_2,C_1,C_2$,
depending only on $N$ and $b$, such that for all $t>0$ and $x,y\in\R^N$,
\begin{equation}\label{upper1}
G_b(x,y,t)\leq  c_2 \,t^{-\frac{N}{2-b}}
\begin{cases}
\exp\!\left(-C_1\,\dfrac{|x-y|^{2}\,|y|^{-b}}{t}\right),
  & \text{if } |x-y|< |y|, \\[6pt]
\exp\!\left(-C_1\,\dfrac{|x-y|^{2-b}}{t}\right),
  & \text{if } |x-y|\geq |y|,
\end{cases}
\end{equation}
and
\begin{equation}\label{Lower1}
G_b(x,y,t)\geq c_1
\min\!\left\{  t^{-\frac{N}{2-b}},\; t^{-\frac{N}{2}}|y|^{-\frac{Nb}{2}},\;
   t^{-\frac{N}{2}}|x|^{-\frac{Nb}{2}}\right\}
\exp\!\left(-C_2\,\frac{|x-y|^{2-b}}{t}\right).
\end{equation}
\end{prop}

\begin{proof}[Proof of Proposition \ref{up-low}]
By the $A_{1+2/N}$ condition on $\omega(x)=|x|^b$ and \eqref{rho},
\begin{equation}\label{rho_equiv}
\rho(x,y)^{2} \geq C \left(\int_{B_{|x-y|}(y)}|z|^{-\frac{bN}{2}}\,dz\right)^{\frac{2}{N}} .
\end{equation}
For $z\in B_{|x-y|}(y)$ we have $|z|\leq |x-y|+|y|$, hence
\begin{equation*}
     \int_{B_{|x-y|}(y)}|z|^{-\frac{bN}{2}}\,dz
     \geq (|x-y|+|y|)^{-\frac{bN}{2}}\!\!\int_{ B_{|x-y|}(y)}\!\!dz
     = c \,(|x-y|+|y|)^{-\frac{bN}{2}}|x-y|^{N},
\end{equation*}
which yields the piecewise lower bound
\begin{equation}\label{rholower}
 \rho(x,y)^{2}\geq C_1\left\{
             \begin{array}{ll}
           |x-y|^{2}|y|^{-b}, & \hbox{if}\; |x-y|\leq |y|,\\[4pt]
             |x-y|^{2-b}, & \hbox{if}\; |x-y|\geq |y| .
           \end{array}
           \right.
\end{equation}
For the upper bound on $\rho$, H\"older's inequality gives, for any ball $B$,
\begin{equation*}
    |B|= \int_{B}\omega^{\frac{1}{p}}\omega^{\frac{-1}{p}}\,dx
    \leq\left(\int_{B}\omega\,dx\right)^{\frac{1}{p}}\left(\int_{B}\omega^{\frac{-1}{p-1}}\,dx\right)^{\frac{p-1}{p}} ;
\end{equation*}
taking $\omega(x)=|x|^b$, $B=B_{|x-y|}(y)$ and $p=1+\frac{2}{N}$,
\begin{equation*}
|B_{|x-y|}(y)|^{\frac{2}{N}+1} \leq\omega(B_{|x-y|}(y))\left(\int_{B_{|x-y|}(y)} |z|^{\frac{-bN}{2}}\,dz\right)^{\frac{2}{N}} ,
\end{equation*}
so that, by \eqref{rho},
\begin{equation}\label{Meas00}
    \rho(x,y)^{2}\leq  C\left(\int_{B_{|x-y|}(y)}|z|^{-\frac{bN}{2}}\,dz\right)^{\frac{2}{N}} .
\end{equation}
By the Hardy--Littlewood inequality \eqref{HLI},
\begin{equation*}
   \int_{B_{|x-y|}(y)}|z|^{-\frac{bN}{2}}\,dz\leq\int_{ B_{|x-y|}(0)}|z|^{-\frac{bN}{2}}\,dz = c \,|x-y|^{\frac{N}{2}(2-b)} ,
\end{equation*}
whence
\begin{equation}\label{rhoupper}
    \rho(x,y)^{2} \leq C_2\, |x-y|^{2-b} .
\end{equation}
We now estimate $|\Omega_{\rho}(y,t)|$ defined in \eqref{Omega}. By \eqref{rhoupper}, the condition
$\rho(x,y)^{2}\leq t$ holds whenever $C_2 \,|x-y|^{2-b} \leq t$, i.e.\ $|x-y|\leq (C_2^{-1}t)^{1/(2-b)}$;
therefore
\begin{equation}\label{omegalower}
|\Omega_{\rho}(y,t)| \geq  c_2 \, t^{\frac{N}{2-b}} .
\end{equation}
From the lower bound \eqref{rholower}, membership $x\in\Omega_{\rho}(y,t)$ forces:
\begin{itemize}
  \item if $|x-y|\leq|y|$: $\;C_1\,|x-y|^{2}|y|^{-b}\leq t$, i.e.\
        $\Omega_{\rho}(y,t)\subseteq B_{(C_1^{-1}t|y|^b)^{1/2}}(y)$;
  \item if $|x-y|\geq|y|$: $\;C_1\,|x-y|^{2-b}\leq t$, i.e.\
        $\Omega_{\rho}(y,t)\subseteq B_{(C_1^{-1}t)^{1/(2-b)}}(y)$.
\end{itemize}
Combining both cases,
\begin{equation}\label{omegaupper}
    |\Omega_{\rho}(y,t)|\leq c_1 \left\{
            \begin{array}{ll}
        t^{\frac{N}{2}}|y|^{\frac{Nb}{2}}, & \hbox{if}\; t\leq |y|^{2-b},\\[4pt]
            t^{\frac{N}{2-b}}, & \hbox{if}\; t\geq |y|^{2-b} .
           \end{array}
           \right.
\end{equation}
Substituting \eqref{rholower} and \eqref{omegalower} into \eqref{eq:GW_upper} gives \eqref{upper1},
while substituting \eqref{rhoupper} and \eqref{omegaupper} into \eqref{eq:GW_lower} gives
\eqref{Lower1}.
\end{proof}

From the bounds above, we extract the size estimates on which the linear theory rests.

\begin{prop}\label{estimations}
 Let $N\geq1$ and $0\le b<\min\{2,N\}$.
    \begin{enumerate}[label=(\roman*)]
    \item For all $x,y\in\R^N$ and $t>0$,
  \begin{equation}\label{eq:G-b-upper}
   G_b(x,y,t)\le c_2\,  t^{-\frac{N}{2-b}} .
  \end{equation}
  \item For $1\leq r\leq \infty$ there exists $C>0$ such that
  \begin{equation}\label{eq:G-b-r}
     \|G_b(x,\cdot,t)\|_r\leq C\,t^{-\frac{N}{2-b}\left(1-\frac{1}{r}\right)},\quad
     \|G_b(\cdot,y,t)\|_r\leq C\,t^{-\frac{N}{2-b}\left(1-\frac{1}{r}\right)} .
  \end{equation}
   \item For $1\leq r<\infty$ there exists $C>0$ such that
\begin{equation}\label{G02}
    \|G_{b}(x,\cdot,t)\|_{L^{r,1}}\leq C \,t^{-\frac{N}{2-b}\left(1-\frac{1}{r}\right)}, \qquad \forall\, x\in\R^N,\;t>0 .
\end{equation}
\end{enumerate}
 \end{prop}
\begin{proof}
\textbf{(i)} is \eqref{upper1} evaluated on the diagonal branch. \textbf{(ii)} follows by
interpolation from \eqref{eq:G-b-upper} and \eqref{P1} (see also \cite{FKS2019}). \textbf{(iii)} At
the endpoint $r=1$, \eqref{P1} gives $\|G_{b}(x,\cdot,t)\|_{L^{1,1}}=\|G_{b}(x,\cdot,t)\|_{L^{1}}=1$.
For $1<r<\infty$, the real-interpolation identity \eqref{interLorentz} with $q=1$, namely
$[L^{1},L^{\infty}]_{1-\frac1r,1}=L^{r,1}$ (see also \cite[Proposition~2.2]{JFA2013}), combined with
\eqref{eq:G-b-upper} and \eqref{eq:G-b-r}, yields
\begin{equation*}
\|G_{b}(x,\cdot,t)\|_{L^{r,1}}
\le C\,\|G_{b}(x,\cdot,t)\|_{L^{1}}^{1/r}\,\|G_{b}(x,\cdot,t)\|_{L^{\infty}}^{1-\frac1r}
\le C\, t^{-\frac{N}{2-b}\left(1-\frac1r\right)} .
\end{equation*}
\end{proof}

\begin{rem}
\rm
The estimates of Proposition~\ref{estimations} are obtained in \cite{FKS2019} only for $0\le b<1$;
here they hold on the full range $0\le b<\min\{2,N\}$, as a direct consequence of the
Guti\'errez--Wheeden bounds (Proposition~\ref{up-low}) and the mass conservation \eqref{P1}.
\end{rem}

\subsection{Smoothing estimates for the linear semigroup}

\begin{prop}\label{esimate}
Let $N\geq1$, $0\leq b<\min\{2,N\}$, and $1\leq q\leq r\leq\infty$. Then there exists a constant $C>0$ such that, for every $\varphi\in L^q(\mathbb{R}^N)$,
\begin{equation}\label{G1}
    \|\bs_b(t)\varphi\|_{r}\le C \,t^{-{\frac{N}{2-b}\left(\frac{1}{q}-\frac{1}{r}\right)}}\|\varphi\|_{q},\qquad \forall\,t>0 ,
\end{equation}
where $\bs_b(t)\varphi$ is defined in \eqref{Sphi}. Moreover, when $r=q$, the constant can be chosen as $C=1$.
\end{prop}
\begin{proof}
The estimate~\eqref{G1} was proved in \cite[(G1), p.~12]{FKS2019} for the range $0\leq b<1$. The same argument extends to the full range
$0\leq b<\min\{2,N\}$. For completeness, we provide the details.

As observed in \cite{FKS2019}, since the fundamental solution $G_b$ is not translation-invariant, the usual Young inequality cannot be applied directly. Fix $t>0$, $1\leq q\leq r\leq\infty$, and $\varphi\in L^q(\mathbb{R}^N)$. By H\"older's inequality and~\eqref{eq:G-b-r}, we obtain

\begin{equation*}
\|\bs_b(t)\varphi\|_\infty
\leq C_0 t^{-\frac{N}{(2-b)q}}\|\varphi\|_q,
\end{equation*}

where $C_0=C_0(N,b)>0$ depends only on $N$ and $b$.

On the other hand, using the mass conservation property~\eqref{P1}, Jensen's inequality, and Fubini's theorem, we obtain, for $q<\infty$,
\begin{equation}
\label{eq:L-q-contraction}
\begin{split}
\|\bs_b(t)\varphi\|_q^q
&\leq \int_{\mathbb{R}^N}
\left(\int_{\mathbb{R}^N}G_b(x,y,t)|\varphi(y)|\,dy\right)^q dx\\
&\leq \int_{\mathbb{R}^N}
\left(\int_{\mathbb{R}^N}G_b(x,y,t)|\varphi(y)|^q\,dy\right)dx\\
&= \int_{\mathbb{R}^N}|\varphi(y)|^q
\left(\int_{\mathbb{R}^N}G_b(x,y,t)\,dx\right)dy\\
&=\|\varphi\|_q^q.
\end{split}
\end{equation}
Thus, $\bs_b(t)$ is a contraction on $L^q(\mathbb{R}^N)$.

For $q\leq r<\infty$, interpolation between the $L^q$ and $L^\infty$ estimates gives
\begin{equation*}
\begin{aligned}
\|\bs_b(t)\varphi\|_r
&\leq
\|\bs_b(t)\varphi\|_\infty^{\frac{r-q}{r}}
\|\bs_b(t)\varphi\|_q^{\frac{q}{r}}\\
&\leq
C_0^{\frac{r-q}{r}}
t^{-\frac{N}{2-b}\left(\frac1q-\frac1r\right)}
\|\varphi\|_q.
\end{aligned}
\end{equation*}

The case $r=\infty$ follows directly from the first estimate. This proves~\eqref{G1}.
\end{proof}

The nonlinear analysis requires the sharper \emph{weighted} smoothing estimate between the spaces
$L^q_s$ and $L^r_\nu$. This is the central linear estimate of the paper; it underlies the
contraction arguments of Sections~\ref{sec:global}--\ref{sec:behavior} as well as the trace
result in Proposition~\ref{Tempered} below.

\begin{prop}
\label{henon-kernel-est}
Let $N\geq 1$, $0\leq b<\min\{2, N\}$, $1<q\leq r\leq \infty$ and $0\leq \nu\leq s < N$ with
\begin{equation}
\label{eq:relation-r-q}
\frac{1}{r}+\frac{\nu}{N}\;\leq\;\frac{1}{q}+\frac{s}{N}\;<\;1 .
\end{equation}
Then there exists $C:=C(N,r,q,b,s,\nu)>0$ such that
\begin{equation}\label{eq1:mainest}
\|\bs_b(t)\varphi\|_{L^{r}_{\nu}}\leq C\,t^{-\frac{N}{2-b}\left[\big(\frac{1}{q}+\frac{s}{N}\big)-\big(\frac{1}{r}+\frac{\nu}{N}\big)\right]}\;\|\varphi\|_{L^{q}_{s}},\qquad \forall\, t>0,\quad \forall\, \varphi\in L^{q}_{s}(\R^N) .
\end{equation}
\end{prop}
\begin{rem}
\rm The restriction $q \le r$ can presumably be removed, and $\nu,s$ allowed to be negative. As the
present formulation suffices for our purposes, we do not pursue this here (see~\cite{CITT}).
\end{rem}
\begin{proof}[Proof of Proposition~\ref{henon-kernel-est}]
By \eqref{Norm-weighted} and the representation \eqref{Sphi},
\begin{equation*}
    \left\|\bs_b(t)\varphi\right\|_{L^r_\nu}= \left\||\cdot|^{\nu}\,\bs_b(t)\varphi\right\|_{r}
    = \left\|  \int_{\mathbb{R}^N} |\cdot|^\nu\,G_b(\cdot, y, t)\, \varphi(y) \, dy \right\|_r .
\end{equation*}
Using $|x|^\nu \leq C\,(|y|^\nu + |x-y|^\nu)$ for $\nu>0$, we split
\begin{equation} \label{decomp}
    \|\bs_b(t)\varphi\|_{L^r_\nu} \leq C\, \left( \mathcal{J}_1(t) + \mathcal{J}_2(t) \right),
\end{equation}
where
\begin{equation*}
    \mathcal{J}_1(t) = \left\| \int_{\mathbb{R}^N} |y|^\nu G_b(\cdot, y, t) |\varphi(y)| \, dy \right\|_r,\quad
    \mathcal{J}_2(t) = \left\| \int_{\mathbb{R}^N} |\cdot-y|^\nu G_b(\cdot, y, t) |\varphi(y)|\, dy \right\|_r .
\end{equation*}

{\it  Step 1.} Estimate of $\mathcal{J}_1(t)$.

Isolating the $L^q_s$ norm of $\varphi$,
\begin{equation*}
    \mathcal{J}_1(t) = \left\| \int_{\mathbb{R}^N} |y|^{-(s-\nu)} G_{b}(\cdot,y,t)^{\frac{q-1}{q}}G_{b}(\cdot,y,t)^{\frac{1}{q}}  |y|^s |\varphi(y)| \, dy \right\|_r ,
\end{equation*}
and applying H\"older's inequality with $1=\frac{q-1}{q}+\frac{1}{q}$,
\begin{equation}\label{q-norm20}
\begin{split}
  & \int_{\R^N}|y|^{-(s-\nu)}G_{b}(x,y,t)^{\frac{q-1}{q}}G_{b}(x,y,t)^{\frac{1}{q}}|y|^{s}|\varphi(y)|\,dy \\
 &\leq \left(\int_{\R^N}|y|^{\frac{-q(s-\nu)}{q-1}}G_{b}(x,y,t)\,dy\right)^{\frac{q-1}{q}}\left(\int_{\R^N}G_{b}(x,y,t)|y|^{sq}|\varphi(y)|^{q}\,dy\right)^{\frac{1}{q}}\\
  &\leq\left\||\cdot|^{\frac{-q(s-\nu)}{q-1}}G_{b}(x,\cdot,t) \right\|_{1}^{\frac{q-1}{q}}\left( \bs_b(t)(|\cdot|^{qs}|\varphi|^q)(x) \right)^{\frac{1}{q}} .
 \end{split}
\end{equation}
The first factor is controlled by H\"older's inequality in Lorentz spaces \eqref{HolderLorentz} with
$1=\frac{1}{q_{1}}+\frac{(s-\nu)q}{N(q-1)}$ and $\frac{s-\nu}{N}+\frac{1}{q}<1$, together with the
kernel estimate \eqref{G02} and $|\cdot|^{-(s-\nu)} \in L^{\frac{N}{s-\nu}, \infty}(\mathbb{R}^N)$:
 \begin{equation}\label{q-norm0}
 \left\||\cdot|^{\frac{-q(s-\nu)}{q-1}}G_{b}(x,\cdot,t) \right\|_{1}
 \leq C\,\left\| G_{b}(x,\cdot,t)\right\|_{L^{q_1,1}}\,\left\||\cdot|^{\frac{-q(s-\nu)}{q-1}}\right\|_{L^{\frac{N(q-1)}{(s-\nu)q},\infty}}
 \leq C\, t^{\frac{-(s-\nu)q}{(2-b)(q-1)}} .
  \end{equation}
Combining \eqref{q-norm20}, \eqref{q-norm0} and \eqref{G1},
\begin{equation}\label{q0-norm}
 \mathcal{J}_1(t)\leq C\, t^{\frac{-(s-\nu)}{2-b}}\left\|\bs_b(t)(|\cdot|^{qs}\varphi^q)\right\|_{r/q}^{1/q}
 \leq C\, t^{\frac{-N}{2-b}\left(\frac{1}{q}-\frac{1}{r}\right)-\frac{(s-\nu)}{2-b}}\,  \| \varphi\|_{L^{q}_{s}} .
 \end{equation}

{\it  Step 2.} Estimate of $\mathcal{J}_2(t)$.

Decompose $\mathbb{R}^N=E_1\cup E_2$, where
$E_1 = \{|y| > |x-y|\}$ and $E_2 = \{|y| \leq |x-y|\}$. On $E_1$, we have $|x-y|^\nu<|y|^\nu$, so the corresponding contribution is bounded by $\mathcal{J}_1(t)$. Hence,
\begin{equation*}
 \mathcal{J}_2(t) \leq \left\| \int_{E_2}  |x-y|^\nu\, G_b(x,y,t)  \,|\varphi(y)|\, dy \right\|_r+\mathcal{J}_1(t) .
\end{equation*}
On $E_2$, H\"older's inequality with conjugate exponents $q$ and $\frac{q}{q-1}$ yields
\begin{align} \label{qnorm}
    \int_{E_2} & |x-y|^\nu G_{b}(x,y,t) |\varphi(y)| \, dy \nonumber \\
    &= \int_{\R^N} |x-y|^\nu \;G_{b}(x,y,t)^{\frac{q-1}{q}} \chi_{E_2}(y)\; |y|^{-s} \, G_{b}(x,y,t)^{\frac{1}{q}} |y|^s |\varphi(y)| \, dy \nonumber \\
    &\leq \left\| |x-\cdot|^{\frac{q\nu}{q-1}}\; G_{b}(x,\cdot,t) \;\chi_{E_2} |\cdot|^{-\frac{qs}{q-1}} \right\|_1^{\frac{q-1}{q}} \left( \bs_b(t)(|\cdot|^{qs}|\varphi|^q)(x) \right)^{1/q} ,
\end{align}
where $\chi_{E}$ denotes the characteristic function of the set $E$.

The first factor in~\eqref{qnorm} is estimated using the Lorentz–H\"older inequality~\eqref{HolderLorentz}, with
$1 = \frac{1}{q_2} + \frac{sq}{N(q-1)}$, $\frac{s}{N} + \frac{1}{q} < 1$:
 \begin{equation}\label{qsnorm}
\left\| |x-\cdot|^{\frac{q\nu}{q-1}} G_{b}(x,\cdot,t)\; \chi_{E_2} |\cdot|^{-\frac{qs}{q-1}} \right\|_1
\leq C\,\left\| |x-\cdot|^{ \frac{q\nu}{q-1} } G_{b}(x,\cdot,t)\;\chi_{E_2} \right\|_{L^{q_2, 1}}
\left\| |\cdot|^{ -\frac{qs}{q-1} } \right\|_{L^{\frac{N(q-1)}{qs}, \infty}} .
\end{equation}
By the Gaussian bound \eqref{upper1} and the translation invariance of the Lorentz norm,
 \begin{align*}
\left\||x-\cdot|^{\frac{q\nu}{q-1}}G_{b}(x,\cdot,t)\;\chi_{E_2}\right\|_{L^{q_2,1}}
&\leq c_2\, t^{-\frac{N}{2-b}} \left\| |x-\cdot|^{\frac{q\nu}{q-1}} \exp\!\left( -C_1 \frac{|x-\cdot|^{2-b}}{t} \right) \right\|_{L^{q_2, 1}}\\
&= c_2\, t^{-\frac{N}{2-b}} \left\| |\cdot|^{\frac{q\nu}{q-1}} \exp\!\left( -C_1 \frac{|\cdot|^{2-b}}{t} \right) \right\|_{L^{q_2, 1}}\\
&= c_2 \, t^{-\frac{N}{2-b} + \frac{q\nu}{(q-1)(2-b)}}\, \left\| D_{t^{-\frac{1}{2-b}}} \!\left[|\cdot|^{\frac{q\nu}{q-1}} \exp(-C_1|\cdot|^{2-b})\right] \right\|_{L^{q_2,1}} .
\end{align*}
Applying the dilation scaling \eqref{Lorentzdilation} and using
$|\cdot|^{\frac{q\nu}{q-1}}\exp(-c|\cdot|^{2-b})\in L^{q_2,1}(\R^N)$ (valid since
$\frac{s-\nu}{N}+\frac{1}{q}<1$),
 \begin{equation}\label{G22}
\left\| |x-\cdot|^{\frac{q\nu}{q-1}} G_{b}(x,\cdot,t) \;\chi_{E_2} \right\|_{L^{q_2, 1}}
\leq C\, t^{-\frac{N}{2-b} \left( 1 - \frac{1}{q_2} \right) + \frac{q\nu}{(q-1)(2-b)}}=C\, t^{\frac{-q(s-\nu)}{(q-1)(2-b)}} .
\end{equation}
Gathering \eqref{qnorm}, \eqref{qsnorm}, \eqref{G22} and using
$|\cdot|^{\frac{-qs}{q-1}}\in L^{\frac{N(q-1)}{sq},\infty}(\R^N)$,
\begin{equation}\label{qqnorm}
 \mathcal{J}_2(t)
\leq C\, t^{\frac{-N}{2-b}\left(\frac{1}{q}-\frac{1}{r}\right)-\frac{(s-\nu)}{2-b}}\,  \| \varphi\|_{L^{q}_{s}} .
\end{equation}
Inserting \eqref{q0-norm} and \eqref{qqnorm} into \eqref{decomp} proves, for finite $r$,
\begin{equation*}
   \|\bs_b(t)\varphi\|_{L^r_{\nu}}\leq  C\, t^{\frac{-N}{2-b}\left(\frac{1}{q}-\frac{1}{r}\right)-\frac{(s-\nu)}{2-b}}\,\|\varphi\|_{L^{q}_{s}} ,
\end{equation*}
which is \eqref{eq1:mainest}.

{\it  Step 3.} The endpoint $r = \infty$.

Here the $L^r$ norms become spatial suprema. By the Lorentz--H\"older inequality with
$1=\frac{1}{q_{3}}+\frac{1}{q}+\frac{s-\nu}{N}$, $\frac{s-\nu}{N}+\frac{1}{q}<1$, the membership
$|\cdot|^{-(s-\nu)}\in L^{\frac{N}{s-\nu},\infty}(\R^N)$, the embedding $L^q \hookrightarrow L^{q,\infty}$
and \eqref{G02},
\begin{equation}\label{q0-norm1}
\begin{split}
 \int_{\R^N}|y|^{\nu}G_{b}(x,y,t)|\varphi(y)|\,dy
&=  \int_{\R^N}|y|^{-(s-\nu)}G_{b}(x,y,t)|y|^{s}|\varphi(y)|\,dy\\
& \leq C\,\left\|G_{b}(x,\cdot,t)\right\|_{L^{q_{3},1}}\left\||\cdot|^{-(s-\nu)}\right\|_{L^{\frac{N}{s-\nu},\infty}}\left\||\cdot|^{s}\varphi\right\|_{L^{q,\infty}} \\
& \leq C\, t^{\frac{-N}{(2-b)q}-\frac{s-\nu}{2-b}}\|\varphi\|_{L^{q}_{s}} .
\end{split}
\end{equation}
Likewise, with $1=\frac{1}{q_{4}}+\frac{1}{q}+\frac{s}{N}$, $\frac{s}{N}+\frac{1}{q}<1$,
$|\cdot|^{-s}\in L^{\frac{N}{s},\infty}(\R^N)$, \eqref{G22} and $L^{q}\hookrightarrow L^{q,\infty}$,
\begin{equation}\label{q-norm2}
\begin{split}
 \int_{E_2}|x-y|^{\nu}G_{b}(x,y,t)|\varphi(y)|\,dy&=\int_{\R^N}|x-y|^{\nu}G_{b}(x,y,t)\;\chi_{E_2}\;|y|^{-s}\;|y|^{s}\;|\varphi(y)|\,dy\\
 &\leq C\,  \left\||x-\cdot|^{\nu}G_{b}(x,\cdot,t)\chi_{E_2}\right\|_{L^{q_{4},1}}\left\| |\cdot|^{-s}\right\|_{L^{\frac{N}{s},\infty}}\left\||\cdot|^{s}\varphi\right\|_{L^{q,\infty}}\\
 &\leq C\, t^{\frac{-N}{(2-b)q}-\frac{s-\nu}{2-b}}\|\varphi\|_{L^{q}_{s}} .
\end{split}
\end{equation}
Taking the supremum over $x\in\R^N$ in \eqref{q0-norm1} and \eqref{q-norm2} gives
\begin{equation*}
   \|\bs_b(t)\varphi\|_{L^{\infty}_{\nu}}\leq  C\, t^{\frac{-N}{(2-b)q} -\frac{s-\nu}{2-b}}\|\varphi\|_{L^{q}_{s}} ,
\end{equation*}
which is \eqref{eq1:mainest} for $r=\infty$. This completes the proof.
\end{proof}

With the smoothing estimates established, we now describe the behavior of $\bs_b(t)\varphi$ as $t\to0^+$ for the relevant classes of initial data. This is the only point in this section where the initial trace is addressed; all subsequent assertions concerning strong continuity follow directly from the proposition below.
\begin{prop}
\label{Tempered}
Let $N\ge 1$ and $0\leq b< \min\{2,N\}$.
\leavevmode
   ~ \begin{enumerate}[label=(\roman*)]
    \item For $\varphi\in C_{B}(\R^N)$, $\bs_{b}(t)\varphi\in C\left((0,\infty),C_{B}(\R^N)\right)$
    solves \eqref{eq0:base} and $\displaystyle\lim_{t\to0}\bs_b(t)\varphi=\varphi$ pointwise.
    \item For $\varphi\in \mathcal{S}(\R^N)$, $\bs_{b}(t)\varphi\in \mathcal{S}'(\R^N)$ for all
    $t\geq 0$ and
    \begin{equation}\label{Cont-0}
        \lim_{t\to 0} \bs_{b}(t)\varphi=\varphi\quad\mbox{in}\quad \mathcal{S}'(\R^N) .
    \end{equation}
    \item For $\varphi\in L^r(\R^N)$, $r\in[1,\infty)$,
    \begin{equation}\label{Cont-L-r-0}
        \lim_{t\to 0} \bs_{b}(t)\varphi=\varphi\quad\mbox{in}\quad L^r(\R^N) .
    \end{equation}
    \item For $r\in (1,\infty)$ and $\mu\geq 0$ with
    \begin{equation}\label{r-mu-density}
        \frac{1}{r}+\frac{\mu}{N}<1 ,
    \end{equation}
    and any $\varphi\in L^r_\mu(\R^N)$,
    \begin{equation}\label{Cont-L-r-mu-0}
        \lim_{t\to 0} \bs_{b}(t)\varphi=\varphi\quad\mbox{in}\quad L^r_\mu(\R^N) .
    \end{equation}
\end{enumerate}
   \end{prop}

Throughout, we use the mass conservation and symmetry of $G_b$ given by \eqref{P1} and Proposition~\ref{up-low}, together with the contraction property and the Gaussian bound \eqref{upper1}. In particular, whenever $|x-y|\ge |y|$, we have
\begin{equation}\label{branchA}
G_b(x,y,t)\le c_2t^{-\frac{N}{2-b}}
\exp\Big(-C_1\frac{|x-y|^{2-b}}{t}\Big).
\end{equation}
We also note that, whenever \eqref{r-mu-density} holds, the choice $(q,s)=(r,\nu)=(r,\mu)$ is admissible in \eqref{eq:relation-r-q}, since the latter condition reduces precisely to \eqref{r-mu-density}. The time exponent in \eqref{eq1:mainest} then vanishes, and Proposition~\ref{henon-kernel-est} gives the uniform bound
\begin{equation}\label{uniformbd}
\|\bs_b(t)\psi\|_{L^r_\mu}\le C_0\|\psi\|_{L^r_\mu},
\qquad t>0,
\end{equation}
where $C_0=C(N,r,\mu,b)$. 
We shall also use the following technical results.
\begin{lem}
\label{lem:Tech0}
Let $\lambda,\, a>0$ and $\nu\geq 0$. Then, for every $\beta\in\R$, we have
\begin{equation}
\label{eq:o-T-infty}
\int_{|y|>T} |y|^\nu e^{-\lambda|y|^a}\,dy
=\mathrm{o}(T^\beta)
\qquad\text{as } T\to\infty.
\end{equation}
\end{lem}

The proof of Lemma~\ref{lem:Tech0} is straightforward and therefore omitted.

\begin{lem}
\label{lem:Tech1}
For $\delta>0$, $t>0$, and $x\in\R^N$, define
\begin{equation}
    \label{eq:I-x-delta}
    I_x(t,\delta):=\int_{|y-x|\ge\delta}G_b(x,y,t)\,dy.
\end{equation}
Then, for every $\delta>0$ and $R>0$,
\begin{equation}\label{tail}
\lim_{t\to0^+}\sup_{|x|\le R} I_x(t,\delta)=0.
\end{equation}
In particular, for every $x\in\R^N$ and $\delta>0$, we have
\begin{equation}
    \label{eq:pointwise-cv}
\lim_{t\to0^+} I_x(t,\delta)=0.    
\end{equation}
\end{lem}

\begin{proof}
We decompose the region $\{|x-y|\ge\delta\}$ into three subsets,
\begin{equation*}
A\cup B_1\cup B_2,
\end{equation*}
where
\begin{equation*}
A:=\Big\{|x-y|\ge\delta,\ |x-y|\ge |y|\Big\},
\end{equation*}
and
\begin{align*}
B_1&:=\Big\{|x-y|\ge\delta,\ |x-y|<|y|,\ |y|\le2|x|\Big\},\
B_2&:=\Big\{|x-y|\ge\delta,\ |x-y|<|y|,\ |y|>2|x|\Big\}.
\end{align*}
This decomposition allows us to apply the appropriate Gaussian estimate according to the relative sizes of $|x-y|$ and $|y|$.

On $A$, by \eqref{branchA} and the change of variables
$w=x-y=t^{1/(2-b)}v$, we obtain, uniformly with respect to $x$,
\begin{equation*}
\begin{aligned}
\int_A G_b(x,y,t)\,dy
&\le c_2\,t^{-\frac{N}{2-b}}
\int_{|w|\ge\delta}
\exp\left(-C_1\frac{|w|^{2-b}}{t}\right)\,dw\\
&=c_2\int_{|v|\ge\delta t^{-1/(2-b)}}
e^{-C_1|v|^{2-b}}\,dv
\longrightarrow0
\qquad\text{as }t\to0^+,
\end{aligned}
\end{equation*}
since $e^{-C_1|v|^{2-b}}\in L^1(\R^N)$ and the domain of integration escapes to infinity.

Next, consider $B_1$. On this set,
\begin{equation*}
\delta\le |x-y|<|y|\le2|x|,
\end{equation*}
so $B_1=\varnothing$ whenever $|x|\le\delta/2$. Moreover, if $|x|\le R$, then $|y|\le2R$. Hence
\begin{equation*}
|y|^{-b}\ge(2R)^{-b}
\qquad\text{and}\qquad
|B_1|\le |B(0,2R)|.
\end{equation*}
Therefore, by \eqref{upper1}, we get
\begin{equation*}
\sup_{|x|\le R}\int_{B_1}G_b(x,y,t)\,dy
\le c_2\,t^{-\frac{N}{2-b}}|B(0,2R)|
\exp\left(-C_1\frac{\delta^2(2R)^{-b}}{t}\right)\longrightarrow 0
\quad\text{as }\quad t\to0^+.
\end{equation*}
Finally, on $B_2$ we have
\begin{equation*}
|y|>|x-y|\ge\delta
\qquad\text{and}\qquad
|y|>2|x|.
\end{equation*}
Consequently,
\begin{equation*}
|x-y|\ge |y|-|x|>\frac{|y|}{2},
\end{equation*}
and hence
\begin{equation*}
|x-y|^2|y|^{-b}\ge\frac14|y|^{2-b}.
\end{equation*}
Using \eqref{upper1} and then the change of variables
$y=t^{1/(2-b)}v$, we obtain, uniformly with respect to $x$,
\begin{equation*}
\begin{aligned}
\int_{B_2}G_b(x,y,t)\,dy
&\le c_2\,t^{-\frac{N}{2-b}}
\int_{|y|\ge\delta}
\exp\left(-\frac{C_1}{4}\frac{|y|^{2-b}}{t}\right)\,dy\\
&=c_2\int_{|v|\ge\delta t^{-1/(2-b)}}
\exp\left(-\frac{C_1}{4}|v|^{2-b}\right)\,dv\longrightarrow0\quad\text{as }\quad t\to0^+.
\end{aligned}
\end{equation*}
Combining the estimates on $A$, $B_1$, and $B_2$ proves \eqref{tail}.
\end{proof}

Throughout the remainder of this section, $C_c(\mathbb{R}^N)$ denotes the space of continuous functions on $\mathbb{R}^N$ with compact support, while $C_B(\mathbb{R}^N)$ denotes the space of bounded continuous functions on $\mathbb{R}^N$.

\begin{lem}
    \label{lem:Tech2}
    Let $\varphi\in C_c(\mathbb R^N)$. Then
\begin{equation}\label{step3}
  \lim_{t\to0}\|\bs_b(t)\varphi-\varphi\|_\infty=0
  \qquad\text{and}\qquad
  \lim_{t\to0}\|\bs_b(t)\varphi-\varphi\|_{L^r_\mu}=0
\end{equation}
for every $r\in[1,\infty)$ and every $\mu\ge0$.
\end{lem}
\begin{proof}
Let $M>0$ be such that $\operatorname{supp}\varphi\subset B(0,M)$. If
$|x|\ge2M$ and $|y|\le M$, then $|x-y|\ge|x|-M\ge|x|/2\ge M\ge|y|$. Hence, by \eqref{branchA}, we get
\begin{equation}\label{farfield}
  \big|\bs_b(t)\varphi(x)\big|\le A\,t^{-\frac{N}{2-b}}\,
  \exp\!\Big(-C_1'\frac{|x|^{2-b}}{t}\Big),\qquad |x|\ge 2M,
\end{equation}
where $A:=c_2\,\|\varphi\|_\infty\,|B(0,M)|$ and $C_1':=C_1\,2^{b-2}$. As a consequence,
\begin{equation}
    \label{eq:sup-M}
    \sup_{|x|\ge2M}|\bs_b(t)\varphi(x)|\le A\,t^{-\frac{N}{2-b}}\exp\left(-\frac{C_1'(2M)^{2-b}}{t}\right)\to0\quad\text{as}\quad 
t\to0.
\end{equation}

Let us now prove the uniform convergence part of~\eqref{step3}. For $\delta>0$, we have, thanks to \eqref{P1},
\begin{equation}
    \label{eq:split}
    \begin{split}
    \bs_b(t)\varphi(x)-\varphi(x)&=\int_{\mathbb R^N}G_b(x,y,t)
\big(\varphi(y)-\varphi(x)\big)\,dy\\&= \int_{|y-x|<\delta}G_b(x,y,t)
\big(\varphi(y)-\varphi(x)\big)\,dy+\\&\hspace{1cm}\int_{|y-x|\ge\delta}G_b(x,y,t)
\big(\varphi(y)-\varphi(x)\big)\,dy.
\end{split}
\end{equation}
This gives
\begin{equation}
    \label{eq:sup-2M}
\sup_{|x|\le 2M}\big|\bs_b(t)\varphi(x)-\varphi(x)\big|
  \le \omega_\varphi(\delta)+2\|\varphi\|_\infty\,\left(\sup_{|x|\le2M}I_x(t,\delta)\right),
\end{equation}
where $I_x(t,\delta)$ is given by~\eqref{eq:I-x-delta} and $\omega_\varphi(\delta)$ stands for the \emph{uniform modulus of continuity} of $\varphi$, defined by
\begin{equation*}
\omega_\varphi(\delta)
:=
\sup_{\substack{x,y\in\mathbb R^N\\ |x-y|\le \delta}}
|\varphi(x)-\varphi(y)|.
\end{equation*}
By \eqref{tail}, we get
\begin{equation*}
\limsup_{t\to0}\sup_{|x|\le 2M}\big|\bs_b(t)\varphi(x)-\varphi(x)\big|
\le \omega_\varphi(\delta).
\end{equation*}
Letting $\delta\to0$ and using $\omega_\varphi(\delta)\to0$, we conclude that 
\begin{equation*}
\sup_{|x|\le 2M}\big|\bs_b(t)\varphi(x)-\varphi(x)\big|\to0\quad\text{as}\quad t\to0.
\end{equation*}
Since $\operatorname{supp}\varphi\subset B(0,M)$, we have $\varphi(x)=0$ for $|x|>2M$. This proves the first limit in \eqref{step3}.

For the weighted convergence, fix $r\in[1,\infty)$ and $\mu\ge0$. We split the integral into a local part and a far-field part. On $B(0,2M)$, the weight $|x|^{\mu r}$ is integrable. Hence, by the uniform convergence $\bs_b(t)\varphi\to\varphi$, we get
\begin{equation}
\label{eq:conv-ball}
\begin{aligned}
\int_{|x|\le 2M}|x|^{\mu r}
\big|\bs_b(t)\varphi(x)-\varphi(x)\big|^r\,dx
&\le
\left(\int_{|x|\le 2M}|x|^{\mu r}\,dx\right)
\|\bs_b(t)\varphi-\varphi\|_\infty^r.\\
&\xrightarrow[t\to0^+]{}0
\end{aligned}
\end{equation}

It remains to consider the far-field region ${|x|>2M}$. Since $\varphi$ is supported in $B(0,M)$, we have $\varphi(x)=0$ for $|x|>2M$. Therefore, by \eqref{farfield} and the change of variables
$x=t^{1/(2-b)}y$, we obtain
\begin{equation*}
\int_{|x|>2M}|x|^{\mu r}
\big|\bs_b(t)\varphi(x)\big|^r\,dx
\le
A^r\,t^{\theta}
\int_{|y|>2Mt^{-1/(2-b)}}
|y|^{\mu r}e^{-rC_1'|y|^{2-b}}\,dy,
\end{equation*}
where  $\theta:=\frac{N-r(N-\mu)}{2-b}.$ 
Using~\eqref{eq:o-T-infty}, we immediately deduce that
\begin{equation}
    \label{eq:conv-farfield}
\int_{|x| >2M}|x|^{\mu r}
\big|\bs_b(t)\varphi(x)\big|^r\,dx\,\longrightarrow\, 0\quad \text{as}\quad t\to0^+.
\end{equation}
Combining~\eqref{eq:conv-ball} and~\eqref{eq:conv-farfield}, we obtain the weighted convergence asserted in~\eqref{step3}.

We emphasize that no restriction on the pair $(r,\mu)$ is required at this stage. The condition \eqref{r-mu-density} enters only later, through the density argument.

\end{proof}
\begin{proof}[Proof of Proposition~\ref{Tempered}]
\leavevmode 

\noindent\textbf{Proof of (i).}
For $\varphi\in C_B(\mathbb R^N)$, $u(t,x):=\bs_b(t)\varphi(x)$ solves \eqref{eq0:base} on
$(0,\infty)\times\mathbb R^N$ and belongs to $C\big((0,\infty);C_B\big)$. Indeed, $G_b(\cdot,y,t)$
solves \eqref{eq0:base} for $t>0$, while the bounds \eqref{upper1}, together with interior parabolic
regularity for $\Delta_b$, justify differentiation under the integral in \eqref{Sphi}
(\cite{chia,GUI1,Nash}). Continuity in $t$ follows from the continuity of the kernel and dominated
convergence. For the initial trace, as in Lemma~\ref{lem:Tech2}, we have

\begin{equation*}
  \big|\bs_b(t)\varphi(x)-\varphi(x)\big|
  \le \omega_\varphi(\delta)+2\|\varphi\|_\infty\,I_x(t,\delta).
\end{equation*}

Letting $t\to0^+$ and then $\delta\to0$ yields the pointwise limit by \eqref{eq:pointwise-cv}. See also
\cite{Fried, Pao}.

\medskip
\noindent\textbf{Proof of (ii).}
For $\varphi\in\mathcal S(\R^N)$, \eqref{G1} implies that $\bs_b(t)\varphi\in L^\infty(\R^N)\hookrightarrow \mathcal{S}'(\R^N)$. Let $\psi\in\mathcal S(\R^N)$. By Fubini's theorem and the symmetry of $G_b$, we have

\begin{equation*}
  \langle \bs_b(t)\varphi,\psi\rangle
  =\int_{\mathbb R^N}\varphi(y)\,[\bs_b(t)\psi](y)\,dy .
\end{equation*}

By (i), $\bs_b(t)\psi(y)\to\psi(y)$ pointwise and $|\bs_b(t)\psi(y)|\le\|\psi\|_\infty$. Hence, by dominated convergence,
$\langle \bs_b(t)\varphi,\psi\rangle\to\langle\varphi,\psi\rangle$, which proves
\eqref{Cont-0}.

\medskip
\noindent\textbf{Proof of (iii).}
Given $\varepsilon>0$, the density of $C_c^\infty(\R^N)$ in $L^r(\R^N)$ yields $\tilde\varphi\in C_c^\infty$ such that
$\|\varphi-\tilde\varphi\|_{r}\le\varepsilon$. By the contraction property of $\bs_b(t)$, we then have
\begin{equation*}
  \|\bs_b(t)\varphi-\varphi\|_r
\le\,2\varepsilon+\|\bs_b(t)\tilde\varphi-\tilde\varphi\|_r .
\end{equation*}
By \eqref{step3} with $\mu=0$, the last term tends to $0$. Hence,
$\displaystyle\limsup_{t\to0}\|\bs_b(t)\varphi-\varphi\|_r\le2\varepsilon$. Since
$\varepsilon>0$ is arbitrary, \eqref{Cont-L-r-0} follows.

\medskip
\noindent\textbf{Proof of (iv).}
Let $1<r<\infty$ and $\mu\ge0$ satisfy \eqref{r-mu-density}; in particular, $\mu<N$. Given
$\varepsilon>0$, the density of $C_c^\infty$ in $L^r_\mu$ under \eqref{r-mu-density}
(\cite[Theorem~1.1]{17}) yields $\tilde\varphi\in C_c^\infty$ such that
$\|\varphi-\tilde\varphi\|_{L^r_\mu}\le\varepsilon$. By \eqref{uniformbd}, we have
\begin{equation*}
  \|\bs_b(t)\varphi-\varphi\|_{L^r_\mu}
  \le (C_0+1)\varepsilon+\|\bs_b(t)\tilde\varphi-\tilde\varphi\|_{L^r_\mu} .
\end{equation*}
By \eqref{step3}, the last term tends to $0$. Therefore,
$\displaystyle\limsup_{t\to0}\|\bs_b(t)\varphi-\varphi\|_{L^r_\mu}\le(C_0+1)\varepsilon.$
Letting $\varepsilon\to0$ proves \eqref{Cont-L-r-mu-0}.
\end{proof}

\section{Blowing-up Solutions}
\label{sec:blow}
In this section, we prove Theorem~\ref{Fujita1}. We need the following result.
\begin{lem}\label{lapl-g}
Let $g\in C^\infty([0,\infty))$ be nonnegative with $g(\tau)=0$ for all $\tau\ge\tau_0$,
for some fixed $\tau_0>0$. Fix $R>0$, $\theta>2$ and $0\le b<2$, and define
$\mathcal G:\mathbb R^N\to\mathbb R$ by
\begin{equation}\label{g-R}
  \mathcal G(x)=\Big(g\big(R^{-1}|x|^{2-b}\big)\Big)^{\theta}.
\end{equation}
Then
$|x|^{b}\nabla\mathcal G\in C^{1}(\mathbb R^N;\mathbb R^N)$; in particular,
$\Delta_b\mathcal G\in C(\mathbb R^N)$ and the distribution $\Delta_b\mathcal G$ has no
singular part at the origin. Moreover, there is a constant $C>0$, depending only on
$g,\theta,b$ and $N$, such that
\begin{equation}\label{Lap-g-est}
  \big|\Delta_b\mathcal G(x)\big|\le \frac{C}{R}\,
  \Big(g\big(R^{-1}|x|^{2-b}\big)\Big)^{\theta-2}\qquad\text{for every }x\in\mathbb R^N .
\end{equation}
\end{lem}

\begin{proof}
Write $r=|x|$, $y=R^{-1}r^{2-b}$ and set $w:=g^{\theta}$, so that $\mathcal G(x)=w(y)$.
Since $\theta>2$ and $g\ge0$ is smooth, $w\in C^2([0,\infty))$ with
\begin{equation}\label{eq:w}
  w'=\theta\,g^{\theta-1}g',\qquad
  w''=\theta(\theta-1)\,g^{\theta-2}(g')^2+\theta\,g^{\theta-1}g'';
\end{equation}
in particular $w,w',w''$ are bounded and vanish on $[\tau_0,\infty)$.

For $x\neq0$ the map $x\mapsto y$ is smooth with $\nabla y=(2-b)R^{-1}r^{-b}x$, so
$\nabla\mathcal G=w'(y)\nabla y=(2-b)R^{-1}r^{-b}w'(y)\,x$, and therefore
\begin{equation}\label{eq:flux}
  \mathbf F(x):=|x|^{b}\nabla\mathcal G(x)=a\,w'(y)\,x,\qquad a:=(2-b)R^{-1}.
\end{equation}
We claim $\mathbf F\in C^1(\mathbb R^N)$. It is continuous, with $\mathbf F(0)=0$ and
$|\mathbf F(x)|\le a\|w'\|_\infty\,r\to0$ as $r\to0$. For $x\neq0$,
\begin{equation}\label{eq:dF}
  \partial_j F_i=a\,w''(y)\,(\partial_j y)\,x_i+a\,w'(y)\delta_{ij}
  =a^2 r^{-b}w''(y)\,x_ix_j+a\,w'(y)\delta_{ij}.
\end{equation}
Since $|x_ix_j|\le r^2$ and $w''$ is bounded,
$\big|a^2 r^{-b}w''(y)x_ix_j\big|\le a^2\|w''\|_\infty\,r^{2-b}\to0$ as $r\to0$
(here $2-b>0$ is used), while $a\,w'(y)\delta_{ij}\to a\,w'(0)\delta_{ij}$. Thus each
$\partial_jF_i$ extends continuously to $x=0$; a continuous field whose first-order
partial derivatives extend continuously is of class $C^1$. Consequently,
$\Delta_b\mathcal G=\operatorname{div}\mathbf F\in C(\mathbb R^N)$, and since
$|\mathbf F(x)|\le a\|w'\|_\infty r$ the flux of $\mathbf F$ across $\partial B_\varepsilon(0)$
is $O(\varepsilon^{N})\to0$, so $\Delta_b\mathcal G$ carries no mass at the origin and its
classical and distributional values agree.

Using \eqref{eq:dF}, we obtain
\begin{equation*}
  \Delta_b\mathcal G=\operatorname{div}\mathbf F
  =a^2 r^{-b}w''(y)\,|x|^2+aN\,w'(y)
  =a^2 r^{2-b}w''(y)+aN\,w'(y).
\end{equation*}
Using $r^{2-b}=Ry$ and $a=(2-b)R^{-1}$,
\begin{equation}\label{eq:compact}
  \Delta_b\mathcal G=\frac{2-b}{R}\Big[(2-b)\,y\,w''(y)+N\,w'(y)\Big].
\end{equation}
Substituting \eqref{eq:w} and factoring $g^{\theta-2}$ yields, with $y=R^{-1}|x|^{2-b}$,
\begin{equation}\label{eq:expanded}
  \Delta_b\mathcal G=\frac{g(y)^{\theta-2}}{R}\Big[
     \theta N(2-b)\,g'(y)g(y)
     +\theta(2-b)^2 y\,g''(y)g(y)
     +\theta(\theta-1)(2-b)^2 y\,(g'(y))^2\Big].
\end{equation}

On $\{g(y)\neq0\}$, one has $0\le y<\tau_0$, while $g,g',g''$ vanish for $y\ge\tau_0$;
hence the bracket in \eqref{eq:expanded} is bounded in absolute value, uniformly in
$x$ and $R$, by
\begin{equation*}
  C:=\theta N(2-b)\|g'\|_\infty\|g\|_\infty
   +\theta(2-b)^2\tau_0\|g''\|_\infty\|g\|_\infty
   +\theta(\theta-1)(2-b)^2\tau_0\|g'\|_\infty^2 .
\end{equation*}
Since $g^{\theta-2}\ge0$, \eqref{eq:expanded} gives \eqref{Lap-g-est} for every
$x\in\mathbb R^N$.
\end{proof}

\begin{proof}[Proof of Theorem \ref{Fujita1}] 
For $T> 0$, we define the test function  
{\begin{equation}  
    \label{Test-func}  
    \psi(t,x) = \left(\phi\left(\frac{t}{T}\right)\right)^{\frac{p}{p-1}} \left(\phi\left(\frac{|x|^{2-b}}{\lambda\,T}\right)\right)^{\frac{2p}{p-1}},  
\end{equation}  }

where $\lambda>0$ and $\phi\in C^{\infty}_{0}([0,\infty))$ is a cutoff function satisfying
$0\leq \phi\leq 1$ and
\begin{equation}\label{cut-off}
\phi\equiv 1\;\hbox{in}\; [0,1],\quad \phi\equiv 0 \;\hbox{in}\; [2,\infty).
\end{equation}

We use the test-function method of \cite{ES,Gued-Kira}. As observed in \cite{Fino}, the parameter $\lambda$ is required only in the critical case $p = 1 + \frac{2+\alpha-b}{N}$. In the subcritical regime $p < 1 + \frac{2+\alpha-b}{N}$, we may set $\lambda = 1$.\\

We argue by contradiction and assume that~\eqref{eq:base} admits a nonnegative global weak solution. Testing the weak formulation~\eqref{weak-form} with the function $\psi$ defined in~\eqref{Test-func}, we obtain
\begin{equation}\label{Contrad-0}
\begin{split}
\int\limits_{\R^N}u_0(x)\psi(0,x)dx+\int\limits_{\R^N}\int\limits_0^{\infty}|x|^{\alpha}u^p\psi dx\,dt&= - \int\limits_{\R^N}\int\limits_0^{\infty}u\,\partial_{t}\psi\, dx\, dt-\int\limits_{\R^N}\int\limits_0^{\infty}u\,\Delta_{b}\psi\, dx \,dt.\\
&\leq\int\limits_{\R^N}\int\limits_0^{\infty}|u||\partial_{t}\psi|dx\,dt+\int\limits_{\R^N}\int\limits_0^{\infty}|u||\Delta_{b}\psi|dx\,dt.
\end{split}
\end{equation}
Next, write
\begin{equation*}
\begin{split}
\int\limits_{\R^N}\int\limits_0^{\infty}|u||\partial_{t}\psi|dx \,dt&=\int\limits_{\R^N}\int\limits_0^{\infty}|x|^{\frac{\alpha}{p}}|u||\psi|^{\frac{1}{p}}|\partial_{t}\psi||\psi|^{\frac{-1}{p}}|x|^{\frac{-\alpha}{p}}dx \,dt,\\    \int\limits_{\R^N}\int\limits_0^{\infty}|u||\Delta_{b}\psi|dx \,dt&=\int\limits_{\R^N}\int\limits_0^{\infty}|x|^{\frac{\alpha}{p}}|u||\psi|^{\frac{1}{p}}|\Delta_{b}\psi||\psi|^{\frac{-1}{p}}|x|^{\frac{-\alpha}{p}}dx \,dt,
\end{split}
\end{equation*}
and, using the $\epsilon$-Young inequality, we obtain
 \begin{equation*}
 \begin{split}
\int\limits_{\R^N}\int\limits_0^{\infty}|u||\partial_{t}\psi|dxdt&
\leq\frac{1}{4}\int\limits_{\R^N}\int\limits_0^{\infty}|x|^{\alpha}|u|^{p}|\psi|dxdt+C\int\limits_{\R^N}\int\limits_0^{\infty}|\partial_{t}\psi|^{\frac{p}{p-1}}|\psi|^{\frac{-1}{p-1}}|x|^{\frac{-\alpha}{p-1}}dxdt.\\\\
\int\limits_{\R^N}\int\limits_0^{\infty}|u||\Delta_{b}\psi|dxdt&\leq \frac{1}{4}\int\limits_{\R^N}\int\limits_0^{\infty}|x|^{\alpha}|u|^{p}|\psi|dxdt+C\int\limits_{\R^N}\int\limits_0^{\infty}|\Delta_{b}\psi|^{\frac{p}{p-1}}|\psi|^{\frac{-1}{p-1}}|x|^{\frac{-\alpha}{p-1}}dxdt.
\end{split}
\end{equation*}
It follows from \eqref{Contrad-0} that
\begin{equation}\label{Contrad-1}
    \begin{split}
\int\limits_{\R^N}u_0(x)\psi(0,x)dx+\frac{1}{2}\int\limits_{\R^N}\int\limits_0^{\infty}|x|^{\alpha}u^p\psi dxdt&\leq C\int\limits_{\R^N}\int\limits_0^{\infty}|\partial_{t}\psi|^{\frac{p}{p-1}}|\psi|^{\frac{-1}{p-1}}|x|^{\frac{-\alpha}{p-1}}dx dt\\&+C\int\limits_{\R^N}\int\limits_0^{\infty}|\Delta_{b}\psi|^{\frac{p}{p-1}}|\psi|^{\frac{-1}{p-1}}|x|^{\frac{-\alpha}{p-1}} dx dt.
\end{split}
\end{equation}
We now estimate
\begin{equation*}
I_1=\displaystyle\int\limits_{\R^N}\displaystyle\int\limits_0^{\infty}|\partial_{t}\psi|^{\frac{p}{p-1}}|\psi|^{\frac{-1}{p-1}}|x|^{\frac{-\alpha}{p-1}}dxdt\quad\hbox{and}\quad I_2=\displaystyle\int\limits_{\R^N}\displaystyle\int\limits_0^{\infty}|\Delta_{b}\psi|^{\frac{p}{p-1}}|\psi|^{\frac{-1}{p-1}}|x|^{\frac{-\alpha}{p-1}} dx dt.
\end{equation*}

Computing $\partial_{t}\psi$ from the definition of $\psi$ in \eqref{Test-func}, we get
 \begin{equation}\label{I10}
\begin{split}
I_1&=C\int_{\R^N}\int_{0}^{\infty}T^{\frac{-p}{p-1}}\,\left[\phi'\left(\frac{t}{T}\right)\right]^{\frac{p}{p-1}}\,\left[\phi\left(\frac{|x|^{2-b}}{T}\right)\right]^{\frac{2p}{p-1}}|x|^{\frac{-\alpha}{p-1}}\,dx\,dt.\\
&=C\,T^{\frac{-p}{p-1}}\,\left(\int_{0}^{\infty}\left[\phi'\left(\frac{t}{T}\right)\right]^{\frac{p}{p-1}}\,dt\right)\,\left(\int_{\R^N}\left[\phi\left(\frac{|x|^{2-b}}{T}\right)\right]^{\frac{2p}{p-1}}|x|^{\frac{-\alpha}{p-1}}\,dx\right).\\
\end{split}
\end{equation}
On the other hand, by Lemma~\ref{lapl-g}, we have
\begin{equation*}
 \left|\Delta_{b}\psi(t,x)\right|\leq C\,T^{-1}\,\left[\phi\left(\frac{t}{T}\right)\right]^{p'}\left[\phi\left(\frac{|x|^{2-b}}{T}\right)\right]^{2p'-2};\quad p'=\frac{p}{p-1}.
\end{equation*}
By the support property~\eqref{cut-off}, it follows that
\begin{equation}\label{I20}
\begin{split}
 I_2&\leq C\int_{\{|x|<(2T)^{\frac{1}{2-b}}\}}\int_{0}^{\infty}T^{\frac{-p}{p-1}}\,\left[\phi\left(\frac{t}{T}\right)\right]^{\frac{p}{p-1}}|x|^{\frac{-\alpha}{p-1}}\,dx\,dt.\\
&\leq C\,T^{\frac{-p}{p-1}}\,\left(\int_{0}^{\infty}\left[\phi\left(\frac{t}{T}\right)\right]^{\frac{p}{p-1}}\,dt\right)\,\left(\int_{\{|x|<(2T)^{\frac{1}{2-b}}\}} |x|^{\frac{-\alpha}{p-1}}\,dx\right).
\end{split}
\end{equation}
Changing variables $x=T^{\frac{1}{2-b} }\,y$ and $t=sT$ in \eqref{I10} and \eqref{I20}, we obtain the following estimates:
\begin{equation*}
\begin{split}
I_1&=C\,\,T^{\frac{N}{2-b}-\frac{\alpha}{(2-b)(p-1)}-\frac{1}{p-1}}\,\left(\int_{0}^{\infty}\left[\phi'( s)\right]^{\frac{p}{p-1}}\,ds\right)\,\left(\int_{\{|y|<2^{ \frac{1}{2-b}}\}}\left[\phi\left(|y|^{2-b}\right)\right]^{\frac{2p}{p-1}}|y|^{\frac{-\alpha}{p-1}}\,dy\right).\\
I_2&\leq C\,T^{\frac{N}{2-b}-\frac{\alpha}{(2-b)(p-1)}-\frac{1}{p-1}}\,\left(\int_{0}^{\infty}\left[\phi( s)\right]^{\frac{p}{p-1}}\,ds\right)\,\left( \int_{\{|y|<2^{ \frac{1}{2-b}}\}}|y|^{\frac{-\alpha}{p-1}}\,dy\right).
\end{split}
\end{equation*}
Then
\begin{equation}\label{I1I2}
I_1\leq C\,T^{\frac{N}{2-b}-\frac{\alpha}{(2-b)(p-1)}-\frac{1}{p-1}}\quad\quad\hbox{and}\quad\quad I_2\leq C\,T^{\frac{N}{2-b}-\frac{\alpha}{(2-b)(p-1)}-\frac{1}{p-1}}.
\end{equation}
Finally, by \eqref{Contrad-1} and \eqref{I1I2}, we obtain
\begin{equation}
    \label{Contrad-2}
\int\limits_{\R^N}u_0(x)\left(\phi\left(\frac{|x|^{2-b}}{T}\right)\right)^{\frac{2p}{p-1}}dx+\frac{1}{2}\int\limits_{\R^N}\int\limits_0^{\infty}|x|^{\alpha}u^p\psi(t,x) dxdt \lesssim T^{\frac{N}{2-b}-\frac{\alpha}{(2-b)(p-1)}-\frac{1}{p-1}}. 
\end{equation}
 Note that $\frac{N}{2-b}-\frac{\alpha}{(2-b)(p-1)}-\frac{1}{p-1}\leq 0$ if and only if $p\leq 1+\frac{2+\alpha-b}{N}$. We now consider two cases.

For $p<1+\frac{2+\alpha-b}{N}$, we have $\frac{N}{2-b}-\frac{\alpha}{(2-b)(p-1)}-\frac{1}{p-1}< 0$. Hence, letting $T\to \infty$ in \eqref{Contrad-2} and using Lebesgue's theorem, we obtain
\begin{equation}
    \label{Contrad-3}
   \int\limits_{\R^N}u_0(x)dx \leq 0.
\end{equation}
This contradicts \eqref{ass-u0}, and no global nonnegative solution exists.

In the critical case $p=1+\frac{2+\alpha-b}{N}$, letting $T\to \infty$ in \eqref{Contrad-2}, we obtain
\begin{equation}
    \label{Contrad-4}
    \begin{split}
\int\limits_{\R^N}\,u_0(x)dx+\frac{1}{2}\int\limits_{\R^N}\int\limits_0^{\infty}|x|^{\alpha}u^p\, dx\,dt&=\lim_{T\to\infty}\int\limits_{\R^N}u_0(x)\left(\phi\left(\frac{|x|^{2-b}}{T}\right)\right)^{\frac{2p}{p-1}}dx\\&+\frac{1}{2}\int\limits_{\R^N}\int\limits_0^{\infty}\liminf_{T\to\infty}\left(|x|^{\alpha}u^p\psi(t,x)\right) dxdt\\
&< \infty.
\end{split}
\end{equation}
This shows that $|x|^{\alpha}|u|^p \in L^1((0,\infty)\times\R^N)$.

We estimate the first term on the right-hand side of inequality \eqref{Contrad-0} by H\"{o}lder's inequality and the second term by the $\epsilon$-Young inequality again, as follows:
\begin{equation}\label{Contrad-00}
\begin{split}
\int\limits_{\R^N}&u_0(x)\psi(0,x)dx+\frac{1}{2}\int\limits_{\R^N}\int\limits_0^{\infty}|x|^{\alpha}|u|^p\psi\, dxdt\\&\leq\left(\,\,\int\limits_{\R^N}\int\limits_{T}^{2T}|x|^{\alpha}|u|^p\psi\, dx\,dt\right)^{\frac{1}{p}}
\left(\,\,\int\limits_{\R^N}\int\limits_{T}^{2T}|\partial_{t}\psi|^{\frac{p}{p-1}}|\psi|^{\frac{-1}{p-1}}|x|^{\frac{-\alpha}{p-1}}dx dt\right)^{\frac{p-1}{p}}\\
&+C\,\int\limits_{\R^N}\int\limits_0^{\infty}|\Delta_{b}\psi|^{\frac{p}{p-1}}|\psi|^{\frac{-1}{p-1}}|x|^{\frac{-\alpha}{p-1}} dx dt.
\end{split}
\end{equation}
Using the same computation as in \eqref{I10} and \eqref{I20} and the change of variables $x=(\lambda\,T)^{\frac{1}{2-b} }\,y$ and $t=sT$, we rewrite \eqref{Contrad-00} as follows:
\begin{equation}\label{Contrad-5}
\begin{split}
\int\limits_{\R^N}u_0(x)\left(\phi\left(\frac{|x|^{2-b}}{\lambda\, T}\right)\right)^{\frac{2p}{p-1}}dx&+\frac{1}{2}\int\limits_{\R^N}\int\limits_0^{\infty}|x|^{\alpha}|u|^p\psi\, dx\,dt\leq \\&\mathrm{L}_1\,\lambda^{\frac1p}\,\left(\,\,\int\limits_{\R^N}\int\limits_{T}^{2T}|x|^{\alpha}|u|^p\, dx\,dt\right)^{\frac{1}{p}}+\mathrm{L}_2\,\lambda^{-1}.
\end{split}
\end{equation}
where
\begin{equation*}
\begin{split}
\mathrm{L}_1= &\left(\int_{1}^{2}\left[\phi'( s)\right]^{\frac{p}{p-1}}ds\right)^{\frac{p-1}{p}}\left(\int_{\{|y|<2^{ \frac{1}{2-b}}\}}\left[\phi\left(|y|^{2-b}\right)\right]^{\frac{2p}{p-1}}|y|^{\frac{-\alpha}{p-1}}dy\right)^{\frac{p-1}{p}}\\
\mathrm{L}_2& =\left(\int_{0}^{\infty}\left[\phi( s)\right]^{\frac{p}{p-1}}ds\right)\left( \int_{\{|y|<2^{ \frac{1}{2-b}}\}}|y|^{\frac{-\alpha}{p-1}}dy\right).
\end{split}
\end{equation*}
Note that, since $|x|^\alpha |u|^p\in L^1_{t,x}$, we have 
 \begin{equation}\label{Contrad-6}
  \lim_{T\rightarrow\infty}   \int\limits_{\R^N}\int\limits_{T}^{2T}|x|^{\alpha}|u|^p\, dx\,dt=0.
\end{equation}
Passing to the limit in \eqref{Contrad-5}, first as $T\rightarrow\infty$, using \eqref{Contrad-6}, and then as $\lambda\rightarrow\infty$, we get
\begin{equation*}
\int\limits_{\R^N}u_0(x)dx+\frac{1}{2}\int\limits_{\R^N}\int\limits_0^{\infty}|x|^{\alpha}|u|^p dx\,dt\leq 0.
\end{equation*}
This is a contradiction, and the proof of Theorem~\ref{Fujita1} is complete.
\end{proof}
\section{Global Solutions}
\label{sec:global}
This section is devoted to the proofs of Theorems~\ref{Global-ex} and~\ref{self0}. Both follow from Theorem~\ref{self} below, which provides global mild solutions for initial data whose linear evolution is small in a time-weighted norm invariant under the scaling \eqref{scaling}. This approach goes back to \cite{CazWei,STW2} for the heat equation and was developed for Hardy--H\'enon parabolic equations in \cite{SW, Tayachi, CITT,CITT2}. Here the heat semigroup is replaced by $\bs_b(t)$, and the required linear estimates are provided by Proposition~\ref{henon-kernel-est}.

\subsection{Notation and linear preliminaries}
Throughout this section and Section~\ref{sec:behavior}, we assume
\begin{equation}\label{eq:standing}
N\ge1,\qquad 0\le b<\min\{2,N\},\qquad \alpha>-\min\{N,2-b\},\qquad p>p_F(\alpha,b,N).
\end{equation}
Then $2+\alpha-b>0$, and the exponent $\sigma^*$ defined in \eqref{sigma} satisfies $0<\sigma^*<N$, since $p>p_F(\alpha,b,N)$ is equivalent to $\sigma^*<N$. We shall repeatedly use the identity
\begin{equation}\label{eq:sigma-identity}
(p-1)\sigma^*=2+\alpha-b .
\end{equation}
For $1<q\le\infty$, $s\ge0$ and $\beta>0$ we set
\begin{equation}\label{eq:Lambda}
\Lambda(q,s):=\frac1q+\frac sN,\qquad
\gamma_\beta(q,s):=\frac{N}{2-b}\Big(\frac{\beta}{N}-\Lambda(q,s)\Big),
\end{equation}
and we say that $(q,s)$ is \emph{admissible} if $\Lambda(q,s)<1$; in that case $s<N$. In this notation, Proposition~\ref{henon-kernel-est} reads as follows: if $(q,s)$ is admissible, $q\le\rho\le\infty$, $0\le\nu\le s$ and $\Lambda(\rho,\nu)\le\Lambda(q,s)$, then
\begin{equation}\label{eq:smoothing-short}
\|\bs_b(t)\varphi\|_{L^{\rho}_{\nu}}\le C\,t^{-\frac{N}{2-b}\left(\Lambda(q,s)-\Lambda(\rho,\nu)\right)}\|\varphi\|_{L^q_s},\qquad t>0,\ \varphi\in L^q_s(\R^N).
\end{equation}
The proof of Proposition~\ref{henon-kernel-est} estimates the integral \eqref{Sphi} with $|\varphi|$ in place of $\varphi$. Hence, under these assumptions, the integral defining $\bs_b(t)\varphi(x)$ converges absolutely for almost every $x\in\R^N$, and for every $x$ when $(\rho,\nu)=(\infty,0)$. Since $G_b\ge0$, we also have $|\bs_b(t)\varphi|\le\bs_b(t)|\varphi|$. Recall that $D_\lambda\varphi(x)=\varphi(\lambda x)$; the change of variables $x\mapsto\lambda^{-1}x$ gives
\begin{equation}\label{eq:dilation-weighted}
\|D_\lambda\varphi\|_{L^\rho_\nu}=\lambda^{-\nu-\frac N\rho}\|\varphi\|_{L^\rho_\nu},\qquad \lambda>0,\ 1\le\rho\le\infty,\ \nu\ge0 .
\end{equation}

\begin{defi}\label{def:Y}
We denote by $\mathcal Y$ the set of measurable functions $\varphi:\R^N\to\R$ that can be written as $\varphi=\varphi_1+\varphi_2$ with $\varphi_i\in L^{q_i}_{s_i}(\R^N)$, where $(q_i,s_i)$ is admissible and $1<q_i<\infty$ for $i=1,2$.
\end{defi}

The class $\mathcal Y$ contains $L^q_s(\R^N)$ for every admissible pair $(q,s)$ with $q<\infty$, and it contains all the initial data considered in this paper (see Lemma~\ref{lem:homog} below).

\begin{lem}\label{lem:Y}
Assume \eqref{eq:standing}.
~\begin{enumerate}[label=(\alph*)]
\item If $(q,s)$ is admissible, then $L^q_s(\R^N)\hookrightarrow\mathcal S'(\R^N)$ continuously.
\item If $\varphi\in\mathcal Y$ and $t>0$, then $\int_{\R^N}G_b(x,y,t)|\varphi(y)|\,dy<\infty$ for every $x\in\R^N$, $\bs_b(t)\varphi\in L^\infty(\R^N)$, and $\bs_b(t)\varphi\to\varphi$ in $\mathcal S'(\R^N)$ as $t\to0^+$.
\item If $\varphi\in\mathcal Y$ and $t,s>0$, then $\bs_b(t)\big(\bs_b(s)\varphi\big)=\bs_b(t+s)\varphi$.
\item If $(q,s)$ is admissible and $q<\infty$, then $\{\bs_b(t)\}_{t\ge0}$ is a strongly continuous and uniformly bounded family on $L^q_s(\R^N)$; that is, $t\mapsto\bs_b(t)\varphi\in C([0,\infty);L^q_s(\R^N))$ for every $\varphi\in L^q_s(\R^N)$.
\item If $\varphi\in\mathcal Y$, then $D_\lambda\varphi\in\mathcal Y$ and $\bs_b(t)(D_\lambda\varphi)=D_\lambda\big(\bs_b(\lambda^{2-b}t)\varphi\big)$ for all $\lambda,t>0$.
\end{enumerate}
\end{lem}

\begin{proof}
(a) Let $f\in L^q_s(\R^N)$, $\psi\in\mathcal S(\R^N)$, and let $q'$ be the conjugate exponent of $q$. By H\"older's inequality,
\begin{equation*}
\begin{aligned}
\Big|\int_{\R^N}f\psi\,dx\Big|&\le\|f\|_{L^q_s}\,\big\||\cdot|^{-s}\psi\big\|_{q'}\\
&\le\|f\|_{L^q_s}\Big(\big\||\cdot|^{-s}\chi_{\{|x|\le1\}}\big\|_{q'}+\big\|(1+|\cdot|)^{-N-1}\big\|_{q'}\Big)\sup_{x\in\R^N}(1+|x|)^{N+1}|\psi(x)| .
\end{aligned}
\end{equation*}
The first norm in parentheses is finite because $sq'<N$, which is equivalent to $\Lambda(q,s)<1$.

(b) Let $\varphi=\varphi_1+\varphi_2$ as in Definition~\ref{def:Y}. By \eqref{eq:smoothing-short} with $(\rho,\nu)=(\infty,0)$, applied to $|\varphi_i|$,
\begin{equation*}
\sup_{x\in\R^N}\int_{\R^N}G_b(x,y,t)|\varphi_i(y)|\,dy\le C\,t^{-\frac{N}{2-b}\Lambda(q_i,s_i)}\|\varphi_i\|_{L^{q_i}_{s_i}},\qquad i=1,2 .
\end{equation*}
This proves the first two assertions; in particular, $\bs_b(t)\varphi\in\mathcal S'(\R^N)$. Since $1<q_i<\infty$ and $(q_i,s_i)$ is admissible, Proposition~\ref{Tempered}\,(iii) (if $s_i=0$) or (iv) (if $s_i>0$) gives $\bs_b(t)\varphi_i\to\varphi_i$ in $L^{q_i}_{s_i}(\R^N)$, hence in $\mathcal S'(\R^N)$ by (a).

(c) By the Chapman--Kolmogorov identity \eqref{P2} and Tonelli's theorem,
\begin{equation*}
\int_{\R^N}G_b(x,\xi,t)\int_{\R^N}G_b(\xi,y,s)|\varphi(y)|\,dy\,d\xi=\int_{\R^N}G_b(x,y,t+s)|\varphi(y)|\,dy ,
\end{equation*}
which is finite by (b). Fubini's theorem then gives the identity.

(d) By \eqref{uniformbd} (with $(r,\mu)=(q,s)$), $\|\bs_b(t)\|_{L^q_s\to L^q_s}\le C_0$ for all $t>0$. Let $\varphi\in L^q_s(\R^N)\subset\mathcal Y$. For $t\ge0$ and $h>0$, (c) gives
\begin{equation*}
\|\bs_b(t+h)\varphi-\bs_b(t)\varphi\|_{L^q_s}=\|\bs_b(t)(\bs_b(h)\varphi-\varphi)\|_{L^q_s}\le C_0\|\bs_b(h)\varphi-\varphi\|_{L^q_s},
\end{equation*}
and, for $0<h\le t$, $\|\bs_b(t-h)\varphi-\bs_b(t)\varphi\|_{L^q_s}\le C_0\|\varphi-\bs_b(h)\varphi\|_{L^q_s}$. Both right-hand sides tend to $0$ as $h\to0^+$ by Proposition~\ref{Tempered}\,(iii)--(iv).

(e) The first assertion follows from \eqref{eq:dilation-weighted}. Applying \eqref{selfformkernel} to both sides, one obtains $G_b(x,y,t)=\lambda^NG_b(\lambda x,\lambda y,\lambda^{2-b}t)$ for all $\lambda,t>0$. The change of variables $z=\lambda y$ then gives
\begin{equation*}
\begin{aligned}
\bs_b(t)(D_\lambda\varphi)(x)&=\int_{\R^N}\lambda^{-N}G_b(x,\lambda^{-1}z,t)\varphi(z)\,dz\\
&=\int_{\R^N}G_b(\lambda x,z,\lambda^{2-b}t)\varphi(z)\,dz=D_\lambda\big(\bs_b(\lambda^{2-b}t)\varphi\big)(x),
\end{aligned}
\end{equation*}
all integrals being absolutely convergent by (b).
\end{proof}

\begin{lem}\label{lem:homog}
Assume \eqref{eq:standing}. Let $0<\beta<N$, let $\omega\in L^\infty(\R^N)$ be homogeneous of degree $0$, and set $\varphi_\beta:=\omega\,|\cdot|^{-\beta}$. Then $\varphi_\beta\in\mathcal Y$. Moreover, if $1<\rho\le\infty$ and $\nu\ge0$ satisfy $\Lambda(\rho,\nu)<\beta/N$, then $C_\beta(\rho,\nu):=\|\bs_b(1)|\cdot|^{-\beta}\|_{L^\rho_\nu}<\infty$ and
\begin{equation}\label{eq:homog}
t^{\gamma_\beta(\rho,\nu)}\,\|\bs_b(t)\varphi_\beta\|_{L^\rho_\nu}=\|\bs_b(1)\varphi_\beta\|_{L^\rho_\nu}\le C_\beta(\rho,\nu)\,\|\omega\|_\infty,\qquad t>0 .
\end{equation}
\end{lem}

\begin{proof}
Write $|\cdot|^{-\beta}=\psi_1+\psi_2$ with $\psi_1:=|\cdot|^{-\beta}\chi_{\{|x|\le1\}}$ and $\psi_2:=|\cdot|^{-\beta}\chi_{\{|x|>1\}}$. In polar coordinates, one sees that, for $1<q<\infty$ and $s\ge0$, $\psi_1\in L^q_s$ if and only if $\Lambda(q,s)>\beta/N$, and $\psi_2\in L^q_s$ if and only if $\Lambda(q,s)<\beta/N$; moreover $\psi_2\in L^\infty_s$ if and only if $s\le\beta$. Taking $s=0$ and $q\in(1,N/\beta)$ for $\psi_1$, $q\in(N/\beta,\infty)$ for $\psi_2$, and using $\omega\in L^\infty$, we get $\varphi_\beta\in\mathcal Y$.

Now let $(\rho,\nu)$ be as in the statement. Then $\nu<\beta<N$. Choose $q_1$ with $\frac{\beta-\nu}{N}<\frac1{q_1}<1-\frac{\nu}{N}$, which is possible because $\beta<N$; then $\psi_1\in L^{q_1}_\nu$, $(q_1,\nu)$ is admissible, and $q_1\le\rho$ because $\frac1{q_1}>\frac{\beta-\nu}{N}>\frac1\rho$. Also $\psi_2\in L^{\rho}_\nu$ and $(\rho,\nu)$ is admissible. Applying \eqref{eq:smoothing-short} with $(q,s)=(q_1,\nu)$ to $\psi_1$, and with $(q,s)=(\rho,\nu)$ to $\psi_2$, we obtain $C_\beta(\rho,\nu)\le C(\|\psi_1\|_{L^{q_1}_\nu}+\|\psi_2\|_{L^\rho_\nu})<\infty$.

Since $\omega$ is homogeneous of degree $0$, $D_\lambda\varphi_\beta=\lambda^{-\beta}\varphi_\beta$. By Lemma~\ref{lem:Y}\,(e),
\begin{equation*}
\bs_b(t)\varphi_\beta=\lambda^{\beta}\bs_b(t)(D_\lambda\varphi_\beta)=\lambda^{\beta}D_\lambda\big(\bs_b(\lambda^{2-b}t)\varphi_\beta\big),\qquad\lambda>0 .
\end{equation*}
Choosing $\lambda=t^{-\frac1{2-b}}$ and using \eqref{eq:dilation-weighted},
\begin{equation*}
\|\bs_b(t)\varphi_\beta\|_{L^\rho_\nu}=t^{-\frac{\beta}{2-b}}\,t^{\frac{1}{2-b}\left(\nu+\frac N\rho\right)}\|\bs_b(1)\varphi_\beta\|_{L^\rho_\nu}=t^{-\gamma_\beta(\rho,\nu)}\|\bs_b(1)\varphi_\beta\|_{L^\rho_\nu}.
\end{equation*}
Finally, $|\bs_b(1)\varphi_\beta|\le\|\omega\|_\infty\,\bs_b(1)|\cdot|^{-\beta}$ because $G_b\ge0$.
\end{proof}

\subsection{The main global existence result}

\begin{thm}\label{self}
Assume \eqref{eq:standing}. Let $p<r<\infty$ and $0\le\mu<N$ satisfy
\begin{equation}\label{mu}
\frac{\alpha}{p-1}\leq\mu<\frac{N+\alpha}{p},
\end{equation}
\begin{equation}\label{rmu}
   \frac{\alpha+\sigma^{*}}{Np}<\frac{1}{r}+\frac{\mu}{N}<\min\left( \frac{N+\alpha}{Np},\, \frac{\sigma^{*}}{N}\right),
\end{equation}
and set
\begin{equation}\label{Gamma}
    \gamma:=\gamma_{\sigma^*}(r,\mu)=\frac{N}{2-b}\left(\frac{\sigma^*}{N}-\frac{1}{r}-\frac{\mu}{N}\right).
\end{equation}
Then $0<\gamma<\frac1p$, and there exists $R>0$ with the following property. For every $\varphi\in\mathcal Y$ satisfying
\begin{equation}\label{Selfnorm0}
    \|\varphi\|_{*}:=\sup_{t>0} t^{\gamma} \| \bs_b(t) \varphi \|_{L^r_{\mu}} \le R,
\end{equation}
the integral equation \eqref{Duhamel} has a unique solution $u$ in the set
\begin{equation*}
B_{2R}:=\Big\{u\in C((0,\infty);L^r_\mu(\R^N)):\ \sup_{t>0}t^\gamma\|u(t)\|_{L^r_\mu}\le 2R\Big\}.
\end{equation*}
This solution satisfies
\begin{equation}\label{Selfnorm1}
    \sup_{t>0} t^{\gamma} \| u(t) \|_{L^r_{\mu}} \le 2\|\varphi\|_*,
\end{equation}
and it has the following properties.
\begin{enumerate}[label=(\roman*)]
\item Let $\frac rp\le\bar r\le\infty$ and $0\le\bar\mu\le p\mu-\alpha$ satisfy $\Lambda(\bar r,\bar\mu)\ge\frac{\sigma^*}{N}$. Then there exists $C>0$ such that
\begin{equation}\label{Selfnorm10}
\|u(t)-\bs_b(t)\varphi\|_{L^{\bar r}_{\bar\mu}}\le C\,t^{\frac{N}{2-b}\left(\Lambda(\bar r,\bar\mu)-\frac{\sigma^*}{N}\right)},\qquad t>0.
\end{equation}
In particular, $u(t)-\bs_b(t)\varphi\to0$ in $L^{\bar r}_{\bar\mu}(\R^N)$ as $t\to0^+$ if $\Lambda(\bar r,\bar\mu)>\frac{\sigma^*}{N}$, and $u-\bs_b(\cdot)\varphi\in L^\infty((0,\infty);L^{\bar r}_{\bar\mu}(\R^N))$ if $\Lambda(\bar r,\bar\mu)=\frac{\sigma^*}{N}$.
\item $u(t)\to\varphi$ in $\mathcal S'(\R^N)$ as $t\to0^+$.
\item If $\varphi\ge0$ almost everywhere, then $u(t)\ge0$ almost everywhere for every $t>0$.
\item For every $(\widetilde r,\widetilde\mu)\in[r,\infty]\times[0,\mu]$, the exponent $\widetilde\gamma:=\gamma_{\sigma^*}(\widetilde r,\widetilde\mu)$ is positive and
\begin{equation}\label{Selfnorm01}
\sup_{t>0}t^{\widetilde{\gamma}}\|u(t)\|_{L^{\widetilde{r}}_{\widetilde{\mu}}}\le C(\widetilde r,\widetilde\mu)<\infty,
\end{equation}
where $C(\widetilde r,\widetilde\mu)$ depends only on $N,b,\alpha,p,r,\mu,\widetilde r,\widetilde\mu$ and $R$.
\item If $\psi\in\mathcal Y$ also satisfies \eqref{Selfnorm0} and $v$ is the corresponding solution, then, for every $(\widetilde r,\widetilde\mu)\in[r,\infty]\times[0,\mu]$,
\begin{equation}\label{Selfnorm2}
   \sup_{t>0}t^{\widetilde{\gamma}}\|u(t)-v(t)\|_{L^ {\widetilde{r}}_{\widetilde{\mu}}}\leq C\,\sup_{t>0}t^{\gamma}\|\bs_b(t)(\varphi-\psi)\|_{L^r_{\mu}},
\end{equation}
where $C$ depends only on $N,b,\alpha,p,r,\mu,\widetilde r,\widetilde\mu$ and $R$.
\item Let $0<\delta<1-p\gamma$. There exists $R_\delta\in(0,R]$ such that, if $\varphi,\psi\in\mathcal Y$ satisfy \eqref{Selfnorm0} with $R_\delta$ in place of $R$ and
\begin{equation}\label{strong}
 \sup_{t>0}t^{\gamma+\delta}\|\bs_b(t)(\varphi-\psi)\|_{L^r_{\mu}}<\infty,
\end{equation}
then, for every $(\widetilde r,\widetilde\mu)\in[r,\infty]\times[0,\mu]$,
\begin{equation}\label{Selfnorm3}
\sup_{t>0}t^{\widetilde{\gamma}+\delta}\|u(t)-v(t)\|_{L^ {\widetilde{r}}_{\widetilde{\mu}}}\leq C_{\delta}\,\sup_{t>0}t^{\gamma+\delta}\|\bs_b(t)(\varphi-\psi)\|_{L^r_{\mu}},
\end{equation}
where $C_\delta$ depends only on $N,b,\alpha,p,r,\mu,\widetilde r,\widetilde\mu$ and $\delta$.
\end{enumerate}
\end{thm}

\begin{rem}\label{rem:admissible}
\rm
The set of pairs $(r,\mu)$ allowed in Theorem~\ref{self} is nonempty. Indeed, by \eqref{eq:sigma-identity} and $\sigma^*<N$ we have $\alpha<(p-1)\sigma^*<(p-1)N$, so that $\frac{\alpha}{p-1}<\frac{N+\alpha}{p}$. Let $\mu:=\max\{0,\frac{\alpha}{p-1}\}$, which satisfies \eqref{mu}. One checks directly that
\begin{equation*}
\frac{\mu}{N}<\min\Big(\frac{N+\alpha}{Np},\frac{\sigma^*}{N}\Big)\qquad\text{and}\qquad \frac{\mu}{N}+\frac1p>\frac{\alpha+\sigma^*}{Np},
\end{equation*}
the last inequality being equivalent to $p\mu+N>\alpha+\sigma^*$. Moreover, the interval in \eqref{rmu} is nonempty, because $\sigma^*<N$ and $\alpha<(p-1)\sigma^*$. Hence the interval $(\frac{\mu}{N},\frac{\mu}{N}+\frac1p)$, which is the range of $\frac1r+\frac{\mu}{N}$ for $p<r<\infty$, meets the interval in \eqref{rmu}, and every $r$ with $\frac1r+\frac{\mu}{N}$ in the intersection is admissible. In the rest of the paper, we fix such a pair $(r,\mu)$, and we write $\Lambda_0:=\Lambda(r,\mu)$ where $\Lambda$ is given by~\eqref{eq:Lambda}.
\end{rem}

\begin{rem}\rm
~\begin{enumerate}
\item[(i)] Taking $(\widetilde{r},\widetilde{\mu})=(\infty,0)$ in \eqref{Selfnorm01}, we obtain the $L^\infty$ decay estimate
\begin{equation}
    \label{Linfty-decay}
    \|u(t)\|_{L^\infty}\;\lesssim\; t^{-\frac{\sigma^*}{2-b}}, \qquad t>0.
\end{equation}
\item[(ii)] When $\alpha=b$, \eqref{Linfty-decay} gives the decay rate $t^{-\frac{2}{(2-b)(p-1)}}$, which becomes faster as $b\to2^-$, although the Fujita exponent is then the classical one, $1+\frac2N$.
\item[(iii)] Uniqueness in Theorem~\ref{self} holds in the ball $B_{2R}$. For singular initial data such as the homogeneous profiles of Theorem~\ref{self0}, uniqueness may fail in larger classes; see \cite{BC, RT, Terr1, Terr2} for the classical heat equation and \cite{Tayachi, CITT} for the Hardy--H\'enon parabolic equation.
\end{enumerate}
\end{rem}

We now collect two consequences of \eqref{mu}--\eqref{rmu}. First, $0<\gamma<\frac1p$. Indeed, $\gamma>0$ is the second inequality in \eqref{rmu}, while, by \eqref{eq:sigma-identity}, $p\gamma<1$ is equivalent to $N\Lambda_0>\sigma^*-\frac{2-b}{p}=\frac{\sigma^*+\alpha}{p}$, which is the first inequality in \eqref{rmu}. Second, the pair $(\frac rp,p\mu-\alpha)$ satisfies
\begin{equation}\label{eq:param}
1<\frac rp<r,\qquad \mu\le p\mu-\alpha<N,\qquad \Lambda_0\le\Lambda\Big(\frac rp,p\mu-\alpha\Big)=p\Lambda_0-\frac{\alpha}{N}<1 .
\end{equation}
Here $\mu\le p\mu-\alpha$ is the first inequality in \eqref{mu}, $p\mu-\alpha<N$ is the second one, $\Lambda_0\le p\Lambda_0-\frac{\alpha}{N}$ follows from $(p-1)\Lambda_0\ge\frac{(p-1)\mu}{N}\ge\frac{\alpha}{N}$, and $p\Lambda_0-\frac{\alpha}{N}<1$ is the upper bound $\Lambda_0<\frac{N+\alpha}{Np}$ in \eqref{rmu}. By \eqref{eq:sigma-identity} and \eqref{Gamma},
\begin{equation*}
\frac{N}{2-b}\Big((p-1)\Lambda_0-\frac{\alpha}{N}\Big)=1-(p-1)\gamma ,
\end{equation*}
so that \eqref{eq:smoothing-short} with $(q,s)=(\frac rp,p\mu-\alpha)$ and $(\rho,\nu)=(r,\mu)$ yields
\begin{equation}\label{ineq-0}
\|\bs_b(t)g\|_{L^r_\mu}\le C_\sharp\,t^{(p-1)\gamma-1}\|g\|_{L^{r/p}_{p\mu-\alpha}},\qquad t>0,\ g\in L^{r/p}_{p\mu-\alpha}(\R^N).
\end{equation}
For a function $u$ on $(0,\infty)\times\R^N$, we write $f(u)(\tau):=|\cdot|^{\alpha}|u(\tau)|^{p-1}u(\tau)$, and $\mathcal N(u)$ denotes the Duhamel term
\begin{equation}\label{Duhamel1}
    \mathcal{N}(u)(t):= \int_0^t \bs_b(t-\tau)f(u)(\tau)\, d\tau,
    \qquad
    \mathcal{F}_{\varphi}(u)(t):= \bs_b(t)\varphi + \mathcal{N}(u)(t).
\end{equation}
Since $\||\cdot|^{p\mu}|u|^{p}\|_{r/p}=\||\cdot|^{\mu}u\|_r^p$, H\"older's inequality and the elementary inequality $\big||A|^{p-1}A-|B|^{p-1}B\big|\le p\,(|A|^{p-1}+|B|^{p-1})|A-B|$ give
\begin{equation}\label{ineq-2}
\begin{gathered}
\|f(u)(\tau)-f(v)(\tau)\|_{L^{r/p}_{p\mu-\alpha}}\le p\left(\|u(\tau)\|^{p-1}_{L^r_\mu}+\|v(\tau)\|^{p-1}_{L^r_\mu}\right)\|u(\tau)-v(\tau)\|_{L^r_\mu},\\
\|f(u)(\tau)\|_{L^{r/p}_{p\mu-\alpha}}=\|u(\tau)\|_{L^r_\mu}^p .
\end{gathered}
\end{equation}

\begin{lem}\label{lem:Duhamel}
Let $(r,\mu,\gamma)$ be as in Theorem~\ref{self}, and let $u\in C((0,\infty);L^r_\mu(\R^N))$ satisfy $M:=\sup_{t>0}t^\gamma\|u(t)\|_{L^r_\mu}<\infty$. Then $f(u)\in C((0,\infty);L^{r/p}_{p\mu-\alpha}(\R^N))$; for every $t>0$, the integral defining $\mathcal N(u)(t)(x)$ converges absolutely for almost every $x$; and $\mathcal N(u)\in C((0,\infty);L^r_\mu(\R^N))$. Moreover, for $0<s<t$,
\begin{equation}\label{eq:restart}
\mathcal N(u)(t)=\bs_b(t-s)\,\mathcal N(u)(s)+\int_s^t\bs_b(t-\tau)f(u)(\tau)\,d\tau .
\end{equation}
In particular, if $\varphi\in\mathcal Y$ and $u=\mathcal F_\varphi(u)$, then $u(t)=\bs_b(t-s)u(s)+\int_s^t\bs_b(t-\tau)f(u)(\tau)\,d\tau$ for $0<s<t$.
\end{lem}

\begin{proof}
Since $u$ is continuous with values in $L^r_\mu$, it has a representative that is measurable on $(0,\infty)\times\R^N$, which we use. Set $Z:=L^{r/p}_{p\mu-\alpha}(\R^N)$; by \eqref{eq:param}, $(\frac rp,p\mu-\alpha)$ is admissible and $1<\frac rp<\infty$. By \eqref{ineq-2}, $f(u)$ is continuous with values in $Z$ and $\|f(u)(\tau)\|_Z\le M^p\tau^{-p\gamma}$. By \eqref{ineq-0} and Minkowski's integral inequality,
\begin{equation*}
\Big\|\int_0^t\bs_b(t-\tau)|f(u)(\tau)|\,d\tau\Big\|_{L^r_\mu}\le C_\sharp M^p\int_0^t(t-\tau)^{(p-1)\gamma-1}\tau^{-p\gamma}\,d\tau<\infty,
\end{equation*}
because $(p-1)\gamma>0$ and $p\gamma<1$. This gives the absolute convergence.

Let $h\in Z$, $\eta>0$ and $\eta'>\frac{\eta}{2}$. Lemma~\ref{lem:Y}\,(c) and \eqref{ineq-0} give
\begin{equation*}
\|\bs_b(\eta')h-\bs_b(\eta)h\|_{L^r_\mu}=\big\|\bs_b(\tfrac\eta2)\big(\bs_b(\eta'-\tfrac\eta2)h-\bs_b(\tfrac\eta2)h\big)\big\|_{L^r_\mu}\le C_\sharp\big(\tfrac\eta2\big)^{(p-1)\gamma-1}\big\|\bs_b(\eta'-\tfrac\eta2)h-\bs_b(\tfrac\eta2)h\big\|_Z ,
\end{equation*}
which tends to $0$ as $\eta'\to\eta$ by Lemma~\ref{lem:Y}\,(d) applied in $Z$. Together with \eqref{ineq-0} and the continuity of $f(u)$, this shows that $(\eta,\tau)\mapsto\bs_b(\eta)f(u)(\tau)$ is continuous from $(0,\infty)^2$ into $L^r_\mu$. We may therefore write $\mathcal N(u)(t)=t\int_0^1\bs_b(t(1-\theta))f(u)(t\theta)\,d\theta$ as an $L^r_\mu$-valued Bochner integral, which coincides almost everywhere with the pointwise integral by Fubini's theorem. For each $\theta\in(0,1)$ the integrand is continuous in $t$, and for $t\ge t_0>0$ its norm is bounded by $C_\sharp M^p\,t_0^{-\gamma}(1-\theta)^{(p-1)\gamma-1}\theta^{-p\gamma}$, which is integrable on $(0,1)$. Dominated convergence gives $\mathcal N(u)\in C((0,\infty);L^r_\mu(\R^N))$.

For $0<\tau<s<t$, Lemma~\ref{lem:Y}\,(c) gives $\bs_b(t-\tau)f(u)(\tau)=\bs_b(t-s)\bs_b(s-\tau)f(u)(\tau)$. Integrating in $\tau\in(0,s)$ and exchanging the order of integration, which is justified by the absolute convergence proved above together with \eqref{P2} and Tonelli's theorem, we obtain $\int_0^s\bs_b(t-\tau)f(u)(\tau)\,d\tau=\bs_b(t-s)\mathcal N(u)(s)$, which is \eqref{eq:restart}. The last assertion follows from \eqref{eq:restart} and $\bs_b(t)\varphi=\bs_b(t-s)\bs_b(s)\varphi$.
\end{proof}

The decay estimates \eqref{Selfnorm01}--\eqref{Selfnorm3} at a general pair $(\widetilde r,\widetilde\mu)$ are obtained from those at $(r,\mu)$ by a finite iteration. The next lemma provides the intermediate pairs.

\begin{lem}\label{lem:chain}
Let $(r,\mu)$ be as in Theorem~\ref{self}, and let $(\widetilde r,\widetilde\mu)\in[r,\infty]\times[0,\mu]$. There exist an integer $K\ge1$ and pairs $(\rho_k,\nu_k)$, $0\le k\le K$, such that $(\rho_0,\nu_0)=(r,\mu)$ and $(\rho_K,\nu_K)=(\widetilde r,\widetilde\mu)$. Moreover, setting $\Lambda_k:=\Lambda(\rho_k,\nu_k)$, where $\Lambda$ is defined in~\eqref{eq:Lambda}, we have, for $0\le k<K$,
\begin{gather}
r\le\rho_k\le\rho_{k+1}\le\infty,\quad \rho_k<\infty,\quad \widetilde\mu\le\nu_{k+1}\le\nu_k\le\mu,\quad \nu_{k+1}\le p\nu_k-\alpha,\label{eq:chain1}\\
\frac{\alpha}{N}\le p\Lambda_k-\Lambda_{k+1}<\frac{2+\alpha-b}{N}.\label{eq:chain2}
\end{gather}
Consequently, for $0\le k<K$, estimate \eqref{eq:smoothing-short} holds with $(\rho,\nu)=(\rho_{k+1},\nu_{k+1})$ both for $(q,s)=(\rho_k,\nu_k)$ and for $(q,s)=(\frac{\rho_k}{p},p\nu_k-\alpha)$. In the second case the exponent of $t$ equals $-a_k$, where
\begin{equation*}
a_k:=\frac{N}{2-b}\Big(p\Lambda_k-\frac{\alpha}{N}-\Lambda_{k+1}\Big)\in[0,1).
\end{equation*}
\end{lem}

\begin{proof}
For an integer $K\ge1$, set $\lambda_k:=\frac{p^K-p^k}{p^K-1}$ for $0\le k\le K$ and $\kappa_K:=\frac{p^K}{p^K-1}>1$. Then $1=\lambda_0>\lambda_1>\dots>\lambda_K=0$ and $p\lambda_k-\lambda_{k+1}=(p-1)\kappa_K$ for $0\le k<K$. Consequently, for real numbers $X,\widetilde X$ and $x_k:=\lambda_kX+(1-\lambda_k)\widetilde X$,
\begin{equation}\label{eq:affine}
p\,x_k-x_{k+1}=(p-1)\big(\widetilde X+\kappa_K(X-\widetilde X)\big),\qquad 0\le k<K .
\end{equation}
Define $\frac1{\rho_k}:=\frac{\lambda_k}{r}+\frac{1-\lambda_k}{\widetilde r}$ and $\nu_k:=\lambda_k\mu+(1-\lambda_k)\widetilde\mu$. Since $\lambda_k$ decreases, $\frac1r\ge\frac1{\widetilde r}$ and $\mu\ge\widetilde\mu$, the sequences $(\frac1{\rho_k})$ and $(\nu_k)$ are nonincreasing, and $\frac1{\rho_k}\ge\frac{\lambda_k}{r}>0$ for $k<K$. This gives all assertions in \eqref{eq:chain1} except the last one. By \eqref{eq:affine} with $(X,\widetilde X)=(\mu,\widetilde\mu)$, and since $\kappa_K>1$,
\begin{equation*}
p\nu_k-\nu_{k+1}=(p-1)\big(\widetilde\mu+\kappa_K(\mu-\widetilde\mu)\big)\ge(p-1)\mu\ge\alpha ,
\end{equation*}
which is the last assertion in \eqref{eq:chain1}. By \eqref{eq:affine} with $(X,\widetilde X)=(\Lambda_0,\widetilde\Lambda)$, $\widetilde\Lambda:=\Lambda(\widetilde r,\widetilde\mu)\le\Lambda_0$,
\begin{equation*}
p\Lambda_k-\Lambda_{k+1}=(p-1)\big(\widetilde\Lambda+\kappa_K(\Lambda_0-\widetilde\Lambda)\big)\ge(p-1)\Lambda_0\ge\frac{(p-1)\mu}{N}\ge\frac{\alpha}{N} .
\end{equation*}
As $K\to\infty$, $\kappa_K\to1$ and the right-hand side of the identity tends to $(p-1)\Lambda_0<(p-1)\frac{\sigma^*}{N}=\frac{2+\alpha-b}{N}$, by \eqref{rmu} and \eqref{eq:sigma-identity}. Choosing $K$ large enough gives \eqref{eq:chain2}.

For the consequences, note that $1<\rho_k\le\rho_{k+1}$, $\nu_{k+1}\le\nu_k$ and $\Lambda_{k+1}\le\Lambda_k\le\Lambda_0<1$, which gives the first case. In the second case, $q=\frac{\rho_k}{p}\ge\frac rp>1$, $q\le\rho_{k+1}$, $\nu_{k+1}\le s=p\nu_k-\alpha\le p\mu-\alpha<N$ by \eqref{eq:chain1} and \eqref{mu}, and $\Lambda_{k+1}\le\Lambda(q,s)=p\Lambda_k-\frac{\alpha}{N}\le p\Lambda_0-\frac{\alpha}{N}<1$ by \eqref{eq:chain2} and \eqref{eq:param}. Finally, $a_k\in[0,1)$ is equivalent to \eqref{eq:chain2}.
\end{proof}

\begin{proof}[Proof of Theorem \ref{self}]
We have already shown that $0<\gamma<\frac1p$. Let
\begin{equation*}
X:=\Big\{u\in C((0,\infty);L^r_\mu(\R^N)):\ \|u\|_X:=\sup_{t>0}t^\gamma\|u(t)\|_{L^r_\mu}<\infty\Big\},
\end{equation*}
which is a Banach space.

\emph{Existence and uniqueness.} Let $u,v\in X$. By \eqref{ineq-0} and \eqref{ineq-2},
\begin{equation*}
\|\mathcal N(u)(t)-\mathcal N(v)(t)\|_{L^r_\mu}\le pC_\sharp\big(\|u\|_X^{p-1}+\|v\|_X^{p-1}\big)\|u-v\|_X\int_0^t(t-\tau)^{(p-1)\gamma-1}\tau^{-p\gamma}\,d\tau .
\end{equation*}
The substitution $\tau=t\theta$ gives
\begin{equation}\label{ineq-3}
\|\mathcal N(u)-\mathcal N(v)\|_X\le C_1\big(\|u\|_X^{p-1}+\|v\|_X^{p-1}\big)\|u-v\|_X,
\end{equation}
where
\begin{equation}\label{const}
C_1:=pC_\sharp\int_0^1(1-\theta)^{(p-1)\gamma-1}\theta^{-p\gamma}\,d\theta<\infty,
\end{equation}
the integral being finite because $(p-1)\gamma>0$ and $p\gamma<1$. Let $\varphi\in\mathcal Y$ satisfy $\|\varphi\|_*<\infty$, where $\mathcal{Y}$ is introduced in~Definition~\ref{def:Y}. Then $t\mapsto\bs_b(t)\varphi$ belongs to $C((0,\infty);L^r_\mu)$: for $0<s<t$, $\bs_b(t)\varphi=\bs_b(t-s)\bs_b(s)\varphi$ by Lemma~\ref{lem:Y}\,(c), $\bs_b(s)\varphi\in L^r_\mu$, and Lemma~\ref{lem:Y}\,(d) applies. Together with Lemma~\ref{lem:Duhamel}, this shows that $\mathcal F_\varphi$ maps $X$ into $X$. We choose $R>0$ such that
\begin{equation*}
C_1(2R)^{p-1}\le\frac14,
\end{equation*}
and we let $B:=\{u\in X:\ \|u\|_X\le2R\}$. If $\|\varphi\|_*\le R$ and $u,v\in B$, then \eqref{ineq-3} gives
\begin{equation*}
\|\mathcal F_\varphi(u)\|_X\le\|\varphi\|_*+C_1\|u\|_X^{p}\le R+\frac R2\le2R,\qquad \|\mathcal F_\varphi(u)-\mathcal F_\varphi(v)\|_X\le\frac12\|u-v\|_X .
\end{equation*}
By the Banach fixed-point theorem, $\mathcal F_\varphi$ has a unique fixed point $u\in B$, which is the unique solution of \eqref{Duhamel} in $B$. Since $\|u\|_X\le\|\varphi\|_*+C_1(2R)^{p-1}\|u\|_X\le\|\varphi\|_*+\frac14\|u\|_X$, we obtain \eqref{Selfnorm1}. If $\psi\in\mathcal Y$ also satisfies \eqref{Selfnorm0} and $v=\mathcal F_\psi(v)\in B$, the same argument gives
\begin{equation}\label{ineq-4}
\|u-v\|_X\le\sup_{t>0}t^\gamma\|\bs_b(t)(\varphi-\psi)\|_{L^r_\mu}+\frac12\|u-v\|_X,\;\text{hence}\; \|u-v\|_X\le2\sup_{t>0}t^\gamma\|\bs_b(t)(\varphi-\psi)\|_{L^r_\mu}.
\end{equation}

\emph{Proof of (i).} Let $(\bar r,\bar\mu)$ be as in (i). Since $\frac1{\bar r}\le\frac pr$ and $\bar\mu\le p\mu-\alpha$, we have $\Lambda(\bar r,\bar\mu)\le\Lambda(\frac rp,p\mu-\alpha)$, so \eqref{eq:smoothing-short} applies with $(q,s)=(\frac rp,p\mu-\alpha)$ and $(\rho,\nu)=(\bar r,\bar\mu)$, by \eqref{eq:param}. With $a:=\frac{N}{2-b}\big(p\Lambda_0-\frac{\alpha}{N}-\Lambda(\bar r,\bar\mu)\big)\ge0$, we get from \eqref{ineq-2} and \eqref{Selfnorm1}
\begin{equation*}
\begin{aligned}
\|u(t)-\bs_b(t)\varphi\|_{L^{\bar r}_{\bar\mu}}=\|\mathcal N(u)(t)\|_{L^{\bar r}_{\bar\mu}}&\le C(2R)^p\int_0^t(t-\tau)^{-a}\tau^{-p\gamma}\,d\tau\\
&=C(2R)^p\,t^{1-a-p\gamma}\int_0^1(1-\theta)^{-a}\theta^{-p\gamma}\,d\theta .
\end{aligned}
\end{equation*}
By \eqref{eq:sigma-identity} and \eqref{Gamma}, $1-a-p\gamma=\frac{N}{2-b}\big(\Lambda(\bar r,\bar\mu)-\frac{\sigma^*}{N}\big)\ge0$; hence $a\le1-p\gamma<1$, and the last integral is finite. This proves \eqref{Selfnorm10}.

\emph{Proof of (ii).} We write $u(t)-\varphi=(\bs_b(t)\varphi-\varphi)+\mathcal N(u)(t)$. The first term tends to $0$ in $\mathcal S'$ by Lemma~\ref{lem:Y}\,(b). For the second, we take $(\bar r,\bar\mu)=(\frac rp,p\mu-\alpha)$ in (i). This pair is admissible by \eqref{eq:param}, and $\Lambda(\frac rp,p\mu-\alpha)-\frac{\sigma^*}{N}=\frac{2-b}{N}(1-p\gamma)>0$. Thus $\mathcal N(u)(t)\to0$ in $L^{r/p}_{p\mu-\alpha}$, hence in $\mathcal S'$ by Lemma~\ref{lem:Y}\,(a).

\emph{Proof of (iii).} Let $\varphi\ge0$. The set $P:=\{u\in B:\ u(t)\ge0\ \text{a.e. for every }t>0\}$ is closed in $X$, because convergence in $L^r_\mu$ implies almost everywhere convergence of a subsequence. Since $G_b\ge0$ and $|u|^{p-1}u\ge0$ when $u\ge0$, we have $\mathcal F_\varphi(P)\subset P$. Hence the fixed point of $\mathcal F_\varphi$ in $B$ belongs to $P$.

\emph{Proof of (iv).} Note first that $\widetilde\gamma\ge\gamma>0$ because $\Lambda(\widetilde r,\widetilde\mu)\le\Lambda_0$. Let $(\rho_k,\nu_k)_{0\le k\le K}$ be given by Lemma~\ref{lem:chain}, and set $\gamma_k:=\gamma_{\sigma^*}(\rho_k,\nu_k)$ and $M_k:=\sup_{t>0}t^{\gamma_k}\|u(t)\|_{L^{\rho_k}_{\nu_k}}$. Then $M_0\le2R$. Assume that $M_k<\infty$ for some $0\le k<K$. By Lemma~\ref{lem:Duhamel} with $s=\frac t2$,
\begin{equation*}
u(t)=\bs_b(\tfrac t2)u(\tfrac t2)+\int_{t/2}^t\bs_b(t-\tau)f(u)(\tau)\,d\tau,\qquad t>0 .
\end{equation*}
We estimate the first term by \eqref{eq:smoothing-short} with $(q,s)=(\rho_k,\nu_k)$, and the second by \eqref{eq:smoothing-short} with $(q,s)=(\frac{\rho_k}p,p\nu_k-\alpha)$, using $\|f(u)(\tau)\|_{L^{\rho_k/p}_{p\nu_k-\alpha}}=\|u(\tau)\|^p_{L^{\rho_k}_{\nu_k}}$. By Lemma~\ref{lem:chain},
\begin{equation*}
t^{\gamma_{k+1}}\|u(t)\|_{L^{\rho_{k+1}}_{\nu_{k+1}}}\le C\,t^{\gamma_{k+1}-\frac{N}{2-b}(\Lambda_k-\Lambda_{k+1})}\big(\tfrac t2\big)^{-\gamma_k}M_k+C\,M_k^p\,t^{\gamma_{k+1}}\int_{t/2}^t(t-\tau)^{-a_k}\tau^{-p\gamma_k}\,d\tau .
\end{equation*}
The definition \eqref{eq:Lambda} gives $\gamma_{k+1}-\gamma_k=\frac{N}{2-b}(\Lambda_k-\Lambda_{k+1})$, and \eqref{eq:sigma-identity} gives $\gamma_{k+1}+1-a_k-p\gamma_k=0$. After the substitution $\tau=t\theta$ we obtain
\begin{equation}\label{selfnorm4}
M_{k+1}\le C\,2^{\gamma_k}M_k+C\,M_k^p\int_{1/2}^1(1-\theta)^{-a_k}\theta^{-p\gamma_k}\,d\theta\le C(M_k+M_k^p),
\end{equation}
since $a_k<1$. By induction, $M_K<\infty$, which is \eqref{Selfnorm01}. The constant depends only on the stated quantities.

\emph{Proof of (v).} Let $w:=u-v$, $D:=\sup_{t>0}t^\gamma\|\bs_b(t)(\varphi-\psi)\|_{L^r_\mu}$, and, with the pairs of Lemma~\ref{lem:chain}, $D_k:=\sup_{t>0}t^{\gamma_k}\|w(t)\|_{L^{\rho_k}_{\nu_k}}$. By \eqref{ineq-4}, $D_0\le2D$. By Lemma~\ref{lem:Duhamel}, $w(t)=\bs_b(\frac t2)w(\frac t2)+\int_{t/2}^t\bs_b(t-\tau)\big(f(u)(\tau)-f(v)(\tau)\big)\,d\tau$. As in \eqref{ineq-2},
\begin{equation*}
\|f(u)(\tau)-f(v)(\tau)\|_{L^{\rho_k/p}_{p\nu_k-\alpha}}\le p\left(\|u(\tau)\|^{p-1}_{L^{\rho_k}_{\nu_k}}+\|v(\tau)\|^{p-1}_{L^{\rho_k}_{\nu_k}}\right)\|w(\tau)\|_{L^{\rho_k}_{\nu_k}} .
\end{equation*}
The computation leading to \eqref{selfnorm4}, where now $M_k$ denotes the bound obtained in (iv), which holds for both $u$ and $v$, gives $D_{k+1}\le C(1+M_k^{p-1})D_k$, where $C$ and $M_k$ depend only on the stated quantities. By induction, $D_K\le C D$, which is \eqref{Selfnorm2}.

\emph{Proof of (vi).} Let $0<\delta<1-p\gamma$, and set $B_\delta:=\int_0^1(1-\theta)^{(p-1)\gamma-1}\theta^{-p\gamma-\delta}\,d\theta<\infty$. We choose $R_\delta\in(0,R]$ such that $2pC_\sharp(2R_\delta)^{p-1}B_\delta\le\frac12$. Let $\varphi,\psi$ be as in (vi), let $u,v$ be the corresponding solutions, $w:=u-v$, and $D_\delta:=\sup_{t>0}t^{\gamma+\delta}\|\bs_b(t)(\varphi-\psi)\|_{L^r_\mu}$. By \eqref{Selfnorm1}, $\|u\|_X,\|v\|_X\le2R_\delta$. By \eqref{ineq-0} and \eqref{ineq-2},
\begin{equation*}
\|w(t)\|_{L^r_\mu}\le\|\bs_b(t)(\varphi-\psi)\|_{L^r_\mu}+2pC_\sharp(2R_\delta)^{p-1}\int_0^t(t-\tau)^{(p-1)\gamma-1}\tau^{-(p-1)\gamma}\|w(\tau)\|_{L^r_\mu}\,d\tau .
\end{equation*}
For $T>0$, the quantity $\Phi_T:=\sup_{0<t<T}t^{\gamma+\delta}\|w(t)\|_{L^r_\mu}$ is finite, since $\Phi_T\le4R_\delta T^\delta$. For $0<t<T$, we insert $\|w(\tau)\|_{L^r_\mu}\le\Phi_T\tau^{-\gamma-\delta}$ and substitute $\tau=t\theta$; this gives $t^{\gamma+\delta}\|w(t)\|_{L^r_\mu}\le D_\delta+\frac12\Phi_T$. Hence $\Phi_T\le2D_\delta$ for every $T>0$, which is \eqref{Selfnorm3} for $(\widetilde r,\widetilde\mu)=(r,\mu)$. For a general pair, we argue as in (v) with $D^\delta_k:=\sup_{t>0}t^{\gamma_k+\delta}\|w(t)\|_{L^{\rho_k}_{\nu_k}}$. The time exponents are those of (iv) shifted by $\delta$, and the integral in \eqref{selfnorm4} is replaced by $\int_{1/2}^1(1-\theta)^{-a_k}\theta^{-p\gamma_k-\delta}\,d\theta<\infty$. Thus $D^\delta_{k+1}\le C(1+M_k^{p-1})D^\delta_k$, and $D^\delta_K\le C_\delta D_\delta$.
\end{proof}

\subsection{Proofs of Theorems~\ref{Global-ex} and~\ref{self0}}

As a first consequence of Theorem~\ref{self}, we obtain global solutions for small data in scaling-invariant weighted Lebesgue spaces.

\begin{coro}\label{Global}{(\textbf{Global solutions}.)}
Assume \eqref{eq:standing}, let $(r,\mu)$ be as in Theorem~\ref{self}, and let $1<q\le r$ and $\mu\le\nu<N$ satisfy
\begin{equation}\label{q-nu}
     \frac{1}{q}+ \frac{\nu}{N}= \frac{\sigma^*}{N}.
\end{equation}
There exists $\varepsilon>0$ such that, for every $u_0\in L^q_{\nu}(\R^N)$ with $\|u_0\|_{L^q_{\nu}}\le\varepsilon$, problem \eqref{Duhamel} admits a global solution, given by Theorem~\ref{self}.
\end{coro}

\begin{rem}\rm
Pairs $(q,\nu)$ as in Corollary~\ref{Global} exist. Two particular cases are
\begin{equation*}
\nu=\mu\ \Longrightarrow\ q=\frac{N}{\sigma^*-\mu}=:r_c(\mu),
\qquad\qquad
q=r\ \Longrightarrow\ \nu=\sigma^*-\frac{N}{r}=:\mu_c(r).
\end{equation*}
Indeed, $r_c(\mu)\le r$ and $\mu_c(r)\ge\mu$ because $\Lambda_0<\frac{\sigma^*}{N}$. For $\mu=0$, $r_c(0)$ is the exponent $r_c$ of \eqref{r-c}.
\end{rem}

\begin{proof}[Proof of Corollary \ref{Global}]
The pair $(q,\nu)$ is admissible, since $\Lambda(q,\nu)=\frac{\sigma^*}{N}<1$, and $q<\infty$; hence $u_0\in\mathcal Y$. Since $q\le r$, $\mu\le\nu$ and $\Lambda_0<\frac{\sigma^*}{N}=\Lambda(q,\nu)$, estimate \eqref{eq:smoothing-short}, applied from $L^q_\nu$ to $L^r_\mu$, gives, by \eqref{Gamma},
\begin{equation*}
t^{\gamma}\|\bs_b(t)u_0\|_{L^r_\mu}\le C\,t^{\gamma-\frac{N}{2-b}\left(\frac{\sigma^*}{N}-\Lambda_0\right)}\|u_0\|_{L^q_\nu}=C\,\|u_0\|_{L^q_{\nu}},\qquad t>0 .
\end{equation*}
With $\varepsilon:=R/C$, $u_0$ satisfies \eqref{Selfnorm0}, and Theorem~\ref{self} applies.
\end{proof}

\begin{proof}[Proof of Theorem \ref{Global-ex}]
Let $(r,\mu)$ be fixed as in Remark~\ref{rem:admissible}. Since $\sigma\ge\sigma^*$, we have $\frac{1}{1+|x|^\sigma}\le\min\{1,|x|^{-\sigma}\}\le|x|^{-\sigma^*}$ for $x\neq0$: for $|x|\le1$, this follows from $1\le|x|^{-\sigma^*}$, and for $|x|>1$ from $|x|^{-\sigma}\le|x|^{-\sigma^*}$. Hence \eqref{Ass-GE0} gives
\begin{equation}\label{Ass-GE1}
        |u_0(x)| \leq \kappa\,|x|^{-\sigma^{*}},\qquad x\neq0 .
\end{equation}
In particular, $u_0\chi_{\{|x|\le1\}}\in L^{q}(\R^N)$ for every $q\in(1,\infty)$, and $u_0\chi_{\{|x|>1\}}\in L^q(\R^N)$ for every $q\in(\frac{N}{\sigma^*},\infty)$; thus $u_0\in\mathcal Y$. Since $G_b\ge0$, \eqref{Ass-GE1} and Lemma~\ref{lem:homog} with $\beta=\sigma^*$, $\omega\equiv1$ and $(\rho,\nu)=(r,\mu)$ (note that $\Lambda_0<\frac{\sigma^*}{N}$) give
\begin{equation}\label{est0}
t^{\gamma}\|\bs_b(t)u_0\|_{L^r_\mu}\le\kappa\,t^{\gamma}\big\|\bs_b(t)|\cdot|^{-\sigma^*}\big\|_{L^r_\mu}=\kappa\,C_{\sigma^*}(r,\mu),\qquad t>0 .
\end{equation}
Therefore, if $\kappa\le R/C_{\sigma^*}(r,\mu)$, then $u_0$ satisfies \eqref{Selfnorm0}, and Theorem~\ref{self} provides a global mild solution $u\in C((0,\infty);L^r_\mu(\R^N))$ of \eqref{eq:base}. If $u_0\ge0$, then $u\ge0$ by Theorem~\ref{self}\,(iii).
\end{proof}

\begin{proof}[Proof of Theorem \ref{self0}]
Let $(r,\mu)$ be fixed as in Remark~\ref{rem:admissible}, and let $\varphi=\omega|\cdot|^{-\sigma^*}$. By Lemma~\ref{lem:homog}, $\varphi\in\mathcal Y$ and $\|\varphi\|_*=\|\bs_b(1)\varphi\|_{L^r_\mu}\le C_{\sigma^*}(r,\mu)\|\omega\|_\infty$. If $\|\omega\|_\infty\le R/C_{\sigma^*}(r,\mu)$, Theorem~\ref{self} gives a unique solution $u_{\mathcal S}$ of \eqref{Duhamel} with $\|u_{\mathcal S}\|_X\le2R$.

For $\lambda>0$, we set $u_\lambda(t):=\lambda^{\sigma^*}D_\lambda\big(u_{\mathcal S}(\lambda^{2-b}t)\big)$, which is the transformation \eqref{scaling}. Since $D_\lambda$ is an isomorphism of $L^r_\mu$, $u_\lambda\in C((0,\infty);L^r_\mu)$. By \eqref{eq:dilation-weighted} and $\sigma^*-\mu-\frac Nr=(2-b)\gamma$,
\begin{equation*}
t^\gamma\|u_\lambda(t)\|_{L^r_\mu}=t^\gamma\lambda^{(2-b)\gamma}\|u_{\mathcal S}(\lambda^{2-b}t)\|_{L^r_\mu}=(\lambda^{2-b}t)^\gamma\|u_{\mathcal S}(\lambda^{2-b}t)\|_{L^r_\mu} ,
\end{equation*}
so that $\|u_\lambda\|_X=\|u_{\mathcal S}\|_X\le2R$. Next, $u_\lambda$ solves \eqref{Duhamel} with initial datum $\lambda^{\sigma^*}D_\lambda\varphi$. Indeed, by Lemma~\ref{lem:Y}\,(e), $\bs_b(t)(\lambda^{\sigma^*}D_\lambda\varphi)=\lambda^{\sigma^*}D_\lambda\big(\bs_b(\lambda^{2-b}t)\varphi\big)$. Moreover, since $|x|^\alpha D_\lambda g=\lambda^{-\alpha}D_\lambda(|\cdot|^\alpha g)$,
\begin{equation*}
f(u_\lambda)(\tau)=\lambda^{p\sigma^*-\alpha}D_\lambda\big(f(u_{\mathcal S})(\lambda^{2-b}\tau)\big),\qquad\tau>0 .
\end{equation*} Lemma~\ref{lem:Y}\,(e), applied to $f(u_{\mathcal S})(\lambda^{2-b}\tau)\in L^{r/p}_{p\mu-\alpha}\subset\mathcal Y$, and the substitution $s=\lambda^{2-b}\tau$ give
\begin{equation*}
\mathcal N(u_\lambda)(t)=\lambda^{p\sigma^*-\alpha-(2-b)}D_\lambda\int_0^{\lambda^{2-b}t}\bs_b(\lambda^{2-b}t-s)f(u_{\mathcal S})(s)\,ds=\lambda^{\sigma^*}D_\lambda\big(\mathcal N(u_{\mathcal S})(\lambda^{2-b}t)\big),
\end{equation*}
since $p\sigma^*-\alpha-(2-b)=\sigma^*$ by \eqref{eq:sigma-identity}. Adding the two identities gives the claim. Since $\omega$ is homogeneous of degree $0$, $\lambda^{\sigma^*}D_\lambda\varphi=\varphi$. By the uniqueness part of Theorem~\ref{self}, $u_\lambda=u_{\mathcal S}$ for every $\lambda>0$. Choosing $\lambda=t^{-\frac1{2-b}}$, we obtain \eqref{self00} for almost every $x\in\R^N$. The convergence $u_{\mathcal S}(t)\to\varphi$ in $\mathcal S'(\R^N)$ is Theorem~\ref{self}\,(ii).

Finally, \eqref{self00} gives $\|u_{\mathcal S}(t)\|_\infty=t^{-\frac{\sigma^*}{2-b}}\|u_{\mathcal S}(1)\|_\infty$, and $\|u_{\mathcal S}(1)\|_\infty<\infty$ by \eqref{Linfty-decay}. If $\omega\not\equiv0$, then $\|u_{\mathcal S}(1)\|_\infty>0$; otherwise \eqref{self00} would give $u_{\mathcal S}\equiv0$, which contradicts $u_{\mathcal S}(t)\to\varphi\neq0$ in $\mathcal S'$. This justifies the decay rate $\|u_{\mathcal S}(t)\|_\infty\simeq t^{-\frac{\sigma^*}{2-b}}$ stated in the Introduction.
\end{proof}

\section{Large Time Behavior}
\label{sec:behavior}
This section is devoted to the proof of Theorem~\ref{behavior}. For the classical heat equation, the dependence of the large-time behavior on the spatial decay of the initial data was established in \cite{LeeNi,CazWei,STW2}; for the Hardy--H\'enon parabolic equation, see \cite{SW,CITT2}. In the critical case $\sigma=\sigma^*$, Theorem~\ref{behavior} follows from the stability estimate \eqref{Selfnorm3}. For $\sigma>\sigma^*$, we need decay estimates adapted to the faster decay of the initial data; they are established in Theorem~\ref{Xself} below.

Throughout this section, \eqref{eq:standing} holds, $(r,\mu)$ is fixed as in Remark~\ref{rem:admissible}, $\gamma$ is given by \eqref{Gamma}, $R$ is given by Theorem~\ref{self}, and $\Lambda_0=\Lambda(r,\mu)$ where $\Lambda$ is given by~\eqref{eq:Lambda}.

\begin{thm}\label{Xself}
Let
\begin{equation}\label{Xmu}
\sigma^*<\sigma<N,
\end{equation}
and let $1<r_1<\infty$ be such that $\Lambda_1:=\Lambda(r_1,\mu)$ satisfies
\begin{equation}\label{Xrmu}
\max\Big\{\frac{\mu}{N},\ \frac{\sigma+\alpha}{N}-(p-1)\Lambda_0\Big\}<\Lambda_1<\min\Big\{\frac{\sigma}{N},\ 1+\frac{\alpha}{N}-(p-1)\Lambda_0\Big\}.
\end{equation}
Set
\begin{equation}\label{r2}
\gamma_1:=\gamma_\sigma(r_1,\mu)=\frac{N}{2-b}\Big(\frac{\sigma}{N}-\Lambda_1\Big).
\end{equation}
There exist $R_1\in(0,R]$ and $\delta_1>0$, depending only on $N,b,\alpha,p,\sigma,r,\mu$ and $r_1$, with the following properties. Let $\varphi\in\mathcal Y$ satisfy \eqref{Selfnorm0} with $R_1$ in place of $R$ and
\begin{equation}\label{XSelfnorm0}
K_1(\varphi):=\sup_{t>0}t^{\gamma_1}\|\bs_b(t)\varphi\|_{L^{r_1}_{\mu}}<\infty,
\end{equation}
and let $u$ be the solution of \eqref{Duhamel} given by Theorem~\ref{self}. Then
\begin{equation}\label{XSelfnorm1}
\sup_{t>0}t^{\gamma_1}\|u(t)\|_{L^{r_1}_{\mu}}\le 2K_1(\varphi),
\end{equation}
and, for every $(\widetilde\rho,\widetilde\nu)\in[r_1,\infty]\times[0,\mu]$,
\begin{equation}\label{XSelfnorm01}
\sup_{t>0}t^{\gamma_\sigma(\widetilde\rho,\widetilde\nu)}\|u(t)\|_{L^{\widetilde\rho}_{\widetilde\nu}}<\infty .
\end{equation}
If, moreover, $0<\delta\le\delta_1$ and $\varphi_\sigma:=\omega\,|\cdot|^{-\sigma}\in\mathcal Y$, where $\omega\in L^\infty(\R^N)$ is homogeneous of degree $0$ and satisfies
\begin{equation}\label{Xstrong}
\sup_{t>0}t^{\gamma_1+\delta}\|\bs_b(t)(\varphi-\varphi_\sigma)\|_{L^{r_1}_{\mu}}<\infty,
\end{equation}
then
\begin{equation}\label{XSelfnorm3}
\sup_{t>0}t^{\gamma_1+\delta}\|u(t)-\bs_b(t)\varphi_\sigma\|_{L^{r_1}_{\mu}}<\infty
\qquad\text{and}\qquad
\sup_{t\ge1}t^{\frac{\sigma}{2-b}+\delta}\|u(t)-\bs_b(t)\varphi_\sigma\|_{\infty}<\infty .
\end{equation}
\end{thm}

\begin{rem}\label{rem:Xadmissible}
\rm
The interval in \eqref{Xrmu} is nonempty. Indeed, $\frac{\mu}{N}<\frac{\sigma}{N}$ because $\mu<\sigma^*$ by \eqref{rmu}; $\frac{\mu}{N}<1+\frac{\alpha}{N}-(p-1)\Lambda_0$ because $p\Lambda_0-\frac{\alpha}{N}<1$ and $\Lambda_0\ge\frac{\mu}{N}$; $\frac{\sigma+\alpha}{N}-(p-1)\Lambda_0<\frac{\sigma}{N}$ because $(p-1)\Lambda_0>\frac{(p-1)\mu}{N}\ge\frac{\alpha}{N}$; and $\frac{\sigma+\alpha}{N}-(p-1)\Lambda_0<1+\frac{\alpha}{N}-(p-1)\Lambda_0$ because $\sigma<N$. Given $\Lambda_1$ in this interval, $r_1:=(\Lambda_1-\frac{\mu}{N})^{-1}$ belongs to $(1,\infty)$, since $\Lambda_1>\frac{\mu}{N}$ and $\Lambda_1-\frac{\mu}{N}<1+\frac{\alpha}{N}-(p-1)\Lambda_0-\frac{\mu}{N}\le1$. By \eqref{eq:sigma-identity}, the lower bound $\Lambda_1>\frac{\sigma+\alpha}{N}-(p-1)\Lambda_0$ is equivalent to $(p-1)\gamma+\gamma_1<1$. The upper bound $\Lambda_1<1+\frac{\alpha}{N}-(p-1)\Lambda_0$ states that the pair $(q_1,p\mu-\alpha)$, with $\frac1{q_1}:=\frac{p-1}{r}+\frac1{r_1}$, is admissible, since $\Lambda(q_1,p\mu-\alpha)=(p-1)\Lambda_0+\Lambda_1-\frac{\alpha}{N}$.
\end{rem}

\begin{proof}[Proof of Theorem~\ref{Xself}]
Let $q_1$ be as in Remark~\ref{rem:Xadmissible}. Then $(q_1,p\mu-\alpha)$ is admissible, $q_1\le r_1$, $\mu\le p\mu-\alpha$, and $\Lambda_1\le\Lambda(q_1,p\mu-\alpha)$ because $(p-1)\Lambda_0\ge\frac{\alpha}{N}$. Since $\frac{N}{2-b}\big((p-1)\Lambda_0-\frac{\alpha}{N}\big)=1-(p-1)\gamma$, estimate \eqref{eq:smoothing-short} gives
\begin{equation}\label{Xineq-0}
\|\bs_b(t)g\|_{L^{r_1}_\mu}\le C\,t^{(p-1)\gamma-1}\|g\|_{L^{q_1}_{p\mu-\alpha}},\qquad t>0 .
\end{equation}
By H\"older's inequality, $\|f(u)(\tau)\|_{L^{q_1}_{p\mu-\alpha}}\le\|u(\tau)\|^{p-1}_{L^r_\mu}\|u(\tau)\|_{L^{r_1}_\mu}$. Let
\begin{equation*}
C_2:=C\int_0^1(1-\theta)^{(p-1)\gamma-1}\theta^{-(p-1)\gamma-\gamma_1}\,d\theta ,
\end{equation*}
which is finite because $(p-1)\gamma+\gamma_1<1$ (Remark~\ref{rem:Xadmissible}), and choose $R_1\in(0,R]$ such that $C_2(2R_1)^{p-1}\le\frac12$.

\emph{Proof of \eqref{XSelfnorm1}.} Let $\varphi$ be as in the statement, and let $u_0:=0$ and $u_{n+1}:=\mathcal F_\varphi(u_n)$. By \eqref{ineq-3}, $\|u_{n}\|_X\le\|\varphi\|_*+C_1\|u_{n-1}\|_X^{p}$. Since $\|\varphi\|_*\le R_1$ and $C_1(2R_1)^{p-1}\le C_1(2R)^{p-1}\le\frac14$, induction gives $\|u_n\|_X\le2R_1$ for all $n$. As $\mathcal F_\varphi$ is a contraction on the ball $B$ of the proof of Theorem~\ref{self}, $u_n\to u$ in $X$. Set $E_n:=\sup_{t>0}t^{\gamma_1}\|u_n(t)\|_{L^{r_1}_\mu}$. Then $E_0=0$, and by \eqref{Xineq-0},
\begin{equation*}
\begin{aligned}
E_{n+1}&\le K_1(\varphi)+C(2R_1)^{p-1}E_n\sup_{t>0}t^{\gamma_1}\int_0^t(t-\tau)^{(p-1)\gamma-1}\tau^{-(p-1)\gamma-\gamma_1}\,d\tau\\
&= K_1(\varphi)+C_2(2R_1)^{p-1}E_n\le K_1(\varphi)+\frac12E_n .
\end{aligned}
\end{equation*}
Hence $E_n\le2K_1(\varphi)$ for all $n$. For each $t>0$, $u_n(t)\to u(t)$ in $L^r_\mu$, hence almost everywhere along a subsequence, and Fatou's lemma gives $\|u(t)\|_{L^{r_1}_\mu}\le\liminf_n\|u_n(t)\|_{L^{r_1}_\mu}\le2K_1(\varphi)t^{-\gamma_1}$.

\emph{Proof of \eqref{XSelfnorm01}.} By \eqref{Selfnorm01} with $(\widetilde r,\widetilde\mu)=(\infty,\mu)$, $M_*:=\sup_{t>0}t^{\frac{\sigma^*-\mu}{2-b}}\|u(t)\|_{L^\infty_\mu}<\infty$. Let $(\widetilde\rho,\widetilde\nu)\in[r_1,\infty]\times[0,\mu]$ and $\widetilde\Lambda:=\Lambda(\widetilde\rho,\widetilde\nu)\le\Lambda_1$. Choose an integer $K\ge1$ with $\frac{\Lambda_1-\widetilde\Lambda}{K}<\frac{(p-1)(\sigma^*-\mu)}{N}$, and, for $0\le k\le K$, set
\begin{equation*}
\begin{gathered}
\frac1{\varrho_k}:=\Big(1-\frac kK\Big)\frac1{r_1}+\frac kK\,\frac1{\widetilde\rho},\qquad \nu_k:=\Big(1-\frac kK\Big)\mu+\frac kK\,\widetilde\nu,\\
\ell_k:=\Lambda(\varrho_k,\nu_k),\qquad s_k:=(p-1)\mu+\nu_k-\alpha .
\end{gathered}
\end{equation*}
For $0\le k<K$, we have $r_1\le\varrho_k<\infty$, $\varrho_k\le\varrho_{k+1}$, $0\le\nu_{k+1}\le\nu_k\le s_k\le p\mu-\alpha<N$, and $\ell_{k+1}\le\ell_k+\frac{(p-1)\mu-\alpha}{N}=\Lambda(\varrho_k,s_k)\le\Lambda_1+(p-1)\Lambda_0-\frac{\alpha}{N}<1$, by \eqref{mu} and \eqref{Xrmu}. Hence \eqref{eq:smoothing-short} applies with $(q,s)=(\varrho_k,s_k)$ and $(\rho,\nu)=(\varrho_{k+1},\nu_{k+1})$, with time exponent $-b_k$, where
\begin{equation*}
b_k:=\frac{N}{2-b}(\ell_k-\ell_{k+1})+\frac{(p-1)\mu-\alpha}{2-b}\in[0,1)
\end{equation*}
by the choice of $K$ and \eqref{eq:sigma-identity}. It also applies with $(q,s)=(\varrho_k,\nu_k)$ and $(\rho,\nu)=(\varrho_{k+1},\nu_{k+1})$. By H\"older's inequality, $\|f(u)(\tau)\|_{L^{\varrho_k}_{s_k}}\le\|u(\tau)\|^{p-1}_{L^\infty_\mu}\|u(\tau)\|_{L^{\varrho_k}_{\nu_k}}$. Let $E_k:=\sup_{t>0}t^{\gamma_\sigma(\varrho_k,\nu_k)}\|u(t)\|_{L^{\varrho_k}_{\nu_k}}$; then $E_0<\infty$ by \eqref{XSelfnorm1}. Using Lemma~\ref{lem:Duhamel} with $s=\frac t2$ as in the proof of Theorem~\ref{self}\,(iv), and the identity
\begin{equation*}
\gamma_\sigma(\varrho_{k+1},\nu_{k+1})+1-b_k-\frac{(p-1)(\sigma^*-\mu)}{2-b}-\gamma_\sigma(\varrho_k,\nu_k)=0,
\end{equation*}
which follows from \eqref{eq:sigma-identity}, we obtain
\begin{equation*}
E_{k+1}\le C\,E_k+C\,M_*^{p-1}E_k\int_{1/2}^1(1-\theta)^{-b_k}\theta^{-\frac{(p-1)(\sigma^*-\mu)}{2-b}-\gamma_\sigma(\varrho_k,\nu_k)}\,d\theta\le C(1+M_*^{p-1})E_k .
\end{equation*}
By induction, $E_K<\infty$, which is \eqref{XSelfnorm01}.

\emph{Proof of the first estimate in \eqref{XSelfnorm3}.} For $\theta\in[\frac1p,1]$, we set
\begin{equation*}
\begin{gathered}
\Lambda_\theta:=\theta\Lambda_1+(1-\theta)\Lambda_0,\qquad \frac1{\varrho_\theta}:=\frac{\theta}{r_1}+\frac{1-\theta}{r},\\
e_\theta:=\theta\gamma_1+(1-\theta)\gamma,\qquad a_\theta:=\frac{N}{2-b}\Big(p\Lambda_\theta-\frac{\alpha}{N}-\Lambda_1\Big),
\end{gathered}
\end{equation*}
so that $\Lambda(\varrho_\theta,\mu)=\Lambda_\theta$. At $\theta=\frac1p$, we have $pe_\theta=\gamma_1+(p-1)\gamma<1$, $a_\theta=1-(p-1)\gamma<1$, and $p\Lambda_\theta-\frac{\alpha}{N}=\Lambda_1+(p-1)\Lambda_0-\frac{\alpha}{N}<1$. These three quantities are affine in $\theta$. Hence there exists $\theta_0\in(\frac1p,1]$, depending only on the parameters, such that
\begin{equation}\label{eq:theta0}
pe_\theta<1,\qquad a_\theta<1,\qquad p\Lambda_\theta-\frac{\alpha}{N}<1\qquad\text{for all }\theta\in\big[\tfrac1p,\theta_0\big].
\end{equation}
Moreover, $a_\theta\ge0$ on $[\frac1p,1]$, since $a_\theta$ is affine, $a_{1/p}=1-(p-1)\gamma>0$, and $a_1=\frac{N}{2-b}\big((p-1)\Lambda_1-\frac{\alpha}{N}\big)>0$ because $\Lambda_1>\frac{\mu}{N}\ge\frac{\alpha}{N(p-1)}$. We set
\begin{equation*}
\delta_1:=\frac{(\sigma-\sigma^*)(p\theta_0-1)}{2-b}>0 .
\end{equation*}
Let $0<\delta\le\delta_1$ and $\theta:=\frac1p+\frac{(2-b)\delta}{p(\sigma-\sigma^*)}\in(\frac1p,\theta_0]$. The pair $(q,s):=(\frac{\varrho_\theta}{p},p\mu-\alpha)$ satisfies $\Lambda(q,s)=p\Lambda_\theta-\frac{\alpha}{N}<1$, $q\le r_1$ (because $\frac{p}{\varrho_\theta}-\frac1{r_1}=\frac{p\theta-1}{r_1}+\frac{p(1-\theta)}{r}\ge0$), $\mu\le s$, and $\Lambda_1\le\Lambda(q,s)$ (because $a_\theta\ge0$). By \eqref{eq:smoothing-short} with $(\rho,\nu)=(r_1,\mu)$,
\begin{equation*}
\|\mathcal N(u)(t)\|_{L^{r_1}_\mu}\le C\int_0^t(t-\tau)^{-a_\theta}\|u(\tau)\|^p_{L^{\varrho_\theta}_\mu}\,d\tau .
\end{equation*}
The interpolation inequality \eqref{interweight}, with $(q_1,q_2)=(r_1,r)$ and $s_1=s_2=\mu$, together with \eqref{Selfnorm1} and \eqref{XSelfnorm1}, gives $\|u(\tau)\|_{L^{\varrho_\theta}_\mu}\le\|u(\tau)\|^\theta_{L^{r_1}_\mu}\|u(\tau)\|^{1-\theta}_{L^r_\mu}\le C\tau^{-e_\theta}$. By \eqref{eq:theta0},
\begin{equation*}
\|\mathcal N(u)(t)\|_{L^{r_1}_\mu}\le C\,t^{1-a_\theta-pe_\theta}\int_0^1(1-\theta')^{-a_\theta}\theta'^{-pe_\theta}\,d\theta' ,
\end{equation*}
and \eqref{eq:sigma-identity} gives
\begin{equation*}
1-a_\theta-pe_\theta=-\gamma_1-\frac{(\sigma-\sigma^*)(p\theta-1)}{2-b}=-\gamma_1-\delta .
\end{equation*}
Thus
\begin{equation}\label{LinPart}
\sup_{t>0}t^{\gamma_1+\delta}\|\mathcal N(u)(t)\|_{L^{r_1}_\mu}<\infty .
\end{equation}
Since $u(t)-\bs_b(t)\varphi_\sigma=\bs_b(t)(\varphi-\varphi_\sigma)+\mathcal N(u)(t)$, the first estimate in \eqref{XSelfnorm3} follows from \eqref{Xstrong} and \eqref{LinPart}.

\emph{Proof of the second estimate in \eqref{XSelfnorm3}.} Let $w(t):=u(t)-\bs_b(t)\varphi_\sigma$. By Lemma~\ref{lem:Duhamel} with $s=\frac t2$ and Lemma~\ref{lem:Y}\,(c),
\begin{equation*}
w(t)=\bs_b(\tfrac t2)w(\tfrac t2)+\int_{t/2}^t\bs_b(t-\tau)f(u)(\tau)\,d\tau,\qquad t>0 .
\end{equation*}
By \eqref{eq:smoothing-short} with $(q,s)=(r_1,\mu)$ and $(\rho,\nu)=(\infty,0)$, and by the first estimate in \eqref{XSelfnorm3},
\begin{equation*}
\|\bs_b(\tfrac t2)w(\tfrac t2)\|_\infty\le C\,t^{-\frac{N\Lambda_1}{2-b}}\|w(\tfrac t2)\|_{L^{r_1}_\mu}\le C\,t^{-\frac{N\Lambda_1}{2-b}-\gamma_1-\delta}=C\,t^{-\frac{\sigma}{2-b}-\delta} .
\end{equation*}
For the integral term, let $s_0:=\max\{0,-\alpha\}$ and $\hat\nu:=\frac{s_0+\alpha}{p}=\frac{\max\{\alpha,0\}}{p}$. Then $0\le s_0<\min\{2-b,N\}$, since $\alpha>-\min\{N,2-b\}$, and $0\le\hat\nu\le\mu$ by \eqref{mu}. By \eqref{eq:smoothing-short} with $(q,s)=(\infty,s_0)$ and $(\rho,\nu)=(\infty,0)$, and by \eqref{XSelfnorm01} with $(\widetilde\rho,\widetilde\nu)=(\infty,\hat\nu)$,
\begin{equation*}
\begin{aligned}
\Big\|\int_{t/2}^t\bs_b(t-\tau)f(u)(\tau)\,d\tau\Big\|_\infty&\le C\int_{t/2}^t(t-\tau)^{-\frac{s_0}{2-b}}\|u(\tau)\|^p_{L^\infty_{\hat\nu}}\,d\tau\\
&\le C\int_{t/2}^t(t-\tau)^{-\frac{s_0}{2-b}}\tau^{-\frac{p(\sigma-\hat\nu)}{2-b}}\,d\tau=C\,t^{-\frac{\sigma}{2-b}-\frac{(p-1)(\sigma-\sigma^*)}{2-b}} ,
\end{aligned}
\end{equation*}
where we used $\|f(u)(\tau)\|_{L^\infty_{s_0}}=\|u(\tau)\|^p_{L^\infty_{\hat\nu}}$, $s_0<2-b$, and \eqref{eq:sigma-identity}. Since $\theta_0\le1$, we have $\delta\le\delta_1\le\frac{(p-1)(\sigma-\sigma^*)}{2-b}$, and the second estimate in \eqref{XSelfnorm3} follows for $t\ge1$.
\end{proof}

\begin{proof}[Proof of Theorem \ref{behavior}]\quad\\
\underline{\emph{Nonlinear behavior.}} Let $\sigma=\sigma^*$, $\varphi:=\omega|\cdot|^{-\sigma^*}$, and $\delta:=\frac12\min\{1-p\gamma,\frac{N-\sigma^*}{2-b}\}$. Let $R_\delta$ be given by Theorem~\ref{self}\,(vi), and assume $\kappa,\|\omega\|_\infty\le R_\delta/C_{\sigma^*}(r,\mu)$. By \eqref{est0} and the proof of Theorem~\ref{self0}, $u_0$ and $\varphi$ satisfy \eqref{Selfnorm0} with $R_\delta$ in place of $R$; the corresponding solutions are $u$ and $u_{\mathcal S}$. By \eqref{IC-ass}, $u_0-\varphi=0$ for $|x|\ge A$, while $|u_0(x)-\varphi(x)|\le(\kappa+\|\omega\|_\infty)|x|^{-\sigma^*}$ for $|x|<A$ by \eqref{Ass-GE1}. Thus $|u_0-\varphi|\le(\kappa+\|\omega\|_\infty)\varphi_1$, with $\varphi_1:=|\cdot|^{-\sigma^*}\chi_{\{|x|<A\}}$. Let $q$ be defined by
\begin{equation*}
\frac1q+\frac{\mu}{N}=\frac{\sigma^*}{N}+\frac{(2-b)\delta}{N}<1 .
\end{equation*}
Then $(q,\mu)$ is admissible, $1<q\le r$ (because $\frac1q>\frac{\sigma^*-\mu}{N}>\frac1r$), and $\varphi_1\in L^q_\mu$ (because $\Lambda(q,\mu)>\frac{\sigma^*}{N}$). Since $G_b\ge0$, estimate \eqref{eq:smoothing-short} with $(q,s)=(q,\mu)$ and $(\rho,\nu)=(r,\mu)$ gives
\begin{equation*}
t^{\gamma+\delta}\|\bs_b(t)(u_0-\varphi)\|_{L^r_\mu}\le C(\kappa+\|\omega\|_\infty)\,t^{\gamma+\delta-\frac{N}{2-b}(\Lambda(q,\mu)-\Lambda_0)}\|\varphi_1\|_{L^q_\mu}=C(\kappa+\|\omega\|_\infty)\|\varphi_1\|_{L^q_\mu},
\end{equation*}
because $\frac{N}{2-b}(\Lambda(q,\mu)-\Lambda_0)=\gamma+\delta$. Thus \eqref{strong} holds with $(\varphi,\psi)$ replaced by $(u_0,\varphi)$, and \eqref{Selfnorm3} with $(\widetilde r,\widetilde\mu)=(\infty,0)$, for which $\widetilde\gamma=\frac{\sigma^*}{2-b}$, gives \eqref{NB}.\\

\noindent\underline{\emph{Linear behavior.}} Let $\sigma^*<\sigma<N$ and $\varphi_\sigma:=\omega|\cdot|^{-\sigma}$. Fix $r_1$ as in Theorem~\ref{Xself} (see Remark~\ref{rem:Xadmissible}), let $R_1,\delta_1$ be given by Theorem~\ref{Xself}, and set $\delta:=\min\{\delta_1,\frac{N-\sigma}{2(2-b)}\}$. Assume $\kappa\le R_1/C_{\sigma^*}(r,\mu)$. By \eqref{est0}, $u_0$ satisfies \eqref{Selfnorm0} with $R_1$ in place of $R$. Since $|u_0|\le\kappa\min\{1,|x|^{-\sigma}\}\le\kappa|x|^{-\sigma}$, Lemma~\ref{lem:homog} with $\beta=\sigma$ and $(\rho,\nu)=(r_1,\mu)$ (note that $\Lambda_1<\frac{\sigma}{N}$) gives $K_1(u_0)\le\kappa\,C_\sigma(r_1,\mu)<\infty$. By Lemma~\ref{lem:homog}, $\varphi_\sigma\in\mathcal Y$. By \eqref{IC-ass}, $|u_0-\varphi_\sigma|\le(\kappa+\|\omega\|_\infty)\varphi_2$, with $\varphi_2:=|\cdot|^{-\sigma}\chi_{\{|x|<A\}}$. Let $q$ be defined by
\begin{equation*}
\frac1q+\frac{\mu}{N}=\frac{\sigma}{N}+\frac{(2-b)\delta}{N}<1 .
\end{equation*}
As in the nonlinear case, $(q,\mu)$ is admissible, $q\le r_1$ (because $\frac1q>\frac{\sigma-\mu}{N}>\frac1{r_1}$), $\varphi_2\in L^q_\mu$, and \eqref{eq:smoothing-short} with $(\rho,\nu)=(r_1,\mu)$ gives
\begin{equation*}
t^{\gamma_1+\delta}\|\bs_b(t)(u_0-\varphi_\sigma)\|_{L^{r_1}_\mu}\le C(\kappa+\|\omega\|_\infty)\|\varphi_2\|_{L^q_\mu},\qquad t>0,
\end{equation*}
since $\frac{N}{2-b}(\Lambda(q,\mu)-\Lambda_1)=\gamma_1+\delta$. Thus \eqref{Xstrong} holds, and Theorem~\ref{Xself} gives \eqref{LB} for $t\ge1$. For $0<t<1$, \eqref{Linfty-decay} and Lemma~\ref{lem:homog} with $(\rho,\nu)=(\infty,0)$ give
\begin{equation*}
\|u(t)-\bs_b(t)\varphi_\sigma\|_\infty\le\|u(t)\|_\infty+t^{-\frac{\sigma}{2-b}}\|\bs_b(1)\varphi_\sigma\|_\infty\le C\,t^{-\frac{\sigma^*}{2-b}}+C\,t^{-\frac{\sigma}{2-b}}\le C\,t^{-\frac{\sigma}{2-b}-\delta},
\end{equation*}
because $\sigma^*<\sigma$ and $\delta>0$. This proves \eqref{LB} for all $t>0$.
\end{proof}


\section*{Declarations}
\noindent\textbf{Funding.} This research received no external funding.

\noindent\textbf{Conflict of interest.} The authors declare that they have no conflicts of interest.

\noindent\textbf{Data availability.} No datasets were generated or analysed during the current study.


\end{document}